\documentclass{amsart}
\usepackage{ainfinity}

\usepackage{subfiles}

\title{Systems of Higher Homotopies and Koszul Homomorphisms}
\author{Dorian Kalir, Kory Pollicove, Ryan Watson}

\begin{document}

\begin{abstract}
   Systems of higher homotopies were first introduced by Eisenbud to transfer resolutions along a map of commutative rings $\varphi \colon R \to S$ where $\ker \varphi$ is generated by a regular sequence. 
   In this paper, we utilize the theory of twisting morphisms to generalize the notion of a system of higher homotopies beyond their initial setting and set up a unifying framework in which to view various results in the literature. 
   We apply this framework to the class of Koszul homomorphisms as defined by Briggs, Cameron, Letz, and Pollitz, recovering the resolution transfer in this setting. 
   Additionally, we provide an explicit description for systems of higher homotopies and the corresponding resolution transfer in the setting of equicharacteristic $0$ quasi-complete intersections, which recovers the cohomology operators of Windle for quotients by exact zero divisors.
\end{abstract}

\maketitle

\tableofcontents

\section{Introduction}

The purpose of this paper is to make explicit a theory of systems of higher homotopies, through the lens of Koszul duality, that has been implicit in the work of several authors.
The central motivating example for this paper is the universal resolution transfer for complete intersections developed by Eisenbud in \cite{Eisenbud:1977}, taken from the perspective of Koszul homomorphisms in \cite{Briggs/Cameron/Letz/Pollitz:2025}.

Let $\phi\colon R \to S$ be a map of commutative rings where $S$ is a quotient of $R$ by a regular sequence $f_1,\dots,f_c$.
Systems of higher homotopies were first developed by Shamash for hypersurfaces \cite{Shamash:1969} and generalized to arbitrary complete intersections by Eisenbud \cite{Eisenbud:1977} to construct $S$-free resolutions using $R$-free resolutions.
Specifically, given an $S$-module $M$ and an $R$-free resolution $F \qiar M$, Eisenbud proves that there is a family of $R$-linear endomorphisms $\sigma^{(H)}\colon F \to F$ for each multiindex $H \in \BN^c$ where $\sigma^{(H)}$ has degree $2|H|-1$ such that they satisfy the following three conditions \begin{enumerate}
    \item $\sigma^{(0)}=\partial^F$,

    \item $\partial^F \circ \sigma^{(u_i)}+\sigma^{(u_i)} \circ \partial^F=f_i\id_F$ for all standard basis vectors $u_i$, and

    \item $\sum\limits_{I+J=H} \sigma^{(I)} \circ\sigma^{(J)}=0$ for all $|H| \geq 2$.
\end{enumerate} Given such a family of maps on $F$, the resulting $S$-free resolution of $M$ takes the form $S \otimes_R \Gamma \otimes_R F$ with a differential twisted by the maps $\sigma^{(H)}$, where $\Gamma$ is the $R$-linear graded dual of a graded polynomial ring $R[\chi_1,\dots,\chi_c]$ with $|\chi_i|=-2$.

In \cite{Burke:2015} Burke remarks that for hypersurfaces, a system of higher homotopies is exactly an $\ai$ $E$-module structure on $F$, where $E$ is the Koszul complex resolving $S$ over $R$, and an $\ai$ $E$-module can be thought of as a differential graded $E$-module structure associative only up to homotopy.
In the general complete intersection setting, Briggs, Cameron, Letz, and Pollitz in \cite{Briggs/Cameron/Letz/Pollitz:2025} observe that a system of higher homotopies can be obtained by symmetrizing an $\ai$ $E$-module structure.
Moreover, the authors recover the resolution of Eisenbud and Shamash using a more general construction inspired by Koszul duality.
The graded module $\Gamma$ carries a conilpotent (curved) DG coalgebra structure and an acyclic twisting morphism into $E$. With this data, the authors construct the Eisenbud-Shamash resolution and show that the differential comes from the twisting morphism as well as the higher multiplications from the $\ai$ $E$-module structure.

Our main observation is that the data of a system of higher homotopies is entirely captured by a special type of twisting morphism from $\Gamma$ to the endomorphism algebra $\End_R(F)$.
With this, we provide a generalized definition of a system of higher homotopies depending only on a choice of (curved) DG coalgebra.

\begin{introdefinition}
    Let $F$ be an $R$-complex and let $C=C_{\geq 0}$ be a conilpotent (curved) DG coalgebra with $C_0=R$. 
    
    A \textit{system of higher homotopies with respect to} $C$ is an $R$-linear map $\sigma\colon C \to \End_R(F)$ of degree $-1$ with $\sigma(1)=\partial^F$ which satisfies the Maurer-Cartan equation, see \cref{ch:DG-twisting-morphism} and \cref{def:system}. 
\end{introdefinition}

In the case $C=\Gamma$ the previous definition recovers the classical family of endomorphisms described by Eisenbud.
This definition also provides a bridge between DG and $\ai$ module structures.
For an acyclic twisting morphism $\tau\colon C \to A$ where $A$ is a DG algebra and $R$-resolution $F$ of a DG $A$-module $M$ we show, under mild assumptions which hold for the aforementioned twisting morphism $\Gamma \to E$, that the following structures are equivalent:

\begin{enumerate}
    \item a system of higher homotopies over $C$, given by $\sigma\colon C 
    \to \End_R(F)$,

    \item a family of maps $\{\sigma^c\colon F \to F \}_{c \in C}$ of degree $|c|-1$ satisfying certain conditions (see \cref{def:system}),

    \item a left DG $\Omega(C)$-module structure on $F$, where $\Omega(C)$ is the cobar construction (see \cref{prop:system-to-module}),

    \item a (curved) DG $C$-comodule structure on $C \otimes_R F$ which admits $F$ as a subcomplex (see \cref{lem:system-to-comodule}),

    \item a system of higher homotopies over $B(A)$, where $B(A)$ is the (reduced) bar construction of $A$, given by $\ov{m}\colon B(A) \to \End_R(F)$ (see \cref{ch:ainfinity-as-systems} and \cref{prop:ainfinity-from-system}), and

    \item a left $\ai$ $A$-module structure on $F$ (see \cref{ch:ainfinity-as-systems}).
\end{enumerate} 

In particular, the equivalence between $(1)$ and $(3)$ shows that systems of higher homotopies provide a model for curved DG comodules of the form $C\otimes F$. Curved comodules of this form play a central role in the theory of curved Koszul duality as established by Positselski \cite{Positselski:2011} and Martin \cite{Martin:2021}. However, as curved DG comodules are not naturally equipped with a square zero coderivation, there is no notion of homology, which means that the construction of a derived category becomes more nuanced. For instance, Positselski constructs multiple different derived categories from the category of curved DG comodules \cite{Positselski:2011}. Hence, systems of higher homotopies provide a model for these objects where the underlying object is still a complex, and hence we can build a derived category in a natural way \cref{subsec:systems-derived-category}.

Moreover, we show that given an acyclic twisting cochain $\tau \colon C \to A$ where $A$ is a DG $R$-algebra, and a DG $A$-module $M$, one can construct an $A$-semiprojective resolution of $M$ from an $R$-semiprojective resolution similar to what is done in the Eisenbud-Shamash resolution.

\begin{introthm}
    Given a system $(F,\sigma)$ define the left DG $A$-module $\mathrm{Sh}^\tau(F,\sigma)=A \otimes_R C \otimes_R F$ with the differential \[
    \partial^A \otimes \id_C \otimes \id_F+\id_A \otimes \partial^C \otimes \id_F+\big(\id_A \otimes \id_C \otimes \sigma^\dag-\mu(\id_A \otimes \tau) \otimes \id_C \otimes \id_F\big) \circ (\id_A \otimes \Delta \otimes \id_F)
    \] where $\sigma^\dag\colon C \otimes_R F \to F$ is the map adjoint to $\sigma\colon C \to \End_R(F)$.

    If $F \qiar M$ is an $R$-semiprojective resolution of a left DG $A$-module $M$, then there exists a system of higher homotopies on $F$ so that $\mathrm{Sh}^\tau(F,\sigma) \qiar M$ is an $A$-semiprojective resolution of $M$ (\cref{cor:DG-system-resolution}).
    
    Moreover this construction induces a triangulated equivalence between the derived category of systems over $C$ and the derived category of left DG $A$-modules (\cref{thm:DG-derived-equivalence}).
\end{introthm} The analogous statements also hold when $A$ is an $\ai$-algebra.
The resolution we construct recovers familiar resolutions in many different contexts, in particular the resolutions of Eisenbud and Shamash for complete intersections \cite{Eisenbud:1977, Shamash:1969}, Briggs et~al.\ for (strictly) Koszul homomorphisms \cite[7.8]{Briggs/Cameron/Letz/Pollitz:2025}, Avramov and Buchweitz for DG modules over a Koszul complex \cite[2.4]{Avramov/Buchweitz:2000a}, as well as the bar resolutions of Iyengar \cite[1.2]{Iyengar:1997} for DG algebras and Burke for $\ai$-algebras \cite[3.13]{Burke:2015}.

Our main application lies in the setting of strictly Koszul homomorphisms from \cite{Briggs/Cameron/Letz/Pollitz:2025}.
These maps of local rings $R \to S$ have an explicit description of an acyclic twisting morphism $\tau\colon C \to A$ where $A$ is an $\ai$-algebra resolution of $S$ and $C$ is a curved DG coalgebra with minimal differential called the Priddy coalgebra.
For these maps, we show that systems of higher homotopies over $C$ always arise by restricting an $\ai$ $A$-module structure.

\begin{introthm}
    Let $\phi\colon R \to S$ be a strictly Koszul homomorphism, $A \qiar S$ be the minimal $R$-free resolution of $S$ equipped with a compatible $\ai$-algebra structure, and $C=C(\phi)$ be the Priddy coalgebra.
    
    Then every system of higher homotopies over $C$ is obtained by restricting an $\ai$ $A$-module structure to the image of $f_\tau$, the induced coalgebra morphism $C \to B(A)$. (\cref{thm:Priddy-systems-ainfinity}).
\end{introthm}

We note that complete intersection maps $R \to S$ are strictly Koszul, and this restriction to the image of $f_\tau$ is exactly the restriction to symmetric tensors observed by Briggs et~al.\ so this result provides a converse to the observations of the authors and Burke.
Additionally this result shows exactly how a system of higher homotopies trims the data of an $\ai$-module structure.
These systems have the benefit of being inductively constructed, and thus are more computationally friendly and are even amenable to being computed using \textit{Macaulay2}. Because of this, we are able to analyze various aspects of different strictly Koszul homomorphisms.

We apply this analysis in \Cref{ss:qci} to the specific settings of quasi-complete intersections in equicharacteristic $0$, where we prove such morphisms are strictly Koszul and give an explicit description of the corresponding Priddy coalgebra, see \cref{thm:strictly-closed-Priddy}.
Using this description, we provide an inductive collection of conditions for systems of higher homotopies over quasi-complete intersections and describe their corresponding resolution transfer.
Applying this to the case of quotients by exact zero divisors we recover the cohomology operators of Windle from \cite{Windle:2017}. More specifically, given a quotient of a commutative Noetherian ring $R$ containing $\mathbb Q$ by an exact zero divisor $a$ such that $\ann_R(a)=(b)$, a system of higher homotopies on a complex of $R$-modules $F$ is a family of maps $\left\{\sigma^{(i,j}) \mid i \geq 0, \ j\in\{0,1\}\right\}$ satisfying the following conditions:

\begin{enumerate}[1)]
        \item $\sigma^{(i,j)} \colon F \to F$ has degree $2i + 3j - 1$,
        \item $\partial^F \circ \sigma^{(1,0)} + \sigma^{(1,0)}\circ \partial^F = a \cdot \id_F$,
        \item $\partial^F\circ  \sigma^{(i,0)} +\sigma^{(i,0)}\circ \partial^F= - \sum\limits_{k=1}^{i-1}\sigma^{(k,0)}\circ \sigma^{(i-k,0)}$ \text{, and}
        \item $\partial^F \circ  \sigma^{(i,1)} - \sigma^{(i,1)}\circ \partial^F = (i+1)b\cdot \sigma^{(i+1,0)} - \sum\limits_{k=1}^{i-1} (\sigma^{(k,1)}\circ\sigma^{(i-k,0)} + \sigma^{(k,0)} \circ \sigma^{(i-k,1)})$.
    \end{enumerate}

Moreover, in \Cref{ss:golod-agg} we apply our theory of systems of higher homotopies to the setting of Golod and almost-Golod Gorenstein rings, where we demonstrate freeness of certain $\Ext$ modules over rings of relative cohomology operators in the sense of \cite[Section 4]{Pollitz:2021} (see \Cref{t_golod-hom} and \Cref{t:almost_gol_ext_free}).

The layout of this paper is as follows. \cref{sec:notation} establishes notation and conventions used throughout the paper. 
In \cref{sec:background} we recall the basic theory of twisting morphisms and curved Koszul duality for DG algebras needed for the technical constructions used throughout.
Readers familiar with this theory may jump directly to \cref{sec:systems} where we define systems of higher homotopies, develop the derived category of complexes with systems of higher homotopies, construct resolutions utilizing these systems, and demonstrate derived equivalences between various module structures. \cref{sec:applications} is dedicated to the applications to strictly Koszul homomorphisms outlined above.

\subsection*{Acknowledgements}

The first author was partially supported by NSF CAREER Grant DMS-2543090. We would like to thank Josh Pollitz for the numerous helpful conversations and comments on earlier drafts.

\subsection*{AI Disclosure}

No generative AI tools contributed to the results or writing of this paper.

\section{Notation}\label{sec:notation}
The purpose of this section is to establish notation for homological grading, the Koszul sign rule, and Sweedler notation for coalgebras.
We additionally remind the reader of some central definitions, constructions, and examples.

Throughout, $R$ is a commutative Noetherian ring and all modules are assumed to be left $R$-modules unless otherwise stated. 
Similarly, all maps are assumed $R$-linear unless otherwise stated.
All complexes are homologically graded with degree $-1$ differentials. 
We only consider homogeneous elements in a graded module and let $|m|$ denote the degree of $m$, that is $|m|=d$ if and only if $m \in M_d$.

\setcounter{subsection}{1}

\begin{chunk}
    For an $R$-complex $M$, the suspension of $M$, which we denote by $\Sigma M$, is the complex 
    \[ 
    \left( \Sigma M \right)_n=M_{n-1} \qquad \qquad \partial^{\Sigma M}=-\partial^M. 
    \] 
    Similarly the desuspension $\Sigma^{-1}M$ is the complex 
    \[ 
    \left( \Sigma^{-1}M \right)_n=M_{n+1} \qquad \qquad \partial^{\Sigma^{-1}M}=-\partial^M.
    \] 
    There is a chain map $\shift\colon M \to \Sigma M$ of degree 1 given by $m \mapsto \shift m$. This chain map also admits the degree $-1$ inverse $\shift^{-1}\colon \Sigma M \to M$ given by $\shift m \mapsto m$.
\end{chunk}

\begin{chunk}
    A differential graded (DG) $R$-algebra is a tuple $A=(A^\natural,\mu^A,\eta^A,\partial^A)$ consisting of a graded $R$-algebra $A^\natural$ with multiplication $\mu^A$ and unit $\eta^A$ together with a degree $-1$ map $\partial^A\colon A \to A$ satisfying the Leibniz rule
    $\partial^A(ab)=\partial^A(a)b+(-1)^{|a|}a\partial^A(b)$. 

    A morphism of DG algebras $\phi\colon A \to B$ is a graded $R$-algebra morphism that is also a chain map. 
\end{chunk}

A recurring example of a DG algebra we shall study is the Koszul complex.

\begin{example}
    Let $\underline{f}=f_1,...,f_c \in R$ be a sequence of elements. 
    The Koszul complex on the sequence $\underline{f}$ over $R$ is the DG algebra $E=K^R(\underline{f})=(\Lambda(e_1,\dots,e_c),\partial)$ whose underlying graded algebra is the exterior algebra on $c$-many degree $1$ generators $e_i$ (meaning $e_i^2=0$ and $e_ie_j=-e_je_i$) with the differential given by $\partial(e_i)=f_i$, extended by the Leibniz rule.

    For a local ring map $\phi\colon (R,\fm,k) \to (S,\fn,\ell)$ we let $K^R(\phi)$ denote the Koszul complex on a minimal generating set of $\ker(\phi)$. This is well-defined up to an isomorphism of DG algebras.
\end{example}

\begin{chunk}
    Let $A$ be a DG algebra. 
    A left DG module over $A$ is a tuple $M=(M^\natural,\mu^M,\partial^M)$ consisting of a graded left $A^\natural$-module $M^\natural$ with scalar multiplication $\mu^M\colon A \otimes_R M \to M$ together with a degree $-1$ map $\partial^M:M \to M$ satisfying the Leibniz rule $\partial^M(am)=\partial^A(a)m+(-1)^{|a|}a\partial^M(m)$. There is an analogous definition for a right DG module over $A$.

    A morphism of left DG modules $\phi\colon M \to N$ is a graded $A$-linear morphism which is additionally a chain map.
\end{chunk}

All DG modules will be left modules unless otherwise stated.

\begin{chunk}
    Given two $R$-complexes $M$ and $N$ their tensor product over $R$ is the complex $M \otimes_R N$ which has the $R$-module
    \[
    (M \otimes_R N)_d=\bigoplus\limits_{i+j=d} M_i \otimes_R N_j
    \]
    in degree $d$, and differential given by 
    \[
    \partial(m \otimes n)=\partial^M(m) \otimes n+(-1)^{|m|}m \otimes \partial^N(n).
    \]

    If $M$ is a right DG $A$-module and $N$ is a left DG $A$-module then their tensor product over $A$ is written as $M \otimes_A N$ and is defined by the quotient 
    \[
    M \otimes_A N=\dfrac{M \otimes_R N}{\left(ma \otimes n-m \otimes an \mid m \in M, n \in N, a \in A \right)}
    \] 
    with the induced differential. 
\end{chunk}

\begin{chunk}
    We adopt the Koszul sign rule for applying a tensor product of maps. Specifically, given maps $f\colon M \to M'$ and $g\colon N \to N'$ the induced map $f \otimes g\colon M \otimes_A N \to M' \otimes_A N'$ is given by \[(f \otimes g)(m \otimes n)=(-1)^{|g|\,|m|}f(m)\otimes g(n)\] where the sign follows from ``moving" the symbol $g$ past the symbol $m$.

    With this convention, the differential on $M \otimes_A N$ can be written as $\partial^M \otimes \id_N+\id_M \otimes \partial^N$.
\end{chunk}

\begin{chunk}
    Given two $R$-complexes $M$ and $N$, the $\hom$ complex $\hom_R(M,N)$ is the complex whose degree $d$ component is given by
    \[
    \hom_R(M,N)_d=\prod\limits_{j-i=d}\hom_R(M_i,N_j),
    \]
    and differential defined by
    \[
    \partial(f)=\partial^N \circ f-(-1)^{|f|}f \circ \partial^M.
    \]

    If $M$ and $N$ are both left (resp. right) DG $A$-modules then the $\hom$ complex $\hom_A(M,N)$ is the subcomplex of $\hom_R(M,N)$ generated by maps $f\colon M \to N$ satisfying $f(am)=(-1)^{|a|\,|f|}af(m)$ for all $a \in A$ and $m \in M$.
    
    A chain map is a cycle of $\hom_A(M,N)$ and a nullhomotopic chain map is a boundary.
\end{chunk}

\begin{example}
    We let $\End_A(M)=\hom_A(M,M)$ denote the endomorphism DG algebra whose multiplication is composition and whose differential is the $\hom$ differential.
\end{example}

\begin{chunk}
    A left DG $A$-module $F$ is semiprojective if the functor $\hom_A(F,-)$ preserves surjective quasi-isomorphisms. Given a DG module $A$-module $M$, a semiprojective resolution is a quasi-isomorphism of DG $A$-modules $\epsilon\colon F \qiar[A] M$ with $F$ semiprojective. Such resolutions always exist and are unique up to homotopy, and moreover $\epsilon$ can be taken to be surjective (see, for instance, \cite{Yekutieli:2019}).
\end{chunk}

\begin{chunk}
    The category of left DG $A$-modules is simply denoted by $A\cat{-Mod}$. The homotopy category is the triangulated category $\mathrm{K}(A)$ whose objects are DG $A$-modules and whose morphisms are homotopy classes of DG $A$-module morphisms. The derived category $\mathrm{D}(A)$ is the localization of $\mathrm{K}(A)$ at the class of quasi-isomorphisms, meaning all $A$-linear quasi-isomorphisms are formally inverted.
    Moreover there is the triangulated equivalence $\mathrm{D}(A)\equiv \mathrm{K}^{sp}(A)$ between the derived category and the full subcategory of $\mathrm{K}(A)$ generated by semiprojective DG $A$-modules.
\end{chunk}

We also consider the dual notion of a differential graded coalgebra.

\begin{chunk}
    Given a graded $R$-coalgebra $C$ with comultiplication $\Delta^C\colon C \to C \otimes_R C$ and counit $\epsilon^C\colon C \to R$, a coderivation is a map $\partial\colon C \to C$ satisfying the coLeibniz rule \[
    \Delta \circ \partial^C=(\partial^C \otimes \id_C+\id_C \otimes \partial^C) \circ \Delta^C.
    \] In particular any coderivation satisfies $\epsilon^C \circ \partial=0$.

    A differential graded (DG) $R$-coalgebra is a tuple $C=(C^\natural,\Delta^C,\epsilon^C,\partial^C)$ consisting of a graded $R$-coalgebra $(C^\natural, \Delta^C, \epsilon^C)$ and a degree $-1$ coderivation $\partial^C$ satisfying $\partial^C \circ \partial^C=0$.

    A morphism of DG coalgebras $\phi\colon C \to D$ is a graded $R$-coalgebra morphism which is a chain map.
\end{chunk}

\begin{chunk}
    A coalgebra $C$ is connected if $C$ is concentrated in non-negative degrees ($C=C_{\geq 0}$) and $C_0=R$ is generated by the counit. 
    In this case the counit map $\epsilon^C\colon C \to R$ is projection onto the degree 0 component and thus splits. 
    We write $\ov{C}=C_{\geq 1}$ for the kernel of the counit map.
\end{chunk}

Every coalgebra in this paper is assumed to be connected.

\begin{chunk}\label{ch_coproduct}
    The comultiplication for a connected coalgebra has the form 
    \[
    \Delta^C(x)=1 \otimes x+x_{(1)}\otimes x_{(2)}+x\otimes 1
    \] by counitality and $R$-linearity, where $x_{(1)}\otimes x_{(2)}$ uses the Sweedler notation and denotes the sum of all remaining nontrivial simple tensors. 
    Define the reduced comultiplication 
    \[
    \ov{\Delta}\colon C \to C \otimes_R C \ \text{ where } \ \ov{\Delta}(x)=x_{(1)} \otimes x_{(2)}.
    \]
    We say an element $x \in \ov{C}$ is primitive if $\ov{\Delta}(x)=0$.
    We denote by $\ov{\Delta}{}^{(n)}$ and $\Delta^{(n)}$ the $n$-fold composition in any order, which is well-defined by coassociativity. 
    Every connected coalgebra comes equipped with the coradical filtration:
    \[
    \cF_0(C) = C_0 \qquad \cF_n(C) = \ker(\ov{\Delta}{}^{(n)}) \text{ for }n >0.
    \]
    We say $C$ is conilpotent if $C = \bigcup\limits_{n \geq 0} \cF_n(C)$.
\end{chunk}

All coalgebras will additionally be conilpotent.
A recurring coalgebra we shall study is the divided power coalgebra.

\begin{example}
    Let $V$ be a graded $R$-module which is degreewise a finite rank free module and $V=V_{>0}$ is concentrated in positive degrees.
    The divided power coalgebra $\Gamma(V)$ has the underlying module given by $\Gamma(V)^\natural=\hom_R(R[V^*],R)$ where $V^*=\hom_R(V,R)$ is the $R$-linear dual.
    Given an ordered basis for $V$ where $|v_i|\leq|v_{i+1}|$ we let $v^{(H)}=v_1^{(H_1)}\cdots v_n^{(H_n)}$ denote the element dual to the monomial $(v^*)^H=(v^*_1)^{H_1}\cdots (v_n^*)^{H_n}$, provided $v_i \leq v_{i+1}$ and $H=(H_1,\dots,H_n)$ is a multiindex.
    The divided power monomials $v^{(H)}$ form a basis for $\Gamma(V)$ as a module, and the comultiplication is given by \[
    \Delta(v^{(H)})=\sum_{I+J=H} v^{(I)} \otimes v^{(J)}
    \] where we note the empty monomial $v^{(0)}=1$ is the counit.
    As such, the coradical filtration is given by \[
    \cF_n(\Gamma(V))=\{ v^{(H) \in \Gamma(V)} \,|\, |H| \leq n \}
    \] and notably $\Gamma(V)$ is connected and conilpotent.

    Any coderivation on $\Gamma(V)$ must satisfy the equation $\partial(v_i^{(n)})=\partial(v_i)v_i^{(n-1)}$, see \cite{Avramov:2010}.
    In particular if $V$ is a complex this formula induces a unique coderivation making $\Gamma(V)$ a DG coalgebra.
\end{example}

Another important pair of (co)algebras are the (co)free ones.

\begin{chunk}\label{ch_free-cofree}
    Given a graded $R$-module $V$ with $V = V_{>0}$, we denote the tensor algebra on $V$ by \[
    T^a_R(V) = \bigoplus\limits_{n \geq 0} V^{\otimes n}
    \] where tensors are taken over $R$. 
    When the base ring is clear, we omit the subscript $R$.
    The multiplication in $T^a(V)$ is given by concatenation, making $T^a_R(V)$ the free algebra on $V$. 
    $T^a(V)$ becomes a bigraded algebra with a homological grading induced by the grading on $V$ and a weight grading given by $T^a_{(w)}(V) = V^{\otimes w}$.
    Given a degree $0$ map $f\colon V \to A$ into a graded algebra $A$ the induced algebra morphism $\tilde{f}\colon T^a(V) \to A$ is given by \[
    \tilde{f}=\sum_{w \geq 0} (\mu^A)^{(w-1)} \circ f^{\otimes w} \ \text{ i.e. } \ \tilde{f}(v_1 \otimes \dots \otimes v_w)=f(v_1) \cdots f(v_w).
    \]

    Dually, the tensor coalgebra is denoted $T^c(V)$ with the same underlying graded $R$-module structure, with the coproduct given by deconcatenation. Explicitly,
    \[
    \ov{\Delta}(v_1 \otimes \cdots \otimes v_w) = \sum\limits_{i=1}^{w-1} v_1 \otimes \cdots \otimes v_{i} \boxtimes v_{i+1} \otimes \cdots \otimes v_w.
    \]
    Where $\boxtimes$ denotes an external tensor to differentiate with the internal tensor of $V^{\otimes n}$.
    This coproduct makes $T^c(V)$ the cofree conilpotent coalgebra on $V$.
    $T^c(V)$ is similarly bigraded, with a homological grading induced by $V$, and a weight grading given by $T^c_{(w)}(V) = V^{\otimes w}$.
    Given a degree 0 map $f:C \to V$ from a graded conilpotent coalgebra $C$ the induced coalgebra morphism $\tilde{f}\colon C \to T^c(V)$ is given by \[
    \tilde{f}=\sum_{w \geq 0} f^{\otimes w} \circ \ov{\Delta}^{(w-1)} \ \text{ i.e. } \ \tilde{f}(c)=\sum_{n=1}^w f(c_{(1)}) \otimes \cdots \otimes f(c_{(n)}).
    \]
\end{chunk}

\section{Background} \label{sec:background}

This section is dedicated to reviewing the necessary details and constructions for curved Koszul duality, in particular those for curved coalgebras and the bar-cobar duality over a commutative Noetherian ring $R$.

When working over a field $k$, all connected DG algebras are necessarily augmented, meaning their unit map splits as a chain map.
This setting admits a Koszul duality between connected DG algebras and connected DG coalgebras exactly analogous to the classical theory for $k$-algebras.
In particular, there is a definition of twisting morphism which is represented by adjoint bar and cobar constructions, and resolutions can be built using these constructions.

However when working over an arbitrary commutative Noetherian ring, connected DG algebras need not be augmented, as a multiple of the unit may be a boundary.
This problem occurs even over a field when working with non-connected DG algebras, and in this setting Positselski shows the solution is to introduce curvature on the coalgebra side \cite{Positselski:2011}.
By accounting for curvature, the previous constructions reproduce a duality theory that builds resolutions.

\subsection{Curved Differential Graded Coalgebras and Comodules}

We first start with the basic theory of curved differential graded coalgebras and comodules. 
Much of this can also be found in \cite{Briggs/Cameron/Letz/Pollitz:2025}.

\begin{chunk}\label{ch:cDG-coalgebra}
    A curved differential graded (cDG) $R$-coalgebra is a tuple $C=(C^\natural,\Delta^C,\epsilon^C,h^C,\partial^C)$ consisting of a graded $R$-coalgebra $C=(C^\natural,\Delta^C,\epsilon^C)$, a degree $-2$ curvature map $h^C\colon C \to R$, and a degree $-1$ coderivation $\partial^C\colon C \to C$ satisfying 
    \[\label{eq:CoalgCurvature}
    h^C \circ \partial^C=0 \qquad \qquad \partial^C \circ \partial^C=(h^C \otimes \id_C-\id_C \otimes h^C)\circ \Delta^C.
    \]
    If the curvature $h^C=0$ then $C$ is a DG coalgebra.

    A morphism of cDG coalgebras is a pair $(\phi_1,\phi_0)\colon C \to D$ where $\phi_1$ is a graded coalgebra morphism and $\varphi_0\colon C \to R$ is a degree $-1$ map satisfying 
    \[
    h^C-h^D \circ \phi_1=\phi_0 \circ \partial^C+(\phi_0 \otimes \phi_0) \circ \Delta^C \ \text{ and }\ \partial^D \circ \phi_1-\phi_1 \circ \partial^C=(\phi_1 \otimes \phi_0-\phi_0 \otimes \phi_1) \circ \Delta^C.
    \] 
    A strict morphism of cDG coalgebras is a pair of the form $(\phi,0)$, and we note the previous two equations become 
    \[
    h^C=h^D \circ \phi \qquad \qquad \partial^D \circ \phi=\phi \circ \partial^C.
    \]
\end{chunk}

All cDG coalgebras will be connected and conilpotent.
Additionally all coalgebra morphisms will be strict.

\begin{example}\label{ex:divided-power-coalg}
    Consider the divided power coalgebra $\Gamma(V)$.
    Since $\Delta(v^{(H)})$ is symmetric we see for any degree $-2$ map $h\colon \Gamma(V) \to R$ that \[
    (h \otimes \id-\id \otimes h) \circ \Delta=(h \otimes \id-h \otimes \id) \circ \Delta=0=\partial^2
    \] showing the DG coalgebra $\Gamma(V)$ supports any curvature.
\end{example}

\begin{chunk}\label{ch:semiprojective-coalgebra}
    For a cDG coalgebra $C$, the differential is non-increasing on the coradical filtration $\cF_n(C)$ as \[
    \ov{\Delta}{}^{(n)} \circ \partial^C=\sum_{i=1}^{n+1} (\id_C^{\otimes i-1} \otimes \partial^C \otimes \id_C^{\otimes n+1-i}) \circ \ov{\Delta}^{(n)}.
    \] 
    So for an element $c \in \cF_n(C)$ we have $\ov{\Delta}{}^{(n)} \circ \partial^C(c)=0$, and thus $\partial^C(c) \in \cF_n(C)$. Hence each $\cF_n(C)$ is closed under $\partial^C$. Moreover, $\partial^C \circ \partial^C=(h \otimes \id_C-\id_C \otimes h)\circ \Delta$ is strictly decreasing on the filtration meaning the induced differential on the associated graded module \[ 
    \mathrm{gr}(C)=\bigoplus\limits_{n \geq 0} \cF_n(C)/\cF_{n-1}(C)
    \] is square-zero. We define the weight grading on $\mathrm{gr}(C)$ by $\mathrm{gr}(C)_{(n)}=\cF_n(C)/\cF_{n-1}(C)$.
    
    We say $C$ is \textit{semiprojective} if the associated graded complex is semiprojective as an $R$-complex. In this case each $\mathrm{gr}(C)_{(n)}$ is a semiprojective $R$-complex and so the exact sequence \[
    0 \to \cF_n(C) \to \cF_{n+1}(C) \to \mathrm{gr}(C)_{(n+1)} \to 0
    \] 
    splits as graded $R$-modules yielding 
    \[
    \cF_{n+1}(C) \cong \cF_n(C) \oplus \mathrm{gr}(C)_{(n+1)}.
    \]
    Let $C_{(n)}$ denote the image of $\mathrm{gr}(C)_{(n)}$ in $\cF_n(C)$ under this isomorphism, so $C_{(n)} \subseteq \cF_n(C)$ is a semiprojective subcomplex with $\cF_n(C)=\cF_{n-1}(C) \oplus C_{(n)}$ as graded $R$-modules. 
    Letting $\partial^{\cF_n(C)}$ be the restriction of $\partial^C$ to $\cF_n(C)$ we can decompose $\partial^{\cF_n(C)}$ as \[
    \partial^{\cF_n(C)}=\begin{bmatrix}
        \partial^{\cF_{n-1}(C)} & \delta_n \\
        0 & \partial_{(n)}
    \end{bmatrix}
    \] where $\partial_{(n)}\colon C_{(n)} \to C_{(n)}$ is the weight-preserving component of $\partial^{\cF_n(C)}$ and $\delta_n\colon C_{(n)} \to \cF_{n-1}(C)$ is the weight-decreasing component.
\end{chunk}

\begin{example}
    $\Gamma(V)$ is semiprojective as a cDG coalgebra since \[
    \mathrm{gr} \big( \Gamma(V) \big)_{(n)} \cong  \bigoplus_{|H|=n} Rv^{(H)}
    \] is a graded free $R$-module. Thus $\gr(\Gamma(V))$ is a bounded below complex of projective (free) $R$-modules and hence is semiprojective.
\end{example}

\begin{chunk}
   Let $C$ be a cDG coalgebra. 
   For a graded left $C^\natural$-comodule $M$, a coderivation is a map $\partial^M\colon M \to M$ satisfying the coLeibniz rule \[
   \Delta^M \circ \partial^M=(\partial^C \otimes \id_M+\id_C \otimes \partial^M) \circ \Delta^M.
   \]
   A left cDG comodule over $C$ is a tuple $(M^\natural,\Delta^M,\partial^M)$ consisting of a graded left $C^\natural$-comodule $(M^\natural,\Delta^M)$ together with a degree $-1$ coderivation $\partial^M:M \to M$ satisfying the condition \[
   \partial^M \circ \partial^M = (h^C \otimes \id_M) \circ \Delta^M.
   \] If $C$ is a DG coalgebra, i.e. $h^C=0$, then we say $M$ is a DG comodule and note $(M^\natural,\partial^M)$ is an $R$-complex and $\Delta^M$ is a chain map. 
\end{chunk}

\begin{remark}
    Note that $\Gamma(V)$ from \Cref{ex:divided-power-coalg} can be viewed as either a DG coalgebra or a curved DG coalgebra depending on if one chooses the curvature map $\Gamma(V) \to R$ to be nonzero. 
    This choice changes nothing about $\Gamma(V)$ itself, but instead changes the class of curved comodules over $\Gamma(V)$. 
    Indeed, if the curvature on $\Gamma(V)$ is zero, then the differential on a curved DG comodules over $\Gamma(V)$ squares to zero. 
    However, if one chooses a nonzero curvature map, the differential does not necessarily square to zero so cDG $\Gamma(V)$-comodules are not necessarily even complexes.
\end{remark}

\begin{chunk}
   A morphism of left cDG comodules $\phi\colon M \to N$ is a graded comodule morphism additionally satisfying $\partial^M \circ \phi=\phi \circ \partial^N$. 
\end{chunk}

Despite curvature (and hence lack of homology), there is an $R$-complex of comodule morphisms allowing for the definition of homotopy.

\begin{chunk} \label{ch:comodule-DG-category}
    Given two cDG $C$-comodules $M$ and $N$ we note that $\hom_R(M,N)$ with the usual hom-differential $\partial(f)=\partial^N \circ f-(-1)^{|f|}f \circ \partial^M$ is not necessarily a complex as 
    \[
    \partial^2(f)=(h^C \otimes \id_N)\circ\Delta^N \circ f-(h^C \otimes f) \circ \Delta^M.
    \] 
    However on the graded $R$-submodule spanned by graded comodule morphisms, i.e. maps satisfying \[
    \Delta^N \circ f-(\id_C \otimes f) \circ \Delta^M=0
    \] we see that $\partial^2=0$. We denote this $R$-submodule by $\hom_C(M,N)$ and note it is a well-defined $R$-complex meaning $C\cat{-coMod}$ is a DG category.
\end{chunk}

\subsection{Twisting Morphisms and Twisted Tensors}

In this section, we present the bar and cobar constructions on connected DG algebras and connected cDG coalgebras respectively. 
We then cover twisting morphisms from cDG coalgebras to DG algebras, and show how they are used to construct complexes. 
The ``acyclic'' twisting morphisms can be used to construct resolutions over the enveloping algebra $A^e = A \otimes_R A^{op}$ of a DG algebra $A$ under certain conditions, which we can then use to transfer resolutions from $R$ to $A$.

We start by recalling the bar and cobar constructions and their corresponding adjunction (see \cite{Lyubashenko:2013}).

\begin{chunk}\label{ch_DGbar-diff}
    Let $A$ be a connected DG algebra. 
    Denote by $\ov{A} = \coker(\eta^A)=A_{>0}$ the truncation of $A$.
    The coalgebra $T^c(\Sigma \ov{A})$  has coderivations $d_0$ and $d_1$ uniquely determined by the following maps onto the weight one components respectively:
    \[
    -\shift \circ \partial^A \circ \shift^{-1} \circ \pi_{(1)} \colon T^c(\Sigma \ov{A}) \to \Sigma \ov{A} \to \Sigma \ov{A} \qquad -\shift \circ \mu \circ  (\shift^{-1})^{\otimes 2} \circ  \pi_{(2)} \colon T^c(\Sigma\ov{A}) \to (\Sigma \ov{A})^{\otimes 2} \to \Sigma \ov{A}.
    \]
    where $\pi_{(n)}$ denotes the projection $T^c(V) \to V^{\otimes n}$. 
    Equipped with the differential $\partial = d_0 + d_1$ and curvature
    \[
    h \colon T^c(\Sigma \ov{A})_2 \xrightarrow{\pi_{(1)}} \Sigma \ov{A}_2 \xrightarrow{\shift^{-1}} \ov{A}_1 \hookrightarrow A_1 \xrightarrow{\partial^A} A_0=R
    \]
    we have that the \textit{bar construction} $B(A) := T^c(\Sigma \ov{A})$ is a connected cDG coalgebra.

    We equip $B(A)$ with a weight grading inherited from the underlying cofree coalgebra
    \[
    B_{(w)}(A) = T^c_{(w)}(\Sigma \ov{A}) = (\Sigma \ov{A})^{\otimes w}
    \]
    and denote elements of weight $w$ by $[a_1|\cdots|a_w]$ for $a_1,\ldots,a_w \in \ov{A}$.
    Each $[a_1|\dots|a_w]$ has degree $w+\sum_{i=1}^w |a_i|$ and the differential and curvature are explicitly given by \[
    \partial[a_1|\dots|a_w]=-\sum_{i=1}^w (-1)^{|[a_1|\dots|a_{i-1}]|}[a_1|\dots|\partial^{\ov{A}}(a_i)|\dots|a_w]-\sum_{j=1}^{w-1} (-1)^{|[a_1|\dots|a_j]|} [a_1|\dots|a_ja_{j+1}|\dots|a_w]
    \] \[
    h[a_1|\dots|a_w]=\begin{cases}
    \partial^A(a), & w=1 \text{ and }a \in A_1 \\
    0, & \text{else}
    \end{cases}.
    \]
    There is a natural map $\pi \colon B(A) \to A$ given by the composition
    \[
    B(A) \xrightarrow{\pi_{(1)}} \Sigma \ov{A} \xrightarrow{\shift^{-1}} \ov{A} \hookrightarrow A.
    \] Explicitly, for $[a_1|\dots|a_w] \in B(A)$ we have \[
    \pi[a_1|\dots|a_w]=\begin{cases}
        a, & w=1 \\
        0, & \text{else}
    \end{cases}.
    \]
\end{chunk}

\begin{chunk}\label{ch_cobar-diff}
    Let $C$ be a connected cDG coalgebra.
    The algebra $T^a(\Sigma^{-1}\ov{C})$ has an induced connected DG algebra structure whose differential is the sum of the derivations uniquely determined by the following maps defined on weight one components
    \[
    \overline{h} \circ \shift \colon T^a_{(1)}(\Sigma^{-1}\ov{C}) \to T^a_{(0)}(\Sigma^{-1}\ov{C}), \qquad -\shift^{-1} \circ \ov{\partial} \circ \shift \colon T^a_{(1)}(\Sigma^{-1}\ov{C}) \to T^a_{(1)}(\Sigma^{-1}\ov{C}),
    \]
    \[
    -(\shift^{-1})^{\otimes 2} \circ  \overline{\Delta} \circ \shift \colon T^a_{(1)}(\Sigma^{-1}\ov{C}) \to T^a_{(2)}(\Sigma^{-1}\ov{C}).
    \]
    With this structure, we define the \textit{cobar construction} of $C$ to be the connected DG algebra $\Omega(C) = T^a(\Sigma^{-1}\ov{C})$. The cobar construction comes equipped with a weight grading induced by the tensor algebra 
    \[
    \Omega_{(w)}(C) = T^a_{(w)}(\Sigma^{-1}\ov{C}) = (\Sigma^{-1}\ov{C})^{\otimes w}.
    \]
    We denote elements of weight $w$ by $\langle c_1 \vert \cdots \vert c_w\rangle$ for $c_1, \ldots , c_w \in \ov{C}$. 
    Each $\langle c_1|\dots|c_w\rangle$ has degree $-w+\sum_{i=1}^w |c_i|$ and the differential is given explicitly on generators $\langle c \rangle$ by \[
    \partial \langle c \rangle= h(c)-\langle \partial^C(c) \rangle-(-1)^{|c_{(1)}|}\langle c_{(1)}|c_{(2)} \rangle
    \] and extended to weight $w$ by the Leibniz rule.
    
    There is a natural $R$-linear map $\iota \colon C \to \Omega(C)$ given by the composition
    \[
    \iota\colon C \to \ov{C} \xra{\shift^{-1}} \Sigma^{-1}\ov{C} = \Omega_{(1)}(C) \hookrightarrow \Omega(C).
    \]
    Explicitly, for $c \in C$ we have
    \[
    \iota(c)=\begin{cases}
        \langle c \rangle, & c \in \ov{C} \\
        0, & c \in C_0
    \end{cases}.
    \]
\end{chunk}

\begin{example} \label{ex:gamma-coalg}
    Let $f_1,\dots f_c \in R$ be a sequence of elements and let $\Gamma=\Gamma(y_1,\dots,y_c)$ be the divided power coalgebra with $|y_i|=2$.
    Equip $\Gamma$ with the curvature determined by $h(y_i)=f_i$ for all $1 \leq i \leq c$.
    
    Since $\Gamma$ admits an $R$-basis of monomials of the form $y^{(H)}$ with degree $2|H|$ for $H \in \BN^c$ we can explicitly describe the algebra generators of the cobar construction $\Omega(\Gamma)$.
    The weight 1 generators $\langle y^{(H)} \rangle$ have degree $2|H|-1$ and the differential is induced by \[
    \partial\langle y_i \rangle=f_i \qquad \partial\langle y^{(H)} \rangle=-\sum_{\substack{I+J=H \\ I,J \neq 0}} \langle y^{(I)}|y^{(J)} \rangle.
    \]
    In particular, for a DG $\Omega(\Gamma)$-module $M$ writing $\sigma^{(H)}$ for multiplication by $\langle y^{(H)} \rangle$ we see $M$ is an $R$-complex together with a family of degree $2|H|-1$ endomorphisms $\sigma^{(H)}\colon M \to M$ satisfying \[
     \partial^M \circ \sigma^{(u_i)}+\sigma^{(u_i)} \circ \partial^M=f_i\cdot \id_M \text{ for standard basis vectors }u_i \text{ and,}
     \] \[
     \partial^M \circ \sigma^{(H)}+\sigma^{(H)} \circ \partial^M=-\sum_{\substack{I+J=H \\ I,J \neq 0}} \sigma^{(I)} \circ \sigma^{(J)} \text{ for }|H| \geq 2.
     \] By setting $\sigma^{(0)}=\partial^M$ and rearranging we see a DG $\Omega(\Gamma)$-module is exactly an $R$-complex $M$ together with a system of higher homotopies in the sense of Eisenbud, see \cite{Eisenbud:1977}.
\end{example}

Since cDG coalgebras are not complexes, there is no notion of a ``quasi-isomorphism" of cDG coalgebras.
Instead, the role is played by weak equivalences.

\begin{definition}
    A morphism of connected cDG coalgebras $\varphi \colon C \to D$ is a \textit{weak equivalence} if the induced map $\Omega(\varphi) \colon \Omega(C) \to \Omega(D)$ is a quasi-isomorphism of DG algebras.
\end{definition}

\begin{example}
    Keeping the notation from \Cref{ex:gamma-coalg}, let $E= K^R(f_1,\dotsc, f_c)$ be the Koszul complex. 
    From \cite[8.11]{Briggs/Cameron/Letz/Pollitz:2025}, we have that $\Gamma$ includes into $B(E)$ via the symmetric tensors generated by the $[e_i]$.
    This map is a morphism of cDG coalgebras and moreover is a weak equivalence. 
    Writing this out, we see that 
    \[
        \Omega(\Gamma) \qiar \Omega(B(E))
    \]
    as DG algebras. 
    We will show in \cref{prop_BarCobar-counit} that the map $\Omega(B(E))$ to $E$ is a quasi-isomorphism and thus there is a map from $\Omega(\Gamma)$ to $E$ that is a quasi-isomorphism.
\end{example}

We now recall the definition of a twisting morphism from a connected cDG coalgebra to a connected DG algebra and its connection to the bar and cobar constructions.

\begin{chunk}\label{ch:DG-twisting-morphism}
    Let $A$ be a connected DG algebra and let $C$ be a connected cDG coalgebra. 
    A twisting morphism is a degree $-1$ map $\tau\colon C \to A$ satisfying the Maurer-Cartan equation 
    \[
    \partial^A \circ \tau+\tau \circ \partial^C+\mu^A \circ (\tau\otimes \tau) \circ \ov{\Delta}{}^C=\eta^A \circ h^C.
    \]
    We denote by $\text{Tw}(C,A)$ the set of twisting morphisms from $C$ to $A$.
    The bar and cobar constructions form an adjoint pair of functors when restricted to the categories of connected DG algebras and connected cDG coalgebras. In particular, there are isomorphisms (see \cite{Lyubashenko:2013})
    \begin{equation*}
    \label{eq:DG-adjunction}
    \Hom_{\text{DG-alg}}(\Omega (C), A) \cong \text{Tw}(C,A) \cong \Hom^{\text{strict}}_{\text{DG-coalg}}(C,B(A)).
    \end{equation*}

    Indeed, given a twisting morphism $\tau \colon C \to A$, by \cref{ch_free-cofree} there exists a unique DG algebra morphism $f^{\tau} \colon \Omega(C) \to A$ such that the diagram commutes
    \[
    \begin{tikzcd}[ampersand replacement=\&,cramped,sep=tiny]
	{\Omega(C)} \&\& \\
	\\
	C \&\& A.
	\arrow["{f^{\tau}}", from=1-1, to=3-3]
	\arrow["\iota", from=3-1, to=1-1]
	\arrow["\tau"', from=3-1, to=3-3]
    \end{tikzcd}
    \]
    Explicitly, on weight $w$, $f^{\tau}$ acts as
    \[
    f^{\tau} \vert_{\Omega_{(w)}(C)} = (\mu^A)^{(w-1)} \circ (\tau \circ \Sigma)^{\otimes w} \ \text{ i.e. } f^\tau\langle c_1|\dots|c_w \rangle=\tau(c_1)\cdots\tau(c_w).
    \]

    Similarly, by \cref{ch_free-cofree} there is a unique strict cDG coalgebra morphism $f_{\tau} \colon C \to B(A)$ making the following diagram commute
    \[
    \begin{tikzcd}[ampersand replacement=\&,cramped,sep=tiny]
	\&\& {B(A)} \\
	\\
	C \&\& A.
	\arrow["\pi", from=1-3, to=3-3]
	\arrow["{f_{\tau}}", from=3-1, to=1-3]
	\arrow["\tau"', from=3-1, to=3-3]
    \end{tikzcd}
    \]
    Explicitly, on weight $w$, $f_{\tau}$ acts as
    \[
    f_{\tau}|_{B(A)_{(w)}} = (\Sigma \circ \tau)^{\otimes w} \circ (\ov{\Delta}{}^C)^{(w-1)} \ \text{ i.e. } \ f_\tau(c)=\sum_{n=1}^w [\tau(c_{(1)})|\dots|\tau(c_{(n)})].
    \]
\end{chunk}

\begin{chunk}
    We say a twisting morphism $\tau\colon C \to A$ is \textit{acyclic} if the cDG coalgebra morphism $f_\tau\colon C \to B(A)$ is a weak equivalence, namely that the DG algebra morphism $\Omega(f_\tau)\colon \Omega(C) \to \Omega B(A)$ is a quasi-isomorphism.
\end{chunk}

\begin{chunk}\label{ch:induced-maps} 
    Using the isomorphisms in \cref{eq:DG-adjunction} applied to $\id \colon \Omega (C) \to \Omega (C)$, we obtain the universal twisting morphism
    $\iota\colon C \to \Omega(C)$ from \cref{ch_cobar-diff} as well as a strict morphism of cDG coalgebras
    \[
    f_{\iota} \colon C \to B \Omega(C).
    \]
    Similarly, taking $\id \colon B(A) \to B(A)$ yields the universal twisting morphism $\pi\colon B(A) \to A$ from \cref{ch_DGbar-diff}
    as well as a morphism of DG algebras
    \[
    f^{\pi} \colon \Omega B(A) \to A.
    \] Note by definition $\Omega(f_\pi)=\id_{\Omega B(A)}$ so $\pi$ is acyclic.
    
    These twisting morphisms are universal in the sense that if $\tau \colon C \to A$ is twisting, then there are commutative triangles

    \[
    \begin{tikzcd}[ampersand replacement=\&,cramped]
	\& C \& {\Omega(C)} \\
	{B(A)} \& A \&.
	\arrow["\iota", from=1-2, to=1-3]
	\arrow["{f_{\tau}}"', from=1-2, to=2-1]
	\arrow["\tau"{description}, from=1-2, to=2-2]
	\arrow["{f^{\tau}}", from=1-3, to=2-2]
	\arrow["\pi"', from=2-1, to=2-2]
    \end{tikzcd}
    \]
\end{chunk}

We now describe the resolution transfer along acyclic twisting morphisms.

\begin{chunk}\label{ch_twisted-tensor}
    Let $A$ be a connected DG algebra, $C$ a connected cDG coalgebra, and $\tau \colon C \to A$ a twisting morphism.
    The total twisted tensor is the complex whose underlying graded module is given by
    \[
    (A \otimes^{\tau}_R C \otimes^{\tau}_R A)^{\natural} = A^{\natural} \otimes_R C^{\natural} \otimes_R A^{\natural}
    \]
    with differential
    \[
    \partial^{\tau} = \partial^{A \otimes C \otimes A} + \big (\id_A \otimes \id_C \otimes \mu(\tau \otimes \id_A) - \mu(\id_A \otimes \tau)\otimes\id_C \otimes \id_A\big) \big(\id_A \otimes \Delta \otimes \id_A \big).
    \]
    For more detail on this construction, see \cite{Windle:2017}. 
    A total twisted tensor comes equipped with a natural augmentation
    \[
    A \otimes^{\tau} C \otimes^{\tau} A \xrightarrow{\mu(\id_A \otimes \epsilon^C \otimes \id_A)} A.
    \]
    
    In particular, the usual bar resolution is realized as the total twisted tensor arising from the universal twisting morphism $B(A) \xrightarrow{\pi} A$
    \[
    A \otimes^{\pi} B(A) \otimes^{\pi} A \qiar A.
    \]
    Similarly, by \cite[6.3]{Briggs/Cameron/Letz/Pollitz:2025}, taking the total twisted tensor arising from the universal  twisting morphism $\iota \colon C \to \Omega(C)$ yields the resolution
    \[
    \Omega(C) \otimes^{\iota} C \otimes^{\iota} \Omega(C) \qiar \Omega(C).
    \]
\end{chunk}

\begin{proposition}\label{prop_BarCobar-counit}
    Let $A$ be a connected DG $R$-algebra that is semiprojective over $R$. Then the map $f^{\pi} \colon \Omega B(A) \to A$ induced by $\pi \colon B(A) \to A$ is a quasi-isomorphism of DG algebras.
\end{proposition}

\begin{proof}
    Let $\fm \subseteq R$ be a maximal ideal and $k = R/\fm$.
    Given the assumptions, it is sufficient to show $\Omega(B(A)) \otimes_R k =\Omega(B(A \otimes_R k)) \to A \otimes_R k$ is a quasi-isomorphism.
    Because the bar and cobar constructions commute with localization, we can assume $R$ is local.
    If $A \otimes_R k$ is an augmented DG algebra, then \[
    f^{\pi} \otimes_R k \colon \Omega(B(A))\otimes_R k=\Omega(B(A\otimes_Rk)) \to A \otimes_R k
    \] is a quasi-isomorphism by \cite[2.3.2]{Loday/Vallette:2012}, so it remains to check when $A \otimes_R k$ is not augmented.

    Let $\partial_1 \colon A_1 \to A_0$ be the first differential of $A$. Then $A \otimes_R k$ is augmented precisely when $\partial_1 \otimes_R k = 0$.
    If $\partial_1 \otimes_R k \neq 0$, then the unit of $A \otimes_R k$ is a boundary of some $\ov{a} \in A_1 \otimes_R k$ so that $A\otimes_R k$ is contractible.
    Similarly, in $\Omega(B(A\otimes_R k))$ we have
    \[
    \partial^{\Omega(B(A\otimes k))} \langle [\ov{a}] \rangle = h([\ov{a}]) = 1
    \]
    where $h \colon B(A) \to A$ is the curvature map obtained from $\partial_1$ (see \Cref{ch_DGbar-diff}). Thus, $\Omega(B(A))\otimes_R k$ is contractible as well, and so $f^{\pi} \otimes_R k$ is a quasi-isomorphism.
\end{proof}

\begin{proposition}\label{prop_DGTwistedTensor}
    Let $A$ be a connected DG $R$-algebra, and $C$ a  connected cDG coalgebra. If $A$ and $C$ are semiprojective and $\tau \colon C \to A$ is an acyclic twisting morphism, then the map 
    \[
    A \otimes_R^{\tau} C \otimes^{\tau}_R A \xrightarrow{\mu(1 \otimes \epsilon^C \otimes 1)} A
    \]
    is a quasi-isomorphism of $A^e$-modules.
\end{proposition}

\begin{proof}
    Because $A \otimes^{\tau}_R C \otimes^{\tau}_R A$ and $A$ are both bounded below and semiprojective as $R$-complexes, it again suffices to show the result is true upon localizing at an arbitrary maximal ideal.

    Assume now $R$ is local so that $A$ and $C$ are bounded below and degreewise free.
    Then we have the $R$-linear homotopy equivalence
    \[\label{eq_TwistedTensorQuasi}
    \Omega(C) \qiar \Omega(B(A)) \qiar A
    \]
    where the second is by \Cref{prop_BarCobar-counit}.
    Thus, we have the commutative diagram of $R$-complexes
    \[
    \begin{tikzcd}[ampersand replacement=\&,cramped,sep=small]
	{\Omega(C) \otimes^{\iota} C \otimes^{\iota} \Omega(C)} \&\& {\Omega(C)} \\
	\\
	{A \otimes^{\tau} C \otimes^{\tau} A} \&\& A
	\arrow["\simeq", from=1-1, to=1-3]
	\arrow["\simeq"', from=1-1, to=3-1]
	\arrow["\simeq", from=1-3, to=3-3]
	\arrow[from=3-1, to=3-3]
    \end{tikzcd}
    \]
    where the left vertical arrow is given by the composition
    \[
    \Omega(C) \otimes^{\iota}_R C \otimes^{\iota}_R \Omega(C)  \xrightarrow{\simeq} A \otimes_{\Omega(C)} \Omega(C) \otimes^{\iota}_R C \otimes^{\iota}_R \Omega(C) \otimes_{\Omega(C)} A \xrightarrow{\cong} A \otimes^{\tau} C \otimes^{\tau} A.
    \]
     We show that this first map is a quasi-isomorphism. While $\Omega(C) \to A$ is only an $R$-linear homotopy equivalence, the above map remains a quasi-isomorphism as $\Omega(C) \otimes^{\iota} C \otimes^{\iota} \Omega(C)$ is semifree as both a left and right $\Omega(C)$-module by \cite[6.3]{Briggs/Cameron/Letz/Pollitz:2025}.
    Upon tensoring with $A$ on the left, the complex remains semifree as a right $\Omega(C)$-module so that we may apply the trick again on the right.
    
    The universality of $\iota$ (see \cref{ch:induced-maps}) then guarantees an $A^e$-linear isomorphism to $A \otimes^{\tau} C \otimes^{\tau} A$. The diagram then commutes because $\Omega(C) \to A$ is a DG algebra map.
    Thus, $A \otimes^{\tau} C \otimes^{\tau} A \to A$ is an $A^e$-linear quasi-isomorphism.
\end{proof}

\begin{chunk}\label{ch:twisted-module-resolution}
    In the setting of \cref{prop_DGTwistedTensor}, let $M$ be a DG $A$-module that is semiprojective over $R$. Then we have
    \[
    A \otimes^{\tau}_R C \otimes^{\tau}_R M \cong A \otimes_R^{\tau} C \otimes^{\tau}_R A \otimes_A M \qiar A \otimes_A M \cong M
    \]
    so that $A \otimes^{\tau}_RC \otimes^{\tau}_R M$ is a semiprojective $A$-resolution of $M$.
\end{chunk}

\begin{example}\label{ex:E_Gam_twist}
    For the Koszul complex $E=K^R(f_1,\dots,f_c)$ and divided power coalgebra on $c$-many degree $2$ generators $\Gamma=\Gamma(y_1,\dots,y_c)$ with curvature $h(y_i)=f_i$, the acyclic twisting morphism $\tau\colon \Gamma \to E$ is given by \[
    \tau(y^{(H)})=\begin{cases}
        e_i, & y^{(H)}=y_i \\
        0, & \text{else}
    \end{cases}.
    \] 
    So the total twisted tensor yields the resolution 
    \[
    E \otimes_R^\tau \Gamma \otimes_R^\tau E \qiar E.
    \]
    This resolution was first noticed in \cite{Cartan:1955} working over the exterior algebra, that is with trivial differential. 
    A construction of this resolution not using twisting morphism can be found in \cite[2.6]{Avramov/Buchweitz:2000a}.
\end{example}

\section{Systems of Higher Homotopies}\label{sec:systems}

The goal of this section is to introduce a general notion of a system of higher homotopies on a complex relative to a fixed cDG coalgebra and build resolutions using these structures, recovering known resolutions in many different settings. 
In addition, we define a derived category for such complexes with systems, and demonstrate how these resolutions induce an equivalence of derived categories between complexes with systems of higher homotopies and DG or $\ai$ modules in the presence of an acyclic twisting morphism.

The approach taken is to show that complexes with systems of higher homotopies relative to $C$ are equivalent to extended comodules over $C$.
The curved Koszul duality of \cite{Positselski:2011} then provides the derived equivalence between extended comodules and DG or $\ai$-modules, and circling this equivalence builds the desired resolutions as a double twisted tensor construction.

One difficulty in working with extended comodules is the existence of curvature.
When working over a commutative base ring that is not a field, the algebras may not be augmented as complexes, meaning there is a differential landing in a multiple of the unit.
Curvature accounts for this lack of augmentation, at the cost of the objects no longer having square-zero differentials.
In particular, the objects are no longer complexes with an additional structure, and so even defining the derived category becomes difficult intrinsically.
The usual workaround is to define the derived category extrinsically by using twisted tensors to pass from extended comodules back to DG or $\ai$ modules, which are again complexes.

By working with systems of higher homotopies instead of extended comodules, our objects are once again complexes with an additional structure so we may provide an intrinsic characterization of the needed derived category that is exactly analogous to the definition for complexes.
Additionally, systems of higher homotopies provide a balance between DG and $\ai$-module structures, in the sense that they exist on all resolutions like $\ai$-module structures but are smaller amounts of data trimming the bar resolution like DG module structures do.

\subsection{Coalgebra Actions and Systems of Higher Homotopies}\label{subsec:systems-category}

This section is dedicated to defining a category of complexes with a system of higher homotopies relative to a cDG coalgebra $C$.

In particular, we also describe how the data of such a system on a complex $M$ can be thought of in three different ways: first as a special twisting morphism $C$ to $\End_R(M)$, second as a DG $\Omega(C)$-module structure, and third as a cDG $C$-comodule structure on $C \otimes_R M$.
It is this final equivalence that allows us to connect systems of higher homotopies to the theory of curved Koszul duality.

We start with the central definition of a system of higher homotopies.

\begin{definition}\label{def:system}
    Let $C$ be a conilpotent connected cDG coalgebra and let $M$ be an $R$-complex.
    A $C$\textit{-action} on $M$ is a twisting morphism $\sigma\colon C \to \End_R(M)$ with $\sigma(1)=\partial^M$.
    We call the pair $(M,\sigma)$ a \textit{system over} $C$.

    Given a $C$-action $\sigma$ and element $c \in C$, let $\sigma^c:=\sigma(c)$ denote the corresponding degree $|c|-1$ $R$-linear endomorphism of $M$.
    Translating the Maurer-Cartan equation shows a $C$-action is equivalent to a family of $R$-linear endomorphisms $\{ \sigma^c \}_{c \in C}$ of degree $|c|-1$ satisfying
    \begin{enumerate}
        \item $\sigma^1=\partial^M$

        \item $\partial^M \circ \sigma^c+(-1)^{|c|}\sigma^c \circ \partial^M=h(c)\id_M-\sigma^{\partial^C(c)}-(-1)^{|c_{(1)}|}\sigma^{c_{(1)}} \circ \sigma^{c_{(2)}}$ for all $c \in \ov{C}$.
    \end{enumerate} We call the family of endomorphisms $\{\sigma^c\}$ satisfying (1) and (2) a \textit{system of higher homotopies on} $M$ \text{with respect to} $C$.
\end{definition}

\begin{remark}
    When $C$ is degreewise free, it suffices to define a system of higher homotopies only on a graded basis of $C$ over $R$.
\end{remark}

\begin{example}\label{ex:classical-systems}
    Let $\Gamma=\Gamma(y_1,\dots,y_c)$ be the divided power coalgebra with $|y_i|=2$, so $\partial^\Gamma=0$. 
    Define the curvature $h\colon \Gamma \to R$ by $h(y_i)=f_i$ some sequence of elements $f_1,\dots,f_c \in R$, so $\Gamma$ is a cDG coalgebra with curvature $h$.
    Restricting to divided power monomials $y^{(H)}=y_1^{(H_1)}\dots y_c^{(H_c)}$ for multiindex $H \in \BN^c$, we see that a system of higher homotopies on an $R$-complex $M$ with respect to $\Gamma$ is a family of endomorphisms $\sigma^{(H)}:=\sigma^{y^{(H)}}$ of degree $2|H|-1$ satisfying \begin{enumerate}
        \item $\sigma^{(0)}=\partial^M$,

        \item $\partial^M \circ \sigma^{(u_i)}+\sigma^{(u_i)} \circ \partial^M=h(y_i)\id_M=f_i\cdot \id_M$ for each standard basis vector $u_i$, and

        \item $\partial^M \circ \sigma^{(H)}+\sigma^{(H)} \circ \partial^M=-\sum\limits_{\substack{I+J=H \\ I,J \neq 0}} \sigma^{(I)} \circ \sigma^{(J)}$ for $|H| \geq 2$.
    \end{enumerate} Hence a system of higher homotopies on $M$ with respect to $\Gamma$ is exactly a system of higher homotopies for the sequence $f_1,\dots,f_c$ in the sense of Eisenbud and Shamash.
\end{example}

The data of a system $(M,\sigma)$ can be repackaged in several different equivalent ways.
From the defining adjunction for twisting morphisms, there is a connection between $C$-actions and DG $\Omega (C)$-module structures, generalizing the observation in \cref{ex:gamma-coalg}.

\begin{proposition}\label{prop:system-to-module}
    A $C$-action on $M$ is equivalent to a DG $\Omega(C)$-module structure on $M$ by $\langle c \rangle \cdot m=\sigma^c(m)$.
\end{proposition}

\begin{proof}
    First suppose $M$ carries a DG $\Omega(C)$-module structure.
    This is equivalent to a morphism of DG algebras $f\colon \Omega(C) \to \End_R(M)$.
    Letting $\iota\colon C \to \Omega(C)$ be the universal twisting morphism we note that $f \circ \iota\colon C \to \End_R(M)$ is a twisting morphism sending $1$ to $0$.
    Hence we can define the $C$-action $\sigma$ by \[
    \sigma^c=\begin{cases}
        \partial^M, & c=1 \\
        f\langle c \rangle, & c \in \ov{C}
    \end{cases}
    \] showing $\sigma^c(m)=f\langle c \rangle(m)=\langle c \rangle \cdot m$. Note that $\sigma$ still satisfies the Maurer-Cartan equation due to \cref{ch:cDG-coalgebra}.

    Conversely, suppose $\sigma\colon C \to \End_R(M)$ is a $C$-action.
    Let $\ov{\sigma}\colon C \to \End_R(M)$ denote the map identical to $\sigma$ except $\ov{\sigma}(1)=0$.
    Then $\ov{\sigma}$ is a twisting morphism and defines the DG algebra morphism $f^\sigma$ from $\Omega(C)$ to $\End_R(M)$ satisfying $f^\sigma \circ \iota=\ov{\sigma}$.
    This DG algebra morphism defines the DG $\Omega(C)$-module structure on $M$ given by \[
    \langle c \rangle \cdot m=\big(f^\sigma \circ \iota(c)\big)(m)=\ov{\sigma}^c(m)=\sigma^c(m)
    \] for $c \in \ov{C}$ as desired.
\end{proof}

Additionally, $C$-actions are equivalent to cDG comodule structures on certain extended comodules.
We recall some basic definitions.

\begin{definition}
    An \textit{extended comodule} over $C$ is a graded $C^\natural$ comodule of the form $C \otimes_R V$ for some graded $R$-module $V$ with the coaction $\Delta^V=\Delta^C \otimes \id_V$. 
\end{definition}

\begin{lemma}\label{lem:system-to-comodule}
    Let $M$ be an $R$-complex, then $(C \otimes_R M, \Delta^M,\partial^\sigma)$ is a cDG $C$-comodule with $M$ as a subcomplex if and only if $(M,\sigma)$ is a system.
\end{lemma}

\begin{proof}
    There is a one-to-one correspondence between coderivations on $C\otimes_R M$ and degree $-1$ $R$-linear maps $\sigma^\dag\colon C \otimes_R M \to M$ given by \begin{align*}
	\partial^{C\otimes M} &\mapsto (\epsilon^C \otimes \id_M) \circ \partial^{C\otimes M} \\
	\sigma^\dag &\mapsto \partial^\sigma:=\partial^C \otimes \id_M+(\id_C \otimes \sigma^\dag) \circ \Delta^M
    \end{align*} see \cite[1.5.13]{Loday/Vallette:2012}. Moreover a direct computation shows $\partial^\sigma \circ \partial^\sigma=(h^C \otimes \id_M) \circ \Delta^M$ if and only if the adjoint morphism $\sigma\colon C \to \End_R(M)$ is a twisting morphism. 
    So the only condition to check is that $\sigma^1=\partial^M$. 
    This is equivalent to showing $\partial^\sigma(1 \otimes m)=1 \otimes \partial^M(m)$, hence $M$ is a subcomplex of $(C \otimes_R M,\partial^\sigma)$ if and only if $\sigma$ is a $C$-action on $M$.
\end{proof}

\begin{notation}
    Given a system $(M,\sigma)$, we denote the corresponding cDG $C$-comodule by $C \otimes_R^\sigma M$.
\end{notation}

To make the association from the previous lemma functorial in a way that recovers curved Koszul duality, we need a compatible definition of morphisms for systems which corresponds to morphisms of extended cDG $C$-comodules under this twisted tensor construction.

\begin{definition} \label{def:morphism-of-systems}
    Given two systems $(M,\sigma)$, $(N,\tau)$ over $C$, a \textit{morphism of systems} $\phi\colon (M,\sigma) \to (N,\tau)$ is a degree $0$ $R$-linear map $\phi\colon C \to \hom_R(M,N)$ whose family of degree $|c|$ $R$-linear maps $ \phi^c\colon M \to N$ for $c \in C$ satisfy \begin{enumerate}
        \item $\phi^1$ is a chain map, and

        \item $\partial^N \circ \phi^c+(-1)^{|c|}\phi^c \circ \partial^M=\phi^{\partial^C(c)}+\phi^1 \circ \sigma^c-\tau^c \circ \phi^1+(-1)^{|c_{(1)}|} \phi^{c_{(1)}} \circ \sigma^{c_{(2)}}-\tau^{c_{(1)}} \circ \phi^{c_{(2)}}$ for all $c \in \ov{C}$.
    \end{enumerate}
    We say that $\phi$ is a \textit{strict morphism of systems} if $\phi^c=0$ for all $c \in \ov{C}$, meaning the data of a strict morphism $\phi\colon (M,\sigma) \to (N,\tau)$ is equivalent to a chain map $\phi^1\colon M \to N$ satisfying $\phi^1 \circ \sigma^c=\tau^c \circ \phi^1$ for all $c \in \ov{C}$.

    Let $\phi\colon (M,\sigma) \to (N,\tau)$ and $\psi\colon (N,\tau) \to (L,\nu)$ be morphisms of systems, then the composition $\psi \circ \phi$ is the morphism $(M,\sigma) \to (L,\nu)$ is given by 
    \[
    (\psi \circ \phi)^1=\psi^1 \circ \phi^1 \qquad \text{and} \qquad (\psi \circ \phi)^c=\psi^1 \circ \phi^c+\psi^c \circ \phi^1+\psi^{c_{(1)}} \circ \phi^{c_{(2)}} \text{ for }c \in \ov{C}.
    \] 
    In particular, the composition of strict morphisms is another strict morphism.
\end{definition}

\begin{notation}\label{ch:extended-comodule-morphisms}
    Another direct computation shows there is a bijection between morphisms of extended comodules $f\colon C \otimes_R V \to C \otimes_R W$ and degree $0$ $R$-linear maps $\phi^\dag\colon C \otimes_R V \to W$ given by 
    \begin{align*}
        f &\mapsto (\epsilon \otimes \id_V) \circ f \\
        \phi^\dag &\mapsto f^\phi:=(\id_C \otimes \phi^\dag) \circ \Delta^V.
    \end{align*} 
    Additionally, we note that the adjoint morphism to $\phi^\dag\colon C \otimes_R V \to W$ is a degree $0$ $R$-linear map $\phi$ from $C$ to $\hom_R(V,W)$. 
    Given $\phi^\dag$, we note
    \[
    f^\phi(c \otimes v)=1 \otimes \phi^c(v)+c \otimes \phi^1(v)+c_{(1)} \otimes \phi^{c_{(2)}}(v)
    \] 
    for $c \in \ov{C}$.
\end{notation}

\begin{lemma}\label{lem:morphism-system-to-comodule}
    Let $(M,\sigma)$ and $(N,\tau)$ be systems over $C$ and let $f^\phi\colon C \otimes_R^\sigma M \to C \otimes_R^\tau N$ be a morphism of extended comodules. Then $f^\phi$ is a cDG comodule morphism restricting to a chain map $M \to N$ if and only if $\phi\colon (M,\sigma) \to (N,\tau)$ is a morphism of systems.
    
    Moreover given the cDG comodule morphisms $C \otimes_R^\sigma M \xrightarrow{f^\phi} C \otimes_R^\tau N \xrightarrow{f^\psi} C \otimes_R^\xi L$ we have $f^\psi \circ f^\phi=f^{\psi \circ \phi}$.
\end{lemma}

\begin{proof}
    Note $f^\phi(1 \otimes m)=1 \otimes \phi^\dag(1 \otimes m)=1 \otimes \phi^1(m)$ hence the restriction of $f^\phi$ to $M$ is the morphism $\phi^1$.
    So $f^\phi$ restricts to a chain map $M \to N$ if and only if $\phi^1$ is a chain map.
    A direct computation then shows $f^\phi \circ \partial^\sigma=\partial^\tau \circ f^\phi$ if and only if $\phi$ satisfies the second condition in \cref{def:morphism-of-systems}.
    
    For the composition, we explicitly see 
    \begin{align*}
    f^\psi \circ f^\phi(c \otimes m)&= f^\psi\big( 1 \otimes \phi^c(m)+c \otimes \phi^1(m)+c_{(1)} \otimes \phi^{c_{(2)}}(m) \big) \\
    &= 1 \otimes \psi^1 \circ \phi^c(m) \\
    &+ 1 \otimes \psi^c \circ \phi^1(m)+c \otimes \psi^1 \circ \phi^1(m)+c_{(1)} \otimes \psi^{c_{(2)}} \circ \phi^1(m) \\
    &+1 \otimes \psi^{c_{(1)}}\circ \phi^{c_{(2)}}(m)+c_{(1)} \otimes \psi^1 \circ \phi^{c_{(2)}}(m)+c_{(1)} \otimes \psi^{c_{(2)}} \circ \phi^{c_{(3)}}(m) \\
    &= 1 \otimes (\psi \circ \phi)^c(m)+\text{higher order terms}
    \end{align*} 
    Since $\phi=(\epsilon \otimes \id_N) \circ f^\phi$, we see applying $\epsilon \otimes \id_L$ to $f^\psi \circ f^\phi$ yields exactly $\psi \circ \phi$ as desired.
\end{proof}

\begin{corollary}
    The composition of morphisms of systems is associative and unital where the identity on a system $(M, \sigma)$ is the strict morphism $\id_{(M,\sigma)}^1=\id_M$.
\end{corollary}

\begin{proof}
    Associativity follows as composition corresponds to the composition of cDG $C$-comodule morphisms, which is associative.
    Moreover the identity on $C \otimes_R^\sigma M$ is given by $\id_{C \otimes_R M}=(\id_C \otimes \epsilon \otimes \id_M) \circ \Delta^M=f^{\epsilon \otimes \id_M}$ and so $\id_{(M,\sigma)}^\dag=\epsilon \otimes \id_M$.
    Restricting to $M$ we see \[
    \id_{(M,\sigma)}^c(m)=\id_{(M,\sigma)}^\dag(c \otimes m)=\epsilon(c) \otimes m
    \] showing $\id_{(M,\sigma)}$ is strict with $\id_{(M,\sigma)}^1=\id_M$ as desired. 
\end{proof}

\begin{definition}
    We let $\mathrm{Ch}(R;C)$ denote \textit{the category of systems over} $C$, that is the category whose objects are systems over $C$ and whose morphisms are morphisms of systems.
\end{definition}

With $\mathrm{Ch}(R;C)$ now well-defined, we can extend the twisted tensor construction into an isomorphism of categories.

\begin{chunk}
    Let $C\textbf{-coMod}^{ext}$ denote the full subcategory of $C\textbf{-coMod}$ generated by extended cDG comodules.
    Define the functor $C \otimes_R^--\colon \mathrm{Ch}(R;C) \to C\mathrm{-coMod}^{ext}$ sending the system $(M,\sigma)$ to the twisted tensor $C \otimes_R^\sigma M$ and the morphism $\phi$ to the morphism $f^\phi$.
\end{chunk}

\begin{proposition}\label{prop:system-comodule-equivalence}
    $C \otimes_R^- -$ is an isomorphism of categories with inverse $U$.
\end{proposition}

\begin{proof}
    Define the backwards functor $U\colon C\textbf{-coMod}^{ext} \to \mathrm{Ch}(R;C)$ by $U(C \otimes_R^\sigma M)=(M,\sigma)$ and $U(f^\phi)=\phi$.
    The claim then follows from \cref{lem:system-to-comodule} and \cref{lem:morphism-system-to-comodule}. 
\end{proof}

The strict morphisms in $\mathrm{Ch}(R;C)$ correspond to DG $\Omega(C)$-module morphisms.

\begin{proposition}\label{prop:system-cobar-module-isomorphism}
    Let $\mathrm{Ch}(R;C)^{str}$ denote the subcategory of $\mathrm{Ch}(R;C)$ consisting of only strict morphisms.
    Define the functor $F\colon \mathrm{Ch}(R;C)^{str} \to \Omega(C)\textbf{-Mod}$ by $F(M,\sigma)=M$ equipped with the DG $\Omega(C)$-module structure from \cref{prop:system-to-module} and $F(\phi)=\phi^1$.
    Then $F$ is an isomorphism of categories.
\end{proposition}

\begin{proof}
    $F$ is well-defined on morphisms as for any strict morphism $\phi\colon (M,\sigma) \to (N,\tau)$ we see \[
    \phi^1(\langle c\rangle \cdot m)=\phi^1 \circ \sigma^c(m)=\tau^c \circ \phi^1(m)=\langle c \rangle \cdot \phi^1(m)
    \] showing $\phi^1$ is $\Omega(C)$-linear.
    Additionally $\phi^1$ is a chain map and hence a morphism of DG $\Omega(C)$-modules.
    Any morphism of DG $\Omega(C)$-modules then defines a strict morphism of systems by the same computation, and thus $F$ is an isomorphism of categories.
\end{proof}

\begin{remark}
    Summarizing the previous two propositions, we have the diagram of functors: 
\[
\begin{tikzcd}[ampersand replacement=\&,cramped]
	{\mathrm{Ch}(R;C)^{str}} \& {\Omega(C)\textbf{-Mod}} \\
	{\mathrm{Ch}(R;C)} \& {C\textbf{-coMod}^{ext}}.
	\arrow["\cong", from=1-1, to=1-2]
	\arrow[hook, from=1-1, to=2-1]
	\arrow["{(\ast)}", hook, from=1-2, to=2-2]
	\arrow["\cong", from=2-1, to=2-2]
\end{tikzcd}
\] 
Note the functor $(\ast)$ is exactly the classical (one-sided) twisted tensor obtained from the universal acyclic twisting morphism $C \hookrightarrow \Omega(C)$, see \cite[2.1.7]{Loday/Vallette:2012}.
\end{remark}

\subsection{Derived Category of Systems}\label{subsec:systems-derived-category}

This section is dedicated to constructing a derived category of systems over $C$.
While the homotopy theory is translated from extended comodules using \cref{prop:system-comodule-equivalence}, we use the natural notion of quasi-isomorphism of the underlying complexes to construct the derived category.

We start by recalling the definition of homotopy for cDG $C$-comodules.

\begin{chunk}
	For two cDG $C$-comodules $M$ and $N$ recall $\hom_C(M,N)$ is a complex under the usual differential, see \cref{ch:comodule-DG-category}.
    Moreover, the set of degree zero cycles $Z_0 \hom_C(M,N)$ consists of exactly the morphisms of cDG $C$-comodules.
	Two cDG comodule morphisms $f,g\colon M \to N$ are then homotopic if $f-g=\partial(s)=\partial^N \circ s+s \circ \partial^M$ for some $s \in \hom_C(M,N)_1$, that is $f-g$ is a boundary.
	The homotopy category of cDG $C$-comodules $\mathrm{K}(C)$ then has the same objects as $C$\textbf{-coMod} but the morphisms are given by $\hom_{\mathrm{K}(C)}(M,N)=H_0 \hom_C(M,N)$, that is morphisms are given by homotopy classes of morphisms of cDG comodules. 
\end{chunk}

Under the isomorphism of categories from \cref{prop:system-comodule-equivalence} we have \[
\hom_{\mathrm{Ch}(R;C)}\Big((M,\sigma),(N,\tau)\Big) \cong \hom_C(C \otimes_R^\sigma M, C \otimes_R^\tau N)_0
\] and so a hom complex can be defined between systems $(M,\sigma)$ and $(N,\tau)$ by translating the complex $\hom_C(C \otimes_R^\sigma M,C \otimes_R^\tau N)$ along these isomorphisms.

\begin{chunk}
	Recall $\hom_R(M,N)$ is an $\End_R(N),\End_R(M)$-bimodule under post/precomposition respectively.
	Let $\lambda^\hom$ and $\rho^\hom$ be the left and right actions on $\hom_R(M,N)$, explicitly \[
	\lambda^\hom(f \otimes g)=f \circ g \qquad \qquad \rho^\hom(g \otimes h)=g \circ h
	\] for $f\colon N \to N$, $g\colon M \to N$, and $h\colon M \to M$.
\end{chunk}

\begin{definition}
	For two systems $(M,\sigma)$ and $(N,\tau)$ define $\hom\big((M,\sigma),(N,\tau)\big)$ to be the complex whose underlying graded module is $\hom_R(C^\natural, \hom_R(M^\natural,N^\natural))$ with the differential \[
	\partial^{\tau,\sigma}(\phi)=-(-1)^{|f|}f \circ \partial^C+\lambda^{\hom} \circ (\tau \otimes f) \circ \Delta^C-(-1)^{|f|}\rho^{\hom} \circ (f \otimes \sigma) \circ \Delta^C.
	\] 
    Note $\partial^{\tau,\sigma}(f)^1=\partial^N \circ f^1-(-1)^{|f|}f^1 \circ \partial^M=\partial(f^1)$ is the differential in $\hom_R(M,N)$ and on a generic $c \in \ov{C}$ we have \begin{align*}
	\partial^{\tau,\sigma}(f)^c&=\partial(f^c)-(-1)^{|f|}f^{\partial^C(c)}+(-1)^{|f|\,|c|}\tau^c \circ f^1-(-1)^{|f|}f^1 \circ \sigma^c\\
	&+(-1)^{|f|\,|c_{(1)}|}\tau^{c_{(1)}} \circ f^{c_{(2)}}-(-1)^{|f|+|c_{(1)}|}f^{c_{(1)}} \circ \sigma^{c_{(2)}}.
	\end{align*}
\end{definition}

\begin{remark}
	Let $\phi\colon C \to \hom_R(M,N)$ be a degree 0 $R$-linear map.
	If $\partial^{\tau,\sigma}(\phi)=0$ then we have $\partial^{\tau,\sigma}(\phi)^1=\partial(\phi^1)=0$ meaning $\phi^1$ is a chain map and similarly for $c \in \ov{C}$ $\partial^{\tau,\sigma}(\phi)^c=0$ which rearranges to the condition \[
	\partial^{\hom}(\phi^c)=\phi^{\partial^C(c)}-\tau^c \circ \phi^1+\phi^1 \circ \sigma^c-\tau^{c_{(1)}} \circ \phi^{c_{(2)}}+(-1)^{|c_{(1)}} \phi^{c_{(1)}} \circ \sigma^{c_{(2)}}
	\] showing $\phi$ is a morphism of systems $(M,\sigma) \to (N,\tau)$.
	Hence $\ker(\partial^{\tau,\sigma}_0)=\hom_{\mathrm{Ch(R;C)}}\big((M,\sigma),(N,\tau)\big)$.
\end{remark}

\begin{lemma}
	Let $(M,\sigma)$ and $(N,\tau)$ be two cDG $C$-comodules, then there is an isomorphism of graded $R$-modules \[
	\Phi\colon \hom\big( (M,\sigma),(N,\tau) \big) \xra{\cong} \hom_C(C \otimes_R^\sigma M,C \otimes_R^\tau N)
	\] given by sending the map $f\colon C \to \hom_R(M,N)$ to the map $(\id_C \otimes f^\dag) \circ \Delta^M$, where $f^\dag\colon C \otimes_R M \to N$ is the adjoint map to $f$.
    Additionally, $\Phi \circ \partial^{\tau,\sigma}=\partial \circ \Phi$.
\end{lemma}

\begin{proof}
	The correspondence from \cref{ch:extended-comodule-morphisms} extends to arbitrary degree maps of extended comodules.
	That is, the same argument shows every map $g\colon C \otimes_R M \to C \otimes_R N$ of satisfying $(\id_C \otimes g) \circ \Delta^M=\Delta^N \circ g$ must have the form $g^f=(\id_C \otimes f^\dag) \circ \Delta^M$ for some map $f^\dag\colon C \otimes_RM \to N$, necessarily of degree $|g|$.
	The morphism $\Phi$ is then obtained by using this correspondence \[\Phi\colon f \mapsto f^\dag \mapsto g^f\] and thus is an isomorphism on the underlying graded modules.
	Moreover a direct computation shows \begin{align*}
	(\epsilon \otimes \id_N) \circ \partial^\tau \circ g^f(c \otimes m)
	&= \partial^N\circ f^c(m)+(-1)^{|f|\,|c|} \tau^c \circ f^1(m)+(-1)^{|f|\,|c_{(1)}|}\tau^{c_{(1)}} \circ f^{c_{(2)}}(m) \\
	(\epsilon \otimes \id_N) \circ g^f \circ \partial^\sigma(c \otimes m)
	&= f^{\partial^C(c)}(m)+f^1 \circ \sigma^c(m)+(-1)^{|c|}f^c \circ \partial^M(m)+(-1)^{|c_{(1)}|}f^{c_{(1)}} \circ \sigma^{c_{(2)}}(m).
	\end{align*} 
    Hence, \begin{align*}
	(\epsilon \otimes \id_N) \circ \partial^{\hom}(g^f)(c &\otimes m)=(\epsilon \otimes \id_N) \circ (\partial^\tau \circ g^f-(-1)^{|f|}g^f \circ \partial^\sigma)(c \otimes m)  \\
	&=\partial^N \circ f^c(m)+(-1)^{|f|\,|c|}\tau^c \circ f^1(m)+(-1)^{|f|\,|c_{(1)}|}\tau^{c_{(1)}} \circ f^{c_{(2)}}(m)-(-1)^{|f|}f^{\partial^C(c)}\\
	&\quad-(-1)^{|f|}f^1 \circ \sigma^c(m)-(-1)^{|f|+|c|}f^c \circ \partial^M-(-1)^{|f|+|c_{(1)}|}f^{c_{(1)}} \circ \sigma^{c_{(2)}}(m) \\
	&= \partial^{\tau,\sigma}(f)^c(m)=\partial^{\tau,\sigma}(f)^\dag(c \otimes m)
	\end{align*} showing that $\partial^{\hom}(g^f)=\partial \circ \Phi(f)=\Phi \circ \partial^{\tau,\sigma}(f)$.
\end{proof}

\begin{corollary}
	$\partial^{\tau,\sigma} \circ \partial^{\tau,\sigma}=0$ and moreover $\hom\big((M,\sigma),(N,\tau)\big)$ is an $R$-complex.
\end{corollary}

The isomorphism then extends to an isomorphism of DG categories.

\begin{corollary}
    $\mathrm{Ch}(R;C)$ is a DG category with hom complex $\hom\big( (M,\sigma),(N,\tau) \big)$.
    Moreover $C \otimes_R^- -$ is an isomorphism of DG categories.
\end{corollary}

Additionally, $\partial^{\tau,\sigma}$ satisfies a Leibniz rule for composition of systems.

\begin{corollary}
    Let $(M,\sigma)$, $(N,\tau)$, and $(L,\nu)$ be systems.
    For morphisms $(M,\sigma) \xra{f} (N,\tau) \xra{g}(L,\nu)$ we have \[
    \partial^{\nu,\sigma}(g \circ f)=\partial^{\nu,\tau}(g) \circ f+(-1)^{|g|}g \circ \partial^{\tau,\sigma}(f).
    \]
\end{corollary}

\begin{proof}
    This follows from the fact that the hom differential of cDG comodules satisfies the analogous Leibniz rule for composition.
\end{proof}

With a hom complex, we can now define an analogous notion of arbitrary degree maps of systems and their homotopy relation.

\begin{definition}
	Let $(M,\sigma)$ and $(N,\tau)$ be two systems.
	A \textit{degree} $d$ \textit{map of systems} $f\colon (M,\sigma) \to (N,\tau)$ is a degree $d$ cycle of $\hom\big( (M,\sigma),(N,\tau) \big)$, and in particular a degree 0 map of systems is exactly a morphism of systems.
	
    We say a map of systems $f$ is \textit{strict} if $f^c=0$ for all $c \in \ov{c}$, so the data of a strict map of systems is exactly a degree $|f|$ chain map $f^1\colon M \to N$ satisfying $(-1)^{|f|}f^1 \circ \sigma^c=(-1)^{|f|\,|c|}\tau^c \circ f^1$.
	
	Two degree $d$ maps of systems $f,g\colon (M,\sigma) \to (N,\tau)$ are \textit{homotopic}, denoted $f \sim g$, if $f-g=\partial^{\tau,\sigma}(s)$ for some $s \in \hom\big( (M,\sigma),(N,\tau) \big)_{d+1}$, that is $f-g$ is a degree $d$ boundary.
    We call $s$ a \textit{nullhomotopy} for $f-g$.
	
	We define the \textit{homotopy category of systems over} $C$ to be the category $\mathrm{K}(R;C)$ whose objects are systems and whose morphisms are homotopy classes of morphisms of systems, i.e. the $0$th homology of the corresponding hom complex.
\end{definition}

\begin{remark}
	If $f,g\colon (M,\sigma) \to (N,\tau)$ are strict maps of systems with $f^1 \sim g^1$ as chain maps $M \to N$, then $f$ and $g$ are homotopic as maps of systems.
	Indeed, letting $\partial(s)=f-g$ then extending $s$ to a strict $R$-linear map $s\colon C \to \hom_R(M,N)$ by $s^1=s$ and $s^c=0$ for $c \in \ov{C}$ we see \[
	\partial^{\tau,\sigma}(s)^1=\partial^{\hom}(s)=f^1-g^1 \qquad \partial^{\tau,\sigma}(s)^c=0=(f-g)^c
	\] showing $\partial^{\tau,\sigma}(s)=f-g$.
	The converse does not immediately hold, as two homotopic strict maps may have nullhomotopies $s$ which are not strict themselves.
\end{remark}

Moreover a natural definition for suspensions and mapping cones can be obtained by pulling back the constructions for cDG comodules. 
This defines a triangulated category structure on $\mathrm{K}(R;C)$.

\begin{definition}
	Let $(M,\sigma)$ be a system, then the \textit{suspension} is the system $(\Sigma M, \shift \sigma)$ defined by the identity $C \otimes_R^{\shift \sigma} \Sigma M \cong \Sigma(C \otimes_R^\sigma M)$, i.e. whose higher homotopies are given by \[
	\shift \sigma^c=-(-1)^{|c|}\shift \circ \sigma^c \circ \shift^{-1}.
	\]
    
	Let $\phi\colon (M,\sigma) \to (N,\tau)$ be a morphism of systems.
	The \textit{mapping cone} is the system $(\cone(\phi),\nu)$ defined by $C \otimes_R^\nu \cone(\phi) \cong \cone(f^\phi)$. Explicitly we have \[
	\cone(\phi):=\cone(\phi^1)=N \oplus \Sigma M \qquad\text{and} \qquad \nu^c=\begin{bmatrix}
		\tau^c & (-1)^{|c|}\phi^c \circ \shift^{-1} \\
		0 & \shift \sigma^c
	\end{bmatrix}.
	\]
\end{definition}

\begin{proposition}
    $\mathrm{K}(R;C)$ is a triangulated category whose exact triangles are isomorphic to cone sequences $(M,\sigma) \xrightarrow{\phi} (N,\tau) \to (\cone(\phi),\nu) \to (\Sigma M,\shift \sigma)$.
\end{proposition}

Thus far, every definition and construction is obtained from $\mathrm{K}(C)$ by translating along the twisted tensor functor.
However to define the derived category of systems, we need a notion of maps which preserve homology and thus provide a definition that is accessible from the systems perspective that is less accessible with cDG comodules.

\begin{definition}
    A morphism of systems $\phi\colon (M,\sigma) \to (N,\tau)$ is a \textit{quasi-isomorphism} if the chain map $\phi^1\colon M \qiar N$ is a quasi-isomorphism. We denote quasi-isomorphisms of systems by $\phi\colon (M,\sigma) \qiar (N,\tau)$.
    
    The \textit{derived category of systems over} $C$ is then the category $\mathrm{D}(R;C)$ obtained by localizing $\mathrm{K}(R;C)$ at the class of quasi-isomorphisms.
\end{definition}

\begin{remark}
    From the definition, we have that $\phi\colon (M,\sigma) \qiar (N,\tau)$ is a quasi-isomorphism of systems if and only if $\cone(\phi)$ is acyclic.
\end{remark}

\subsection{Modeling Systems with Semiprojectives}\label{subsec:obstruction-theory}

This section is dedicated to the technical obstruction-theoretic arguments needed to model the triangulated category structure on $\mathrm{D}(R;C)$. 
The main result of this section is this structure arises from the natural triangulated structure of a homotopy category of ``semiprojective" complexes, see \cref{cor:semiprojectives-model-derived-systems}.
We show systems of higher homotopies on $R$-semiprojective complexes satisfy the usual lifting, existence, and uniqueness properties up to homotopy.
This model of the derived category is easier to work with than the localization definition and will later be used to construct resolutions and demonstrate the desired equivalences of categories.

We start by defining the obstruction maps used in the following arguments, see \cref{ch:semiprojective-coalgebra} for the various notation on semiprojective cDG coalgebras.

\begin{definition}
    Let $C$ be a semiprojective cDG coalgebra and let $M$ be an $R$-complex.
    
    For any degree $-1$ map $\sigma\colon C \to \End_R(M)$ define the \textit{system obstruction} $\obs_\sigma\colon C \to \End_R(M)$ to be the degree $-2$ map given by $\obs_\sigma^1=0$ and \[
    \obs^c_\sigma=h(c)\id_M-\sigma^{\partial^C(c)}-(-1)^{|c_{(1)}|}\sigma^{c_{(1)}} \circ \sigma^{c_{(2)}}
    \] for $c \in \ov{C}$. 
    Note $(M,\sigma)$ is a system if and only if $\sigma^c$ is a nullhomotopy for $\obs_\sigma^c$ for all $c \in C$.

    For two systems $(M,\sigma)$,  $(N,\tau)$ and any $R$-linear map $f\colon C \to\hom_R(M,N) $ define the \textit{map obstruction} $\obs_f\colon C \to \hom_R(M,N)$ to be the degree $|f|-1$ $R$-linear map given by $\obs_f^1=0$ and \[
    \obs_f^c=(-1)^{|f|}f^{\partial^C(c)}+(-1)^{|f|}f^1 \circ \sigma^c-(-1)^{|f|\,|c|}\tau^c \circ f^1+(-1)^{|f|+|c_{(1)}|}f^{c_{(1)}} \circ \sigma^{c_{(2)}}-(-1)^{|f|\,|c_{(1)}|}\tau^{c_{(1)}} \circ f^{c_{(2)}}
    \] for $c \in \ov{C}$.
    Note $\partial^{\tau,\sigma}(f)^c=\partial^{\hom}(f^c)-\obs_f^c$, so $f$ is a map of systems if and only if $f^c$ is a nullhomotopy for $\obs_f^c$ for all $c \in C$.

    Given a map of systems $f\colon (M,\sigma) \to (N,\tau)$ and any degree $|f|+1$ $R$-linear map $s\colon C \to \hom_R(M,N)$ define the \textit{nullhomotopy obstruction} $\obs_{s,f}\colon C \to \hom_R(M,N)$ to be the degree $|f|$ $R$-linear map given by $\obs_{s,f}=f+\obs_s$.
    Note  $s$ is a nullhomotopy for $f$ if and only if $s^c$ is a nullhomotopy for $\obs_{s,f}^c$ for all $c \in C$.
\end{definition}

\begin{notation}
    For each of the obstructions above let $\obs^{(n)}$ denote the restriction to $C_{(n)}$.
\end{notation}

We amalgamate some technical results together in the following lemma.

\begin{lemma}\label{lem:obstruction-chain-maps}
    Let $C$ be a semiprojective cDG coalgebra.
    \begin{enumerate}
        \item For an $R$-complex $M$ and degree $-1$ $R$-linear map $\sigma\colon \cF_n(C) \to \End_R(M)$ satisfying $\partial^{\End}(\sigma^c)=\obs_\sigma^c$ for all $c \in \cF_{n-1}(C)$, the map \[
        \obs^{(n)}_\sigma+\sigma \circ \partial_{(n)}\colon C_{(n)} \to \End_R(M)
        \] is a chain map.

        \item For systems $(M,\sigma)$, $(N,\tau)$ and a degree $0$ $R$-linear map $f\colon \cF_n(C) \to \hom_R(M,N)$ satisfying $\partial^{\hom}(f^c)=\obs_f^c$ for all $c \in \cF_{n-1}(C)$, the map \[
        \obs^{(n)}_f-(-1)^{|f|}f \circ \partial_{(n)}\colon C_{(n)} \to \hom_R(M,N)
        \] is a chain map.

        \item For a map of systems $f\colon (M,\sigma) \to (N,\tau)$ and degree $|f|+1$ $R$-linear map $s\colon \cF_n(C) \to \hom_R(M,N)$ satisfying $\partial^{\hom}(s^c)=\obs_{s,f}^c$ for all $c \in \cF_{n-1}(C)$, the map \[
        \obs_{s,f}^{(n)}-(-1)^{|s|}s \circ \partial_{(n)}\colon C_{(n)} \to \hom_R(M,N)
        \] is a chain map.
    \end{enumerate}
\end{lemma}

\begin{proof}
    These $3$ statements have analogous proofs, so we shall only demonstrate the system obstruction is a chain map.

    Define the degree $-2$ $R$-linear map $\Phi\colon \cF_n(C) \to \End_R(M)$ by \[
    \Phi(c)=\partial^{\End}(\sigma^c)-\obs_\sigma^c=\partial(\sigma^c)+\sigma^{\partial^{\cF_n(C)}(c)}+(-1)^{|c_{(1)}|}\sigma^{c_{(1)}} \circ \sigma^{c_{(2)}}-h(c)\id_M.
    \] A direct computation shows \[
    \partial^{\End} \circ \Phi(c)=\Phi \circ \partial^{\cF_n(C)}(c)-\sigma^{c_{(1)}} \circ \phi(c_{(2)})+(-1)^{|c_{(1)}|}\Phi(c_{(1)}) \circ \sigma^{c_{(2)}}.
    \] Note $\Phi(c)=0$ if and only if $\partial^{\End}(\sigma^c)=\obs_\sigma^c$, hence by assumption $\Phi(c)=0$ for $c \in \cF_{n-1}(C)$. 
    Moreover for $x \in C_{(n)}$ we have $x_{(1)},x_{(2)} \in \cF_{n-1}(C)$ and thus $\partial^{\End} \circ \Phi|_{C_{(n)}}=\Phi \circ \partial_{(n)}$.
    Additionally we have that $\partial^{\cF_n(C)}(x)=\delta_n(x)+\partial
    _{(n)}(x)$ where $\delta_n(x) \in \cF_{(n-1)}(C)$ as well, hence \begin{align*}
        \partial^{\End} \circ \big( \obs^x_\sigma+\sigma \circ \partial_{(n)}(x) \big) &= \partial^{\End} \circ \big(\obs_\sigma^x-\partial^{\End}(\sigma^x)+\sigma \circ \partial_{(n)}(x)\big) \\
        &= \partial^{\End}\circ \sigma \circ \partial_{(n)}(x)-\partial^{\End} \circ \Phi(x) \\
        &=(\partial^{\End} \circ \sigma-\Phi) \circ \partial_{(n)}(x) \\
        &=\obs_\sigma^{(n)} \circ \partial_{(n)}(x) \\
        &=(\obs_\sigma^{(n)}+\sigma \circ \partial_{(n)}) \circ \partial_{(n)}
    \end{align*} showing $\obs_\sigma^{(n)} +\sigma \circ \partial_{(n)}$ is a chain map.
\end{proof}

The following arguments establish the necessary properties for systems $(F,\sigma)$ where $F$ is semiprojective over $R$ to model $\mathrm{D}(R;C)$.
Specifically, this is the existence of a semiprojective model for each system, a lifting property up to homotopy, and uniqueness up to homotopy equivalence.

\begin{proposition}\label{prop:system-semiprojective-lifting}
    Let $C$ be semiprojective and let $\pi\colon (M,\sigma) \qiar (N,\tau)$ be a quasi-isomorphism of systems over $C$ with $\pi^1\colon M \qiar N$ surjective.
    Additionally let $\phi\colon (F,\nu) \to (N,\tau)$ be any morphism of systems where $F$ is $R$-semiprojective.
    Then there exists a morphism of systems $\tilde{\phi}\colon (F,\nu) \to (M,\sigma)$ unique up to homotopy of systems such that $\pi \circ \tilde{\phi}=\phi$.
\end{proposition}

\begin{proof}
    We proceed by induction on weight $n$ to construct maps $\tilde{\phi}_{(\leq n)}\colon \cF_n(C) \to \hom_R(F,M)$ satisfying the following properties: \begin{enumerate}
        \item $\tilde{\phi}_{(\leq n)}$ restricts to $\tilde{\phi}_{(\leq n-1)}$ on $\cF_{n-1}(C)$,

        \item $\partial^{\hom}(\tilde{\phi}_{(\leq n)}^{c})=\obs_{\tilde{\phi}_{(\leq n)}}^c$ for all $c \in \cF_n(C)$, and

        \item $(\pi \circ \tilde{\phi}_{(\leq n)})^c=\phi^c$ for all $c \in \cF_n(C)$.

    \end{enumerate} Given this family of maps we set $\tilde{\phi}=\colim \tilde{\phi}_{(\leq n)}$ to be the desired morphism of systems.

    For the base case recall $\cF_0(C)=R1$ is the free $R$-module generated by the counit $1 \in C$.
    Thus $\tilde{\phi}_{(\leq 0)}$ is entirely defined by $\tilde{\phi}^1_{(\leq 0)}$.
    Let $\tilde{\phi}^1_{(\leq 0)}$ be a lift of the chain map $\phi^1\colon F \to N$ through the surjective quasi-isomorphism $\pi^1\colon M \qiar N$ in the following diagram: \[\begin{tikzcd}[ampersand replacement=\&,cramped]
	\& M \\
	F \& N.
	\arrow["{\pi^1}", "{\simeq}"', from=1-2, to=2-2]
	\arrow["{\tilde{\phi}^1_{(\leq 0)}}", dotted, from=2-1, to=1-2]
	\arrow["{\phi^1}"', from=2-1, to=2-2]
    \end{tikzcd}\] Such a map exists because $F$ is $R$-semiprojective.
    Then we note $\cF_{-1}(C)=0$ so $\tilde{\phi}_{(\leq 0)}$ restricts to $0$ on $\cF_{-1}(C)$, $\partial^{\hom}(\tilde{\phi}_{(\leq 0)}^1)=0=\obs_{\tilde{\phi}_{(\leq 0)}}^1$, and $(\pi \circ \tilde{\phi}_{(\leq 0)})^1=\pi^1\circ \tilde{\phi}_{(\leq 0)}^1=\phi^1$ showing $\tilde{\phi}_{(\leq 0)}$ satisfies the three desired properties.

    For the inductive step, suppose $\tilde{\phi}_{(\leq n)}$ has been constructed satisfying the three properties.
    We note any appropriate $\tilde{\phi}_{(\leq n+1)}$ must have the form \[
    \tilde{\phi}_{(\leq n+1)}=\begin{bmatrix}
        \tilde{\phi}_{(\leq n)} & \tilde{\phi}_{(n+1)}
    \end{bmatrix}\colon \cF_{n+1}(C)=\cF_n(C) \oplus C_{(n+1)} \to \hom_R(F,M)
    \] for some map $\tilde{\phi}_{(n+1)}\colon C_{(n+1)} \to \hom_R(F,M)$ satisfying \[
    \partial^{\hom}(\tilde{\phi}^x_{(n+1)})=\obs^x_{\tilde{\phi}_{(\leq n+1)}}=\tilde{\phi}_{(\leq n)}^{\delta_{n+1}(x)}+\tilde{\phi}_{(n+1)}^{\partial_{(n+1)}(x)}-\sigma^x \circ \tilde{\phi}_{(\leq n)}^1+\tilde{\phi}_{(\leq n)}^1 \circ \nu^x-\sigma^{x_{(1)}} \circ \tilde{\phi}_{(\leq n)}^{x_{(2)}}+(-1)^{|x_{(1)}|}\tilde{\phi}_{(\leq n)}^{x_{(1)}} \circ \nu^{x_{(2)}}
    \] and \[
    \pi^1 \circ \tilde{\phi}_{(n+1)}^x=\phi^x-\pi^x \circ \tilde{\phi}_{(\leq n)}^1-\pi^{x_{(1)}} \circ \tilde{\phi}_{(\leq n)}^{x_{(2)}}
    \] for all $x \in C_{(n+1)}$. 
    Define $f_n=\begin{bmatrix}
        \tilde{\phi}_{(\leq n)} & 0
    \end{bmatrix}$ so \begin{align*}
     \obs^c_{f_n}&=\tilde{\phi}_{(\leq n)}^{\partial^{\cF_n(C)}(c)}-\sigma^c \circ \tilde{\phi}_{(\leq n)}^1+\tilde{\phi}_{(\leq n)}^1 \circ \nu^c-\sigma^{c_{(1)}} \circ \tilde{\phi}_{(\leq n)}^{c_{(2)}}+(-1)^{|c_{(1)}|}\tilde{\phi}_{(\leq n)}^{c_{(1)}} \circ \nu^{c_{(2)}}=\obs^c_{\tilde{\phi}_{(\leq n)}} \\
    \obs_{f_n}^x&=\tilde{\phi}_{(\leq n)}^{\delta_{n+1}(x)}-\sigma^x \circ \tilde{\phi}_{(\leq n)}^1+\tilde{\phi}_{(\leq n)}^1 \circ \nu^x-\sigma^{x_{(1)}} \circ \tilde{\phi}_{(\leq n)}^{x_{(2)}}+(-1)^{|x_{(1)}|}\tilde{\phi}_{(\leq n)}^{x_{(1)}} \circ \nu^{x_{(2)}}
    \end{align*} for $c \in \cF_n(C)$ and $x \in C_{(n+1)}$.
    Since $\partial^{\hom}(f_n^c)=\partial^{\hom}(\tilde{\phi}_{(\leq n)}^c)=\obs_{\tilde{\phi}_{(\leq n)}}^c=\obs_{f_n}^c$ for all $c \in \cF_n(C)$ by the inductive hypothesis,
    \[
    \obs_{f_n}^{(n+1)}-f_n \circ \partial_{(n+1)}=\obs_{f_n}^{(n+1)}\colon C_{(n+1)} \to \hom_R(F,M)
    \] is a chain map by \cref{lem:obstruction-chain-maps}.
    Hence $\obs_{f_n}^{(n+1)}$ is a cycle in $\hom_R\big(C_{(n+1)},\hom_R(F,M)\big)$.
    Set \begin{align*}
        \pi^1_*&\colon \hom_R(F,M) \to \hom_R(F,N) \\
        \pi^1_{**}&\colon \hom_R\big(C_{(n+1)},\hom_R(F,M)\big) \to \hom_R\big(C_{(n+1)}, \hom_R(F,N)\big)
    \end{align*} to be the canonical postcomposition morphisms.
    Since $F$ and $C_{(n+1)}$ are $R$-semiprojective and $\pi^1$ is a surjective quasi-isomorphism, we note $\pi^1_*$ and $\pi^1_{**}$ are both surjective quasi-isomorphisms.
    We then see that \begin{align*}
    \pi^1_{**}(\obs_{f_n}^{(n+1)})(x)&=\pi^1_* \circ \obs_{f_n}^x \\
    &=-\pi^1 \circ \partial^{\sigma,\nu}(f_n)^x \\
    &=-\big(\pi \circ \partial^{\sigma,\nu}(f_n)\big)(x) \\
    &=-\partial^{\tau,\nu}(\pi \circ f_n)^x \\
    &=\partial^{\tau,\nu}(\phi-\pi \circ f_n)^x \\
    &=\partial^{\hom}(\phi-\pi \circ f_n)^x-\obs^x_{\phi-\pi \circ f_n} \\
    &=\partial^{\hom}(\phi-\pi \circ f_n)^x-\obs^x_\phi+\pi \circ \obs^x_{f_n} \\
    &=\partial^{\hom}(\phi-\pi \circ f_n)^x-\obs^x_\phi+\obs^x_\phi \\
    &=\partial^{\hom}(\phi-\pi \circ f_n)
    \end{align*} showing $\pi^1_{**}(\obs_{f_n}^{(n+1)})=\partial^{\hom}(\phi-\pi \circ f_n)$, i.e. that $\pi^1_{**}(\obs_{f_n}^{(n+1)})$ is a boundary.
    Since $\obs_{f_n}^{(n+1)}$ is a cycle and $\pi^1_{**}(\obs_{f_n}^{(n+1)})$ is a boundary, we have $\obs_{f_n}^{(n+1)}$ is also a boundary.

    Let $\alpha\colon C_{(n+1)} \to \hom_R(F,M)$ be a nullhomotopy for $\obs_{f_n}^{(n+1)}$, then we see \[
    \partial^{\hom}(\pi^1_* \circ \alpha)=\pi^1_* \circ \partial^{\hom}(\alpha)=\pi^1_* \circ \obs_{f_n}^{(n+1)}=\pi^1_{**}(\obs_{f_n}^{(n+1)})=\partial^{\hom}(\phi-\pi \circ f_n)
    \] hence $\phi-\pi \circ f_n-\pi^1_* \circ \alpha$ is a chain map from $C_{(n+1)}$ to $\hom_R(F,N)$. Note $\pi \circ f_n$ is nonzero on $C_{(n+1)}$ as \[
    (\pi \circ f_n)^x=\pi^1 \circ f_n^x+\pi^x \circ f_n^1+\pi^{x_{(1)}} \circ f_n^{x_{(2)}}=\pi^x \circ \tilde{\phi}_{(\leq n)}^1+\pi^{x_{(1)}} \circ \tilde{\phi}_{(\leq n)}^{x_{(2)}}.
    \]
    
    We then note there is a chain map $\beta\colon C_{(n+1)} \to \hom_R(F,M)$ unique up to $R$-linear homotopy making the following diagram commute: \[\begin{tikzcd}[ampersand replacement=\&,cramped]
	\&\& {\hom_R(F,M)} \\
	{C_{(n+1)}} \&\& {\hom_R(F,N)}
	\arrow["{\pi^1_*}", "{\simeq}"', two heads, from=1-3, to=2-3]
	\arrow["\beta", dotted, from=2-1, to=1-3]
	\arrow["{\phi-\pi \circ f_n-\pi^1_* \circ \alpha}"', from=2-1, to=2-3]
    \end{tikzcd}\] so $\pi^1_* \circ \beta=\phi-\pi \circ f_n-\pi^1_* \circ \alpha$ i.e. $\pi^1_* \circ (\alpha+\beta)=\phi-\pi \circ f_n$.
    Define $\tilde{\phi}_{(n+1)}=\alpha+\beta\colon C_{(n+1)} \to \hom_R(F,M)$ and set $\tilde{\phi}_{(\leq n+1)}=\begin{bmatrix}
    \tilde{\phi}_{(\leq n)} & \tilde{\phi}_{(n+1)}
    \end{bmatrix}$.
    Then we see \[
    \partial^{\hom}(\tilde{\phi}_{(n+1)})=\partial^{\hom}(\alpha)+\partial^{\hom}(\beta)=\obs_{f_n}^{(n+1)}
    \] and evaluating at $x \in C_{(n+1)}$ we see \[
    \partial^{\hom}(\tilde{\phi}_{(n+1)}^x)-\tilde{\phi}_{(n+1)}^{\partial_{(n+1)}(x)}=\tilde{\phi}_{(\leq n)}^{\delta_{n+1}(x)}-\sigma^x \circ \tilde{\phi}_{(\leq n)}^1+\tilde{\phi}_{(\leq n)}^1 \circ \nu^x-\sigma^{x_{(1)}} \circ \tilde{\phi}_{(\leq n)}^{x_{(2)}}+(-1)^{|x_{(1)}|}\tilde{\phi}_{(\leq n)}^{x_{(1)}} \circ \nu^{x_{(2)}}
    \] showing $\partial^{\hom}(\tilde{\phi}^x_{(n+1)})=\obs_{\tilde{\phi}_{(\leq n+1)}}^x$ and thus $\partial^{\hom}(\tilde{\phi}_{(\leq n+1)}^c)=\obs^c_{\tilde{\phi}_{(\leq n+1)}}$ for all $c \in \cF_{n+1}(C)$.
    Finally we see \[
    (\pi \circ \tilde{\phi}_{(\leq n+1)})^x=\pi^1 \circ \tilde{\phi}_{(n+1)}^x+\pi^x \circ \tilde{\phi}_{(\leq n)}^1+\pi^{x_{(1)}} \circ \tilde{\phi}_{(\leq n)}^{x_{(2)}}=(\phi-\pi \circ f_n)^x+(\pi \circ f_n)^x=\phi^x
    \] making $\tilde{\phi}_{(\leq n+1)}$ the desired map for induction.

    For uniqueness, let $\psi\colon (F,\nu) \to (M,\sigma)$ be a morphism of systems with $\pi \circ \psi=\phi$ and set $\theta=\tilde{\phi}-\psi$, so $\theta$ is a morphism of systems with $\pi \circ \theta=0$.
    An analogous argument constructs maps $s_{(\leq n)}\colon \cF_n(C) \to \hom_R(F,M)$ satisfying the following properties: \begin{enumerate}
        \item $s_{(\leq n)}$ restricts to $s_{(\leq n-1)}$ on $\cF_{n-1}(C)$,

        \item $\partial^{\hom}(s_{(\leq n)}^{c})=\obs_{s_{(\leq n)},\theta}^c$ for all $c \in \cF_n(C)$, and

        \item $(\pi \circ s_{(\leq n)})^c=0$ for all $c \in \cF_n(C)$.

    \end{enumerate} Given this family of maps $s=\colim s_{(\leq n)}$ is the desired nullhomotopy for $\theta=\tilde{\phi}-\psi$ showing $\tilde{\phi} \sim \psi$ and thus $\tilde{\phi}$ is unique up to homotopy of systems.
\end{proof}

This lifting property is exactly analogous to the usual lifting property for semiprojective $R$-complexes.

\begin{definition}
    A system $(F,\sigma)$ is called \textit{semiprojective} if $F$ is $R$-semiprojective.
    A \textit{semiprojective resolution} of a system $(M,\sigma)$ is a quasi-isomorphism $\epsilon\colon (F,\tilde{\sigma}) \qiar (M,\sigma)$ where $(F,\tilde{\sigma})$ is semiprojective and $\epsilon^1$ is surjective.
\end{definition}

\begin{proposition}\label{prop:system-resolution-exists}
    Every system $(M,\sigma)$ admits a semiprojective resolution $\epsilon\colon (F,\tilde{\sigma}) \to (M,\sigma)$.
    Moreover $F$ and $\tilde{\sigma}$ can be chosen so that $\epsilon$ is strict.
\end{proposition}

\begin{proof}
    Let $\epsilon\colon F \qiar[R] M$ be a surjective quasi-isomorphism where $F$ is $R$-semiprojective. 
    An analogous argument as above proceeds by induction on weight $n$ to construct maps $\tilde{\sigma}_{(\leq n)}\colon \cF_n(C) \to \End_R(F)$ satisfying the following properties: \begin{enumerate}
        \item $\tilde{\sigma}_{(\leq n)}$ restricts to $\tilde{\sigma}_{(\leq n-1)}$ on $\cF_{n-1}(C)$,

        \item $\partial^{\End}(\tilde{\sigma}_{(\leq n)}^{c})=\obs_{\tilde{\sigma}_{(\leq n)}}^c$ for all $c \in \cF_n(C)$, and

        \item $\epsilon \circ \tilde{\sigma}^c_{(\leq n)}=\sigma^c \circ \epsilon$ for all $c \in \cF_n(C)$.
        
    \end{enumerate} Given this family of maps we set $\tilde{\sigma}=\colim \tilde{\sigma}_{(\leq n)}$ to be the desired system of higher homotopies on $F$, noting by construction $\epsilon\colon (F,\tilde{\sigma}) \to (M,\sigma)$ is a strict quasi-isomorphism with $\epsilon^1$ surjective.
\end{proof}

\begin{remark}
    If $C$ is semifree, meaning each $\cF_n(C)/\cF_{n-1}(C)$ is semifree, then the above argument can be done elementwise on a basis for $C$ over $R$.
    This argument is then a generalization of Eisenbud's proof of the existence of a system of higher homotopies \cite{Eisenbud:1977}
\end{remark}

The uniqueness component of \cref{prop:system-semiprojective-lifting} then shows semiprojective resolutions are unique up to homotopy equivalence.

\begin{corollary}\label{cor:system-semiprojective-quasi-to-homotopy}
    Let $\phi\colon (F,\sigma) \qiar (G,\tau)$ be a quasi-isomorphism of semiprojective systems.
    Then $\phi$ is a homotopy equivalence, meaning there is a morphism of systems $\psi\colon (G,\tau) \to (F,\sigma)$ such that $\psi \circ \phi \sim \id_{(F,\sigma)}$ and $\phi \circ \psi \sim \id_{(G,\tau)}$.
    In particular every semiprojective resolution of a fixed system are homotopy equivalent.
\end{corollary}

\begin{proof}
    Let $(X,\nu)=\cone(\id_{\Sigma^{-1}(G,\tau)}$, then note $(X,\nu)$ is contractible as $\id_{\Sigma^{-1}(G,\tau)}$ is a homotopy equivalence of systems and the analogous proof for complexes shows the cone of a homotopy equivalence is contractible. 
    Hence $(F,\sigma)$ is homotopy equivalent to $(F \oplus X, \sigma \oplus \nu)$.
    Moreover there is a projection $p\colon (X,\nu) \to (G,\tau)$, so consider the morphism $\begin{bmatrix}
        \phi & p
    \end{bmatrix}\colon (F \oplus X,\sigma \oplus \nu) \to (G,\tau)$.
    The underlying chain map is surjective, and precomposing with $(F,\sigma) \qiar (F \oplus X, \sigma \oplus \nu)$ yields $\phi$ so the two-out-of-three property for quasi-isomorphisms shows $\begin{bmatrix}
        \phi & p
    \end{bmatrix}$ is also a quasi-isomorphism.
    Hence by replacing $(F,\sigma)$ with $(F \oplus X,\sigma \oplus \nu)$ and $\phi$ by $\begin{bmatrix}
        \phi & p
    \end{bmatrix}$ we may assume $\phi^1$ is surjective.

    By \cref{prop:system-semiprojective-lifting} we can define $\psi\colon (G,\tau) \to (F,\sigma)$ through the following diagram: \[
    \begin{tikzcd}[ampersand replacement=\&,cramped]
	\& {(F,\sigma)} \\
	{(G,\tau)} \& {(G,\tau)}.
	\arrow["\phi", "{\simeq}"', two heads, from=1-2, to=2-2]
	\arrow["\psi", dotted, from=2-1, to=1-2]
	\arrow["{\id_{(G,\tau)}}"', from=2-1, to=2-2]
    \end{tikzcd}
    \] In particular, $\psi$ is unique up to homotopy of systems, is a quasi-isomorphism, and $\phi \circ \psi=\id_{(G,\tau)}$ directly.
    We then note $\phi \circ \psi \circ \phi=\phi$, however $\id_{(F,\sigma)}$ is another morphism of systems with $\phi \circ \id_{(F,\sigma)}=\phi$.
    Hence by uniqueness we have $\psi \circ \phi \sim \id_{(F,\sigma)}$ showing $\psi$ is a homotopy inverse to $\phi$ as desired.

    Finally, if $(F,\sigma)$ and $(G,\tau)$ are two semiprojective resolutions of a system, then \cref{prop:system-semiprojective-lifting} constructs a morphism $\phi\colon (F,\sigma) \to (G,\tau)$ which is necessarily a quasi-isomorphism by the two-out-of-three property, so the homotopy equivalence follows from the above argument.
\end{proof}

We can now model $\mathrm{D}(R;C)$ using the full subcategory of $\mathrm{K}(R;C)$ generated by semiprojective systems.

\begin{corollary}\label{cor:semiprojectives-model-derived-systems}
    Let $\mathrm{K}^{sp}(R;C)$ be the full subcategory of $\mathrm{K}(R;C)$ generated by semiprojective systems.
    If $C$ is semiprojective then $\mathrm{D}(R;C)$ is equivalent to $\mathrm{K}^{sp}(R;C)$ as triangulated categories.
\end{corollary}

\begin{proof}
    This proof is formal and follows exactly the same argument as showing $\mathrm{D}(R)$ is equivalent to the full subcategory of $\mathrm{K}(R)$ generated by semiprojective complexes.
\end{proof}

\subsection{Equivalence Along Acyclic Twisting Morphisms}\label{subsec:DG-equivalence}

With a more functional model of $\mathrm{D}(R;C)$, our goal is to show acyclic twisting morphisms $\tau\colon C \to A$ from semiprojective cDG coalgebras $C$ to connected semiprojective DG algebras $A$ induce an equivalence of derived categories between systems over $C$ and DG $A$-modules.
Moreover we explicitly describe the resolutions built from this equivalence, and connect them back to the various resolutions described in the introduction.

We start by describing how DG module structures induce a system of higher homotopies.

\begin{chunk} \label{ch:induced-system}
    Let $C$ be a connected cDG coalgebra, $A$ a connected DG algebra, and $\tau\colon C \to A$ a twisting morphism.
    Recall $\tau$ induces the DG algebra morphism $f^\tau\colon \Omega(C) \to A$ and every DG $A$-module $M$ is exactly a DG algebra morphism $\lambda^M\colon A \to \End_R(M)$.
    Define the restriction of scalars functor $\tau_*\colon A\textbf{-Mod} \to \mathrm{Ch}(R;C)$ by $\tau_*(M)=(M,\lambda^M \circ f^\tau)$ on objects and $\tau_*(\phi)=\phi$ on morphisms, noting $\tau_*(\phi)$ is the strict morphism of systems with $\tau_*^1(\phi)=\phi$. 
    By definition the system on $\tau_*(M)$ is given by $\sigma^c(m)=\tau(c)\cdot m$ for $c \in \ov{C}$. 
\end{chunk}

\begin{notation}
    We call this system of higher homotopies the \textit{induced system on} $M$ \textit{from} $\tau$.
\end{notation}

\begin{example}\label{ex:DG-Koszul-induced-system}
    Let $\tau\colon \Gamma \to E$ be the acyclic twisting morphism form the divided power coalgebra to the Koszul complex.
    For a DG $E$-module $M$ the corresponding induced system $\sigma$ is given by \[
    \sigma^{(H)}(m)=\begin{cases}
        \partial^M(m), & H=0 \\
        e_i \cdot m, & H=u_i \text{ is a standard basis vector} \\
        0, & |H| \geq 2
    \end{cases}
    \] showing all higher homotopies vanish.
    This is exactly the standard system of higher homotopies equipped on a DG $E$-module in the complete intersection setting (see \cite{Eisenbud:1977}).
\end{example}

We now present a functorial construction which converts a system into a DG $A$-module.

\begin{construction}
    Let $C$ be a connected cDG coalgebra, $A$ a connected DG algebra, and $\tau\colon C \to A$ a twisting morphism.
    For a system $(F,\sigma)$ define the DG $A$-module $\mathrm{Sh}^\tau(F,\sigma)=A \otimes_R^\tau C \otimes_R^\sigma F$ with the differential \[
    \partial^A \otimes \id_C \otimes \id_F+\id_A\otimes \partial^C \otimes \id_F+\big(\id_A \otimes \id_C \otimes \sigma^\dag-\mu(\id_A \otimes \tau) \otimes \id_C \otimes \id_F \big) \circ (\id_A \otimes \Delta \otimes \id_F).
    \]
    Then $\mathrm{Sh}^\tau$ can be extended to a functor $\mathrm{Sh}^\tau\colon \mathrm{Ch}(R;C) \to A\textbf{-Mod}$ by sending the morphism of systems $\phi$ to the $A$-linear map $\id_A \otimes f^\phi$.
\end{construction}

\begin{lemma}\label{lem:cobar-system-derived-equivalence}
    Let $C$ be a semiprojective cDG coalgebra.
    Let $\iota\colon C \hookrightarrow \Omega(C)$ denote the universal acyclic twisting morphism.
    Then the functors $\iota_*$ and $\mathrm{Sh}^\iota$ descend to derived functors and form an equivalence of triangulated categories $\mathrm{Sh}^\iota\colon \mathrm{D}(R;C) \leftrightarrow \mathrm{D}(\Omega(C)):\!\iota_*$.
\end{lemma}

\begin{proof}
    We model each derived category with its respective homotopy category of semiprojectives.

    Since $C$ is semiprojective we note $\Omega(C)$ is also semiprojective over $R$, hence any $\Omega(C)$-semiprojective DG module is semiprojective over $R$. 
    So $\tau_*(G)$ is a semiprojective system showing $\tau_*\colon \mathrm{K}^{sp}(\Omega(C)) \to \mathrm{K}^{sp}(R;C)$ is well-defined.
    
    Given a semiprojective system $(F,\sigma)$ we note $F$ is a DG $\Omega(C)$-module by \cref{prop:system-to-module} and a direct comparison shows $\mathrm{Sh}^\iota(F,\sigma)$ is the same DG $\Omega(C)$-module as the double twisted tensor $\Omega(C) \otimes_R^\iota C \otimes_R^\iota F$ from \cref{ch:twisted-module-resolution}.
    Thus $\mathrm{Sh}^\iota(F,\sigma) \cong \Omega(C) \otimes_R^\iota C \otimes_R^\iota F$ is an $\Omega(C)$-semiprojective resolution of $F$, so
    $\mathrm{Sh}^\iota\colon \mathrm{K}^{sp}(R;C) \to \mathrm{K}^{sp}(A)$ is well-defined.
    
    We also have $\iota_* \circ \mathrm{Sh}^\iota(F,\sigma) \qiar (F,\sigma)$ is a strict quasi-isomorphism of semiprojective systems and thus is a homotopy equivalence, i.e. isomorphism in the category.
    Moreover for any semiprojective DG $\Omega(C)$-module $G$ we have $\mathrm{Sh}^\iota\circ \iota_*(G) \qiar G$ is an $\Omega(C)$-semiprojective resolution and thus is also a homotopy equivalence.
    By fixing resolutions these maps can be chosen to be natural, showing $\mathrm{Sh}^\iota$ and $\iota_*$ are inverse equivalences of categories.

    A direct computation shows both $\iota_*$ and $\mathrm{Sh}^\iota$ preserve suspensions and cones, and thus are triangulated functors.
\end{proof}

\begin{theorem}\label{thm:DG-derived-equivalence}
    Let $C$ be a semiprojective cDG coalgebra, $A$ a connected semiprojective DG algebra, and $\tau\colon C \to A$ an acyclic twisting morphism.

    Then the functors $\tau_*$ and $\mathrm{Sh}^\tau$ descend to derived functors and form the equivalence of triangulated categories $\mathrm{Sh}^\tau\colon \mathrm{D}(R;C) \leftrightarrow \mathrm{D}(A):\!\tau_*$.
\end{theorem}

\begin{proof}
    Let $f^\tau\colon \Omega(C) \qiar A$ be the induced quasi-isomorphism of DG algebras. 
    Then $f_\tau$ induces the triangulated equivalence $A \lotimes_{\Omega(C)}-\colon \mathrm{D}(\Omega(C)) \leftrightarrow \mathrm{D}(A):\!f^\tau_*$.
    Moreover we see $\mathrm{Sh}^\tau=A \lotimes_{\Omega(C)} \mathrm{Sh}^\iota$ and $\tau_*=\iota_* \circ f^\tau_*$ are compositions of triangulated equivalences and thus are inverse equivalences themselves.
\end{proof}

\begin{remark}
    The derived equivalence above also factors through the Koszul duality equivalence between cDG $C$-comodules and DG $A$-modules in the following way: \[
    \mathrm{K}^{sp}(R;C) \cong \mathrm{K}^{sp}(C) \equiv \mathrm{K}^{sp}(A)
    \] where we see the semiprojective system $(F,\sigma)$ is sent to the objects \[
    (F,\sigma) \mapsto C \otimes_R^\sigma F \mapsto A \otimes_R^\tau C \otimes_R^\sigma F=\mathrm{Sh}^\tau(F,\sigma).
    \]
\end{remark}

The derived equivalence produces the following resolution transfer for DG modules.

\begin{corollary}\label{cor:DG-system-resolution}
    Let $C$ be a semiprojective cDG coalgebra, $A$ a connected semiprojective DG algebra, and $\tau\colon C \to A$ an acyclic twisting morphism.

    For a DG $A$-module $M$, let $\pi\colon (F,\sigma) \qiar \tau_*(M)$ be a strict semiprojective resolution, which exists by \cref{prop:system-resolution-exists}.
    Then $p\colon \mathrm{Sh}^\tau(F,\sigma) \to M$ given by \[
    p(a \otimes c \otimes f)=a\cdot \epsilon^C(c)\cdot \pi(f)=\begin{cases}
        a\pi(f), & c=1 \\
        0, & c \in \ov{C}
    \end{cases}
    \] is an $A$-semiprojective resolution of $M$.
\end{corollary}

\begin{proof}
    This follows immediately from the fact that $\mathrm{Sh}^\tau(F,\sigma) \simeq \mathrm{Sh}^\tau \circ \tau_*(M) \simeq M$ from \cref{thm:DG-derived-equivalence} and the formula for $p$ from \cref{ch:twisted-module-resolution}.
\end{proof}

We also obtain a resolution transfer over certain quotients of rings.

\begin{corollary}\label{cor:DG-ring-resolution}
    Let $R \to S$ be a quotient of commutative rings with $A \qiar S$ an $R$-semiprojective resolution supporting a DG algebra structure.
    Suppose there exists a semiprojective cDG coalgebra $C$ with an acyclic twisting morphism $\tau\colon C \to A$.
    
    Let $M$ be an $S$-module, thought of as a trivial DG $A$-module, and let $\pi\colon (F,\sigma) \qiar \tau_*(M)$ be a strict semiprojective resolution of systems from \cref{prop:system-resolution-exists}.
    Then the complex $S \otimes_R C \otimes_R F$ with the differential \[
    \id_S \otimes \partial^C \otimes \id_F+(\id_S \otimes \id_C \otimes \sigma^\dag) \circ (\id_S \otimes \Delta \otimes \id_F)
    \] is an $S$-projective resolution of $M$ via the $S$-linear map $p$ defined by \[
    p(s \otimes c \otimes f)=s\cdot \epsilon^C(c) \cdot \pi(f)=\begin{cases}
        s\pi(f), & c=1 \text{ and }f \in F_0 \\
        0, & c \in \ov{C}
    \end{cases}.
    \]
\end{corollary}

\begin{proof}
    From \cref{cor:DG-system-resolution} we note $\mathrm{Sh}^\tau(F,\sigma)$ is an $A$-semiprojective resolution of $M$.
    Reducing coefficients along $A \qiar S$ yields the desired $S$-resolution.
\end{proof}

\begin{example}\label{ex:ES-resolution}
    Let $\tau\colon \Gamma \to E$ be the acyclic twisting morphism from the divided power coalgebra to the Koszul complex on a sequence $f_1,\dots,f_c \in R$.

    When $f_1,\dots,f_c$ forms an $R$-regular sequence, that is when $E \qiar S=R/(f_1,\dots,f_c)$ is a resolution of a complete intersection morphism, for an $S$-module $M$ fix an $R$-projective resolution $F \qiar M$.
    Recall any $\Gamma$-action $\sigma$ on $F$ lifting the induced system on $M$ from $\tau$ is exactly a system of higher homotopies in the classical sense of Eisenbud and Shamash (see \cref{ex:classical-systems}).
    Moreover the resulting resolution $S \otimes_R \Gamma \otimes_R F \qiar M$ has the differential \[
    \partial(s \otimes y^{(H)} \otimes f)=\sum_{I+J=H}s \otimes y^{(I)} \otimes \sigma^{(J)}(f)=\sum_{J \in \BN^c} s \otimes \chi^Jy^{(H)} \otimes \sigma^{(J)}(f)
    \] where $\chi^{J} \in \hom_R(\Gamma,R)=R[\chi_1,\dots,\chi_c]$ is the element dual to $y^{(J)}$. 
    Hence $\mathrm{Sh}^\tau(F,\sigma)$ is exactly the resolution from \cite{Eisenbud:1977}.

    More generally when the sequence is not-necessarily regular and $M$ is any DG $E$-module, if $F$ is chosen to support a DG $E$-module structure, namely it is a Koszul resolution of $M$, then the induced action on $F$ gives the resulting DG $E$-module resolution \[
    \mathrm{Sh}^\tau(F,\sigma)=E \otimes_R \Gamma \otimes_R F \qiar M
    \] the differential \[
    \partial(e \otimes y^{(H)} \otimes f)=\partial(e) \otimes y^{(H)} \otimes f+(-1)^{|e|}\sum_{i=1}^c e \otimes \chi_iy^{(H)} \otimes e_i\cdot f-e\cdot e_i \otimes \chi_i y^{(H)} \otimes f
    \] making it the universal resolution from \cite{Avramov/Buchweitz:2000a}.
\end{example}

\begin{example}
    Every connected and semiprojective DG algebra $A$ admits the universal acyclic twisting morphism $\pi\colon B(A) \to A$.
    Thus for any DG $A$-module $M$ and $R$-free resolution $F \qiar M$ there is a system of higher homotopies on $F$ over $B(A)$ such that $\mathrm{Sh}^\pi(F,\sigma)=A \otimes_R^\pi B(A) \otimes_R^\sigma F$ is a semiprojective resolution of $M$.
    If $F$ is a DG $A$-module and $\sigma$ is the induced system this recovers the bar resolution from \cite{Iyengar:1997}.
\end{example}

\subsection{Equivalence for $\ai$-Algebras}\label{subsec:ainfinity-equivalence}

The goal of this section is two-fold, first to provide an interpretation of systems as $\ai$-module structures and second to extend the resolution transfer presented before from DG algebras to $\ai$-algebras.

$\ai$-algebras and modules were first studied by Stasheff in \cite{Stasheff1963I} and can be thought of as DG algebras/modules where associativity holds only up to a specified family of nullhomotopies.
For our purposes, the main utility of $\ai$-structures is that they exist on any $R$-semiprojective resolution \cite{Burke:2015, Letz:2025}.
In particular, in the setting of Noetherian local rings these $\ai$-structures exist on minimal resolutions, which is in contrast to the potential non-existence of DG structures \cite{Avramov:1981}.
Developing a resolution transfer for $\ai$-structures allows one to use minimal $R$-free resolutions, at the cost of requiring potentially infinitely many higher operations.
However for bounded resolutions these operations must eventually vanish, such as when working over a regular local ring, and so a resolution transfer using finite data and minimal resolutions is occasionally possible.
Additionally, $\ai$-algebra structures are used in the definition of Koszul homomorphisms in \cite{Briggs/Cameron/Letz/Pollitz:2025}.
The function of systems in this story is to further reduce the data of an $\ai$-structure to the bare essentials, see \cref{prop:ainfinity-from-system}.

We start by reviewing the classical definition of an $\ai$-algebra.

\begin{chunk}
    An $\ai$ $R$-algebra $A$ is an infinite tuple $(A^\natural,m_1^A,\dots,m_n^A,\dots)$ consisting of a graded $R$-module $A^\natural$ and a family of $R$-linear higher multiplications $m_n\colon A^{\otimes n} \to A$ of degree $n-2$ for $n \geq 1$ satisfying the Stasheff identities 
    \[
    \sum_{s=1}^n\sum_{r+s+t=n}(-1)^{r+st}m_{r+1+t}^A\left(\id_A^{\otimes r}\otimes m_s^A \otimes \id_A^{\otimes t}\right)=0.
    \] $A$ is strictly unital if there is a degree 0 $R$-linear map $\eta^A\colon R \to A$ such that \begin{align*}
        m_n^A\left(\id_A^{\otimes i-1} \otimes \eta^A \otimes \id_A^{\otimes n-i}\right)=0& & 1\leq i\leq\, &n, n \neq 2 \\
        m_2^A(\eta^A \otimes \id_A)=\mathrm{id}_A=m_2(\id_A \otimes \eta^A)& & n &=2 .
    \end{align*}
    Further $A$ is split unital if the unit map admits a splitting $\nu\colon A \to R$ as a graded morphism, i.e. $\nu \circ \eta=\id_R$.
\end{chunk}

\begin{remark}
    From the Stasheff identities we note $(A^\natural,m_1^A)$ is an $R$-complex, $m_2$ is a chain map from $A \otimes_R A$ to $A$, and $m_3$ is a nullhomotopy for the associativity of $m_2$.
    By rearranging the Stasheff identity one can realize each $m_n^A$ as a nullhomotopy for some composition of lower multiplications.
\end{remark}

\begin{example}
    If $m_{\geq 3}^A=0$ then $m_2^A$ is strictly associative and $A$ is a (non-unital) DG algebra.
    Moreover if $m_1^A=0$ then $A$ is a (non-unital) graded algebra.
\end{example}

We shall work exclusively with connected and semiprojective $\ai$-algebras, meaning $A$ is a semiprojective complex with $A=A_{\geq 0}$ concentrated in nonnegative degrees and $A_0=R$. 
Such $\ai$-algebras are split-unital with the inclusion $\eta^A\colon R=A_0 \to A$ whose splitting is given by the truncation onto degree 0.

Additionally we recall the definition of a morphism of $\ai$-algebras.

\begin{chunk}
    A morphism of $\ai$-algebras $\phi\colon A \to B$ consists of a family of $R$-linear maps $\phi_n\colon A^{\otimes n} \to B$ of degree $n-1$ satisfying 
    \[
    \sum_{r+s+t=n}(-1)^{r+st}\phi_{r+1+t}(\id_A^{\otimes r}\otimes m_s^A \otimes \id_A^{\otimes t})=\sum_{d=1}^n\sum_{\substack{\alpha \in \BN^d \\ |\alpha|=n}}(-1)^{\nu(\alpha)}m_d^B(\phi_{\alpha_1}\otimes \cdots \otimes \phi_{\alpha_d})
    \]
    where $\nu(\alpha)=\sum\limits_{i=1}^d(d-i)(\alpha_i-1)$. If $\phi_{\geq 2}=0$ then we say $\phi=\phi_1$ is a strict morphism and note the previous condition reduces to the equation 
    \[
    \phi \circ m_n^A=m_n^B \circ \phi^{\otimes n}.
    \] 
    If $A$ and $B$ are strictly unital then $\phi$ is unital if $\phi_1 \circ \eta^A=\eta^B$ and $\phi_n(\id_A^{\otimes i-1} \otimes \eta^A \otimes \id_A^{\otimes n-i})=0$ for all $n \geq 2$ and $1 \leq i \leq n$.
    We say $\phi$ is a quasi-isomorphism if $\phi_1$ is a quasi-isomorphism of $R$-complexes, and we say $\phi$ is strict if $\phi_{\geq 2}=0$.
\end{chunk}

An important property of $\ai$-algebra structures is their existence on resolutions.

\begin{chunk}\label{ch:ainfinity-algebra-on-resolutions}
    Let $S$ be a connected $\ai$ $R$-algebra, for example a DG $R$-algebra or a quotient ring of $R$.
    Let $\epsilon\colon A \qiar S$ be an $R$-semiprojective resolution.
    Then there exists an $\ai$-algebra structure on $A$ such that $\epsilon\colon A \to S$ is a strict quasi-isomorphism of $\ai$-algebras, see \cite[3.6]{Burke:2015} for the quotient ring case and \cite[5.4]{Letz:2025} for the general case.
\end{chunk}

The data of a connected $\ai$-algebra can also be repackaged as a choice of differential on its bar construction.

\begin{chunk}
    Let $A=A_{\geq 0}$ be an $R$-complex with $A_0=R$.
    Set $\ov{A}=A_{\geq 1}$ and let $B(A)=\bigoplus\limits_{n \geq 0} (\Sigma \ov{A})^{\otimes n}$.
    Writing elements of $B(A)$ as $[a_1,\dots,a_n]$ for the simple tensor $\shift a_1 \otimes \dots \otimes \shift a_n$, we note $B(A)$ is a graded split-counital coalgebra with the comultiplication \[
    \Delta[a_1|\dots|a_n]=\sum_{i=0}^n [a_1|\dots|a_i] \otimes [a_{i+1}|\dots|a_n].
    \] Moreover $B(A)$ carries the curvature map $h\colon B(A) \to R$ given by \[
    h[a_1|\dots|a_n]=\begin{cases}
        \partial^A(a), & n=1 \text{ and }a \in A_1 \\
        0, & \text{else}
    \end{cases}.
    \]
    There is a one-to-one correspondence between $\ai$-algebra structures on $A$ and choices of coderivations $\partial^{B(A)}$ making $B(A)$ a cDG coalgebra by noting \[
    \partial^{B(A)}|_{(\Sigma \ov{A})^{\otimes n}}=\sum_{s=1}^n\sum_{r+s+t=n} \id_{\Sigma \ov{A}}^{\otimes r} \otimes \shift \circ m_s^A \circ (\shift^{-1})^{\otimes s} \otimes \id_{\Sigma \ov{A}}^{\otimes t} 
    \] see \cite[4.7]{Briggs/Cameron/Letz/Pollitz:2025}.
    Moreover morphisms of $\ai$-algebras $\phi\colon A \to A'$ correspond to morphisms of cDG coalgebras $B(\phi)\colon B(A) \to B(A')$.
\end{chunk}

There is an analogous definition for $\ai$ $A$-modules and a resulting cDG comodule over $B(A)$.

\begin{chunk}
    Let $A$ be an $\ai$-algebra. 
    
    A left $\ai$ $A$\textit{-module} over $A$ is an infinite tuple $(M^\natural,m_1^M,\dotsc,m_n^M,\dotsc)$ consisting of a graded $R$-module $M^\natural$ together with degree $n-2$ $R$-linear maps $m_n^M\colon A^{\otimes n-1} \otimes M \to M$ satisfying the Stasheff identities 
    \[ 
    \sum_{s=1}^n(-1)^{n-s}m_{n+1-s}^M(\id_A^{\otimes n-s} \otimes\, m_s^M)+\!\!\!\!\!\!\!\!\sum_{r+s+t=n-1}(-1)^{r+s(t+1)}m_{r+2+t}^M(\id_A^{\otimes r} \otimes \,m_s^A \otimes \id_A^{\otimes t} \otimes \id_M)=0.
    \] 
    If $A$ is strictly-unital, then we say $M$ is strictly-unital if additionally \begin{align*}
    m_n^M\left( \id_A^{\otimes i-1}\otimes \eta^A \otimes \id_A^{\otimes n-i-1} \otimes \id_M\right)&=0 & 1\leq i\leq n&-1, n \neq 2 \\
    m_2^M(\eta^A \otimes \id_M)&=\mathrm{id}_M & & n=2.
    \end{align*}
\end{chunk}

We shall only work with strictly-unital $\ai$-modules.

\begin{remark}
    Like $\ai$-algebras, $(M^\natural,m_1^M)$ is an $R$-complex, $m_2^M$ is a chain map from $A\otimes_R M$ to $M$, and $m_3^M$ is a nullhomotopy for the associativity of $m_2^M$ with $m_2^A$.
    By rearranging the Stasheff identities one can realize each $m_n^M$ as a nullhomotopy for some composition of lower multiplications from $M$ and $A$.
\end{remark}

\begin{example}
    When $A$ is a DG algebra, if $m_{\geq 3}^M=0$ then $m_2^M$ is strictly associative so $M$ is a DG $A$-module.
    However even in the case $A$ is a DG algebra there exists $\ai$ $A$-modules with nontrivial higher multiplications.
\end{example}

\begin{chunk}\label{ch:infinity-module-bar}
    Let $A$ be a connected $\ai$-algebra. 
    For an $R$-complex $M$ define $B(M)=B(A) \otimes_R M$.
    Then there is a one-to-one correspondence between $\ai$ $A$-module structures on $M$ and coderivations $\partial^{B(M)}$ making $B(M)$ a cDG $B(A)$-comodule, see \cite[2.3.3]{Hasegawa:2003}.

    In particular, the category $A$\textbf{-Mod}$_\infty$ of $\ai$-modules over $A$ is isomorphic to the category of cDG $B(A)$-comodules $B(A)$\textbf{-coMod}.
\end{chunk}

By connecting $\ai$-structures to cDG-structures, we can describe the data of an $\ai$-module using systems of higher homotopies.

\begin{proposition}\label{ch:ainfinity-as-systems}
    Let $A$ be a connected $\ai$-algebra and let $M$ be a graded $R$-module together with a family of maps $m_n^M\colon A^{\otimes {n-1}} \otimes M \to M$ degree $n-2$.
    Set \[
    \ov{m}_n^M=(-1)^{\binom{n+1}{2}} \shift \circ m_n^M \circ (\shift^{-1})^{\otimes n}\colon (\Sigma \overline{A})^{\otimes {n-1}} \otimes \Sigma M \to \Sigma M.
    \]
    Then the following are equivalent: \begin{enumerate}[label=\roman*.]
        \item $M$ is an $\ai$ $A$-module with higher multiplications $m_n^M$,

        \item $B(A) \otimes_R \Sigma M$ is an extended cDG $B(A)$-comodule with the differential \[
        \partial[a_1|\dots|a_n|x]=\partial^{B(A)}[a_1|\dots|a_n] \otimes [x]+\sum_{i=0}^n (-1)^{|[a_1|\dots|a_i]|}[a_1|\dots|a_i] \otimes \ov{m}_{n-i+1}^M[a_{i+1}|\dots|a_n|x],
        \]

        \item $\Sigma M$ carries the $B(A)$-action given by \[
        \sigma^{[a_1|\dots|a_n]}[x]=\ov{m}_{n+1}^M[a_1|\dots|a_n|x], \text{ and}
        \]

        \item $\Sigma M$ carries a DG $\Omega B(A)$-module structure induced by \[
        \langle [a_1|\dots|a_n] \rangle \cdot [x]=\ov{m}_{n+1}^M[a_1|\dots|a_n|x].
        \]

        \item $M$ carries a DG $\Omega B(A)$-module structure induced by \[
        \langle [a_1|\dots|a_n]\rangle \cdot x=(-1)^{\alpha}m_{n+1}^M(a_1,\dots,a_n,x)
        \] for $\alpha=\sum\limits_{i=1}^{n-1} |a_1 \otimes \dots \otimes a_i|$.
    \end{enumerate}
\end{proposition}

\begin{proof}
    These are the results of \cref{ch:infinity-module-bar}, \cref{lem:system-to-comodule}, \cref{prop:system-to-module}, and a direct computation on the desuspension respectively.
\end{proof}

Resolutions of $\ai$-modules also support $\ai$-module structures.

\begin{chunk}
    Let $A$ be an $\ai$-algebra and let $M$ be an $\ai$ $A$-module.
    For any $R$-semiprojective resolution $\epsilon\colon F \qiar M$ there exists an $\ai$ $A$-module structure on $F$ such that $\epsilon$ is a strict quasi-isomorphism of $\ai$ $A$-modules, see \cite[3.6]{Burke:2015} for the case $M$ is a module over a quotient of $R$ resolved by $A$ and \cite[7.12]{Letz:2025} for the general setting.
    Notably these arguments are special instances of the proof from \cref{prop:system-resolution-exists} in the case $C=B(A)$.
\end{chunk}

To extend the equivalence of systems over coalgebras and DG modules over algebras, we need a generalization of twisting morphisms to $\ai$-algebras.

\begin{definition}
    Let $C$ be a connected cDG coalgebra and let $A$ be a connected $\ai$-algebra.
    An $\infty$\textit{-twisting morphism} is a degree $-1$ $R$-linear map $\tau\colon C \to A$ satisfying the Maurer-Cartan equation \[
    \partial^A \circ \tau+\tau \circ \partial^C+\sum_{n \geq 2} (-1)^{\binom{n-1}{2}} m_n^A \circ \tau^{\otimes n} \circ \ov{\Delta}^{(n-1)}=\eta^A \circ h^C.
    \] Let $\mathrm{Tw}_\infty(C,A)$ denote the set of all $\infty$-twisting morphisms from $C$ to $A$. 
    See \cite{Briggs/Gelinas:2017} or \cite{Hasegawa:2003} for the definition over a field.
\end{definition}

\begin{remark}
    When $A$ is a DG algebra, $m_{\geq 3}^A=0$ hence the above equation recovers the DG Maurer-Cartan equation \[
    \partial^A \circ \tau+\tau \circ \partial^C+m_2^A \circ (\tau \otimes \tau) \circ \ov{\Delta}=\eta^A \circ h^C.
    \] Thus for DG algebras $A$ we have $\mathrm{Tw}_\infty(C,A)=\mathrm{Tw}(C,A)$.
\end{remark}

The set $\mathrm{Tw}_\infty(C,A)$ is functorial in $C$ and is represented by the bar construction of $\ai$-algebras.

\begin{proposition}
    Let $A$ be a connected $\ai$-algebra and let $C$ be a connected cDG coalgebra.
    Then $\mathrm{Tw}_\infty(C,A) \cong \hom_{\text{cDG}}(C,B(A))$ naturally in $A$ by the identification \[
    \{ \tau\colon C \to A \} \mapsto \{ f_\tau=\sum_{n\geq 0}(\shift \circ \tau)^{\otimes n} \circ \Delta^{(n-1)}\}.
    \]
\end{proposition}

\begin{proof}
    This is a direct computation exactly analogous to the proof in the DG setting, see \cite{Lyubashenko:2013} for a proof in the DG setting.
\end{proof}

With this correspondence we can extend the definition of an acyclic twisting morphism to $\infty$-twisting morphisms.

\begin{definition}
    An $\infty$-twisting morphism $\tau\colon C \to A$ is called \textit{acyclic} if the induced cDG coalgebra morphism $f_\tau\colon C \to B(A)$ is a weak equivalence, namely if the further induced DG algebra morphism $\Omega(f_\tau)\colon \Omega(C) \to \Omega B(A)$ is a quasi-isomorphism.
    
    Equivalently $\tau$ is an acyclic $\infty$-twisting morphism if $\hat{\tau}=\iota \circ f_\tau\colon C \to \Omega B(A)$ is an acyclic twisting morphism.
\end{definition}

\begin{remark}
    If $A$ is a DG algebra, then an acyclic $\infty$-twisting morphism $\tau\colon C \to A$ is exactly an acyclic twisting morphism.
\end{remark}

\begin{example}
    For any connected $\ai$-algebra $A$ we note the canonical projection $\pi\colon B(A) \to A$ given by \[
    \pi[a_1|\dots|a_n]=\begin{cases}
        a, & n=1 \\
        0, & \text{else}
    \end{cases}
    \] is an acyclic $\infty$-twisting morphism corresponding to the identity $\id_{B(A)}\colon B(A) \to B(A)$.
\end{example}

We now extend the equivalence of derived categories from \cref{thm:DG-derived-equivalence} to $\ai$-algebras.

\begin{theorem}\label{thm:infinity-derived-equivalence}
    Let $C$ be a semiprojective cDG coalgebra, let $A$ a connected semiprojective $\ai$-algebra, and let $\tau\colon C \to A$ be an acyclic $\infty$-twisting morphism with induced acyclic twisting morphism $\hat{\tau}\colon C \to \Omega B(A)$.
    Then the following triangulated categories are equivalent: \begin{enumerate}[label=\roman*.]
        \item the derived category of left $\ai$ $A$-modules $\mathrm{D}_\infty(A)$, and

        \item the derived category of systems over $C$, $\mathrm{D}(R;C)$.
    \end{enumerate} Moreover if $A$ is a DG algebra then the previous two categories are further equivalent to \begin{enumerate}
        \item[\romannumeral3.] the derived category of left DG $A$-modules, $\mathrm{D}(A)$. 
    \end{enumerate}
\end{theorem}

\begin{proof}
    Since $A$ is semiprojective, $B(A)$ and $\Omega B(A)$ are semiprojective and thus we have the equivalences \[
    \mathrm{D}(R;C) \underset{\cref{thm:DG-derived-equivalence}}{\equiv} \mathrm{D}(\Omega B(A)) \underset{\cref{lem:cobar-system-derived-equivalence}}{\equiv} \mathrm{D}(R;B(A)) \underset{\cref{ch:infinity-module-bar}}{\cong} \mathrm{D}_\infty(A).
    \] Moreover if $A$ is a DG algebra then $\mathrm{D}(R;C) \equiv \mathrm{D}(A)$ by \cref{thm:DG-derived-equivalence} again.
\end{proof}

By chasing through the above equivalences we obtain the following resolution.

\begin{corollary}\label{cor:ainfinity-resolution}
    Let $C$ be a semiprojective cDG coalgebra, $A$ a connected semiprojective $\ai$-algebra, and $\tau\colon C \to A$ an acyclic $\infty$-twisting morphism with induced acyclic twisting morphism $\hat{\tau}\colon C \to \Omega B(A)$.

    For an $\ai$ $A$-module $M$, thought of as a $\Omega B(A)$-module $M$ by \cref{ch:ainfinity-as-systems}, let $\pi\colon (F,\sigma ) \qiar \hat{\tau}_*(M)$ be a strict semiprojective resolution of systems by \cref{prop:system-resolution-exists}.
    Then $p\colon \mathrm{Sh}^{\hat{\tau}}(F,\sigma) \qiar M$ is a strict semiprojective resolution of $\ai$-modules given \[
    p(\langle [a_1|\dots|a_n] \rangle \otimes c \otimes f)=\langle[a_1|\dots|a_n]\rangle \cdot \epsilon^C(c) \cdot \pi(f)=\begin{cases}
        (-1)^\alpha m_{n+1}^M(a_1,\dots,a_n,\pi(f)), & c=1 \\
        0, & c \in \ov{C}
    \end{cases}.
    \] for $\alpha=\sum\limits_{i=1}^{n-1} |a_1 \otimes \dots \otimes a_i|$.
\end{corollary}

\begin{proof}
    This follows immediately from \cref{cor:DG-system-resolution}.
\end{proof}

\begin{remark}
    When $A$ is a connected semiprojective DG algebra there is the quasi-isomorphism of DG algebras $\Omega B(A) \qiar A$.
    Reducing coefficients along this quasi-isomorphism converts the resolution in \cref{cor:ainfinity-resolution} to \cref{cor:DG-system-resolution} in the case $M$ is a DG $A$-module.
\end{remark}

Of particular note is when the $\ai$-algebra $A$ resolves a quotient ring.

\begin{corollary}\label{cor:ainfinity-ring-resolution}
    Let $R \twoheadrightarrow S$ be a quotient map of commutative rings and let $A \qiar[R] S$ be an $R$-projective resolution, equipped with a compatible $\ai$-algebra structure as in \cref{ch:ainfinity-algebra-on-resolutions}.
    Suppose there exists a semiprojective cDG coalgebra $C$ with an acyclic $\infty$-twisting morphism $\tau\colon C \to A$.
    
    Let $M$ be an $S$-module thought of as a DG $\Omega B(A)$-module with trivial action.
    Let $\pi\colon (F,\sigma) \qiar \hat{\tau}_*(M)$ be a strict semiprojective resolution of systems as in \cref{prop:system-resolution-exists}.
    Then the map $p\colon S \otimes_R C \otimes_R^\sigma F \to M$ given by \[
    p(s \otimes c \otimes f)=s\cdot \epsilon^C(c)\cdot \pi(f)=\begin{cases}
        s\pi(f), & c=1 \\
        0, & c \in \ov{C}
    \end{cases}.
    \] is an $S$-projective resolution of $M$.
\end{corollary}

\begin{proof}
    This resolution is obtained by reducing coefficients on the resolution from \cref{cor:ainfinity-resolution} from $\Omega B(A)$ to $S$ along the quasi-isomorphism of DG algebras $\Omega B(A) \to S$.
\end{proof}

\begin{remark}
    Consider the special case of a quotient of Noetherian local rings $R \to S$.
    Let $M$ be an $S$-module with minimal $R$-free resolution $F$.
    
    $S$ always admits a free resolution supporting a DG algebra structure, such as the minimal model $R[X]$ or acyclic closure $R\langle Y \rangle$ (see \cite{Avramov:2010}).
    However these resolutions are rarely minimal, and so an $\ai$-module structure on $F$ over these DG algebras is also rarely minimal meaning the resolution from \cref{cor:DG-ring-resolution} is rarely minimal.
    However, taking the minimal $R$-free resolution $A$ of $S$ with a compatible $\ai$-algebra structure as in \cref{ch:ainfinity-algebra-on-resolutions}, the redundancies in the DG resolutions are removed and so $F$ may support an $\ai$ $A$-module structure which is closer to acting minimally.
    The coalgebra $C$ further reduces this structure by identifying the minimal information within an $\ai$-module structure.
    So the resolution from \cref{cor:ainfinity-ring-resolution} is closer to being minimal.

    In particular, the minimality of this resolution depends exactly on the minimality of $C$ and the minimality of the system of higher homotopies $\sigma$ on $F$.
\end{remark}

We dedicate the remainder of this section to examining when $\ai$ $A$-module structures are equivalent to systems over $C$ at the level of complexes.

\begin{chunk}\label{ch:ainfinity-induced-system}
    Given an $\infty$-twisting morphism $\tau\colon C \to A$, the induced morphism $f_\tau\colon C \to B(A)$ determines a restriction of scalars functor from $A\textbf{-Mod}_\infty \to \mathrm{Ch}(R;C)$ given by $(M,m^M) \mapsto (M, \sigma)$ where \[
    \sigma^c(x)=\sum_{n \geq 1}(-1)^{\alpha_n} m_{n+1}^M(\tau(c_{(1)}),\dots,\tau(c_{(n)}),x)
    \] for $\alpha_n=\sum_{i=1}^{n-1} \sum_{j \leq i} |\langle c_{(1)}|\dots|c_{(j)} \rangle|$.
    This functor is the system analogue of the restriction of scalars along $\Omega (f_\tau)\colon \Omega(C) \to \Omega B(A)$, see \cref{ch:ainfinity-as-systems} for the DG $\Omega B(A)$-module structure on $M$. 
    Restricting scalars along $\Omega(f_\tau)$ and converting the DG $\Omega(C)$-module structure to a $C$-action yields the above formula.
\end{chunk}

From this observation, building an $\ai$ $A$-module structure on all systems over $C$ amounts to building a backwards DG algebra morphism $\Omega B(A) \to \Omega(C)$.
For this morphism to recover all systems, this map must split $\Omega(f_\tau)$.

\begin{proposition}\label{prop:ainfinity-from-system}
    Let $\tau\colon C \to A$ be an acyclic $\infty$-twisting morphism.
    If $f_\tau\colon C \to B(A)$ is split-injective as a graded $R$-linear map with $\coker(f_\tau)$ projective, then for every $C$-system $(\Sigma M,\sigma)$ there exists an $\ai$ $A$-module structure $m^M$ on $M$ such that $\sigma=\ov{m}^M \circ f_\tau$.
    In particular, every system of higher homotopies on $\Sigma M$ over $C$ arises as the restriction of an $\ai$ $A$-module structure on $M$.
\end{proposition}

\begin{proof}
    We wish to construct a morphism of DG algebras $g\colon \Omega B(A) \to \Omega(C)$ such that $g \circ \Omega(f_\tau)=\id_{\Omega(C)}$.
    Indeed, given such a morphism and any system $(\Sigma M,\sigma)$ over $C$, let $f^\sigma\colon \Omega(C) \to \End_R(\Sigma M)$ be the corresponding DG algebra morphism defining the DG $\Omega(C)$-module structure on $M$.
    Then $f^\sigma \circ g\colon \Omega B(A) \to \End_R(\Sigma M)$ is also a DG algebra morphism and thus defines the twisting morphism $\ov{m}^M\colon B(A) \to \End_R(\Sigma M)$ so that $f^\sigma \circ g=f^{\ov{m}^M}$.
    This twisting morphism then defines an $\ai$ $A$-module structure on $M$.
    Moreover by definition the restriction of scalars yields $\ov{m}^M \circ f_\tau$ which induces the DG algebra morphism \[
    f^{\ov{m}^M} \circ \Omega(f_\tau)=f^\sigma \circ g \circ \Omega(f_\tau)=f^\sigma
    \] and thus by the uniqueness of restriction along $\iota\colon C \to \Omega(C)$ we have $\sigma=\ov{m}^M \circ f_\tau$.
    Hence $\ov{m}^M$ restricts to the original $C$-action $\sigma$ on $M$ as desired.

    To construct such a $g\colon \Omega B(A) \to \Omega(C)$, we show the assumptions on $f_\tau$ make $\Omega(f_\tau)$ an acyclic cofibration of DG $R$-algebras, see \cite{Hinich:1997} for the model category structure of DG algebras over $R$.
    This is sufficient as we may form the following lifting diagram \[\begin{tikzcd}[ampersand replacement=\&,cramped]
	{\Omega C} \& {\Omega(C)} \\
	{\Omega B(A)} \& 0
	\arrow["{\id_{\Omega(C)}}", from=1-1, to=1-2]
	\arrow["{\Omega(f_\tau)}"', "{\simeq}", hook, from=1-1, to=2-1]
	\arrow[two heads, from=1-2, to=2-2]
	\arrow["g"{description}, dotted, from=2-1, to=1-2]
	\arrow[from=2-1, to=2-2]
    \end{tikzcd}\] where $\Omega(f_\tau)$ is an acyclic cofibration and $\Omega(C) \to 0$ is a fibration, as it is a surjection of DG $R$-algebras.
    Thus there exists a DG algebra morphism $g\colon \Omega B(A) \to \Omega(C)$ commuting the diagram, namely $g \circ \Omega(f_\tau)=\id_{\Omega(C)}$.

    To show $\Omega(f_\tau)$ is an acyclic cofibration, we note it suffices to show it is a cofibration as by definition it is a quasi-isomorphism of DG algebras, and thus is a weak equivalence of DG algebras.
    Under the assumptions, $B(A)\cong C \oplus X$ for some graded-projective $R$-module $X$.
    Hence $\Omega B(A) \cong \Omega(C) \otimes_R \Omega(X)$ as graded $R$-algebras.
    We then note $\Omega B(A)\cong \bigcup\limits_{n \geq 0} \Omega(C) \otimes_R \Omega(X_{\leq n})$ and each packet of variables $X_{n+1}$ is freely attached, thus $\Omega(f_\tau)$ is the colimit of cell attachments $\Omega(C) \otimes_R \Omega(X_{\leq n}) \to \Omega(C) \otimes_R \Omega(X_{\leq n+1})$ which adjoint a free packet of projective variables $X_{n+1}$, showing $\Omega(f_\tau)$ is a cofibration.
\end{proof}

\begin{remark}
    The previous proof is nonconstructive, and even in the simplest cases producing an explicit formula for $g$ is extremely difficult.
    Such a $g$ requires a coherent choice of images for each generator $\langle [a_1|\dots|a_n] \rangle \in \Omega B(A)$.
\end{remark}

As an immediate application, we note the twisting morphism from the divided power coalgebra to the Koszul complex satisfies this condition.

\begin{corollary}\label{cor:Koszul-ainfinity-from-system}
    Let $E=K^R(f_1,\dots,f_c)$ be the Koszul complex on a sequence of elements $f_1,\dots,f_c \in R$ with generators $\partial(e_i)=f_i$, let $\Gamma=\Gamma(y_1,\dots,y_c)$ be the divided power coalgebra on degree $2$ generators with curvature $h^\Gamma(y_i)=f_i$, and let $\tau\colon \Gamma \to E$ be the acyclic twisting morphism $\tau(y_i)=e_i$ and $0$ otherwise.
    
    Then $f_\tau\colon \Gamma \to B(E)$ is split-injective as graded $R$-modules with a free cokernel, and moreover every system of higher homotopies on an $R$-complex $M$ arises from an $\ai$ $E$-module structure on $\Sigma^{-1} M$.
\end{corollary}

\begin{proof}
    Recall $f_\tau\colon \Gamma \to B(E)$ is the map identifying the symmetric tensors cogenerated by the $[e_i]$ inside of the full tensor coalgebra $B(E)$.
    So it suffices to show the symmetric tensors in $(\Sigma E_1)^{\otimes n}$ define a direct summand, as $(\Sigma E_1)^{\otimes n}$ is itself a summand of $B(E)_{(n)}$.
    
    Let $V_n \subseteq (\Sigma E_1)^{\otimes n}$ denote the collection of symmetric tensors. 
    For a sequence $I \in \{ 1,\dots,c \}^n$ let \[
    [e]^I=[e_{I_1}|\dots|e_{I_n}] \in (\Sigma E_1)^{\otimes n}
    \] be the corresponding $R$-basis element. 
    Then $V_n$ is $R$-free with a basis given by $[e]^{(H)}:=\sum\limits_{I \in X^n_H} [e]^I$ for all $H \in \BN^c$ where $|H|=n$ and \[
    X_H^n=\{ I \in \{ 1,\dots,c \}^n \,|\, i \text{ appears } H_i\text{-many times in }I \}
    \] see \cite{Roby:1963}.
    For each such $H$ choose a single word $I_H \in X_H^n$, and let $p\colon (\Sigma E_1)^{\otimes n} \to V_n$ be the map given by \[
    p([e]^I)=\begin{cases}
        [e]^{(H)}, & I=I_H \\
        0, & \text{else}
    \end{cases}
    \] Then $p$ clearly splits the inclusion $V_n \hookrightarrow (\Sigma E_1)^{\otimes n}$ showing $V_n$ is a summand of $(\Sigma E_1)^{\otimes n}$.
    Hence $f_\tau$ is a graded split-injection with an $R$-free cokernel as desired.
\end{proof}

\section{Applications to Koszul Homomorphisms} \label{sec:applications}

In this section we apply the previous theory to the setting of strictly Koszul homomorphisms as defined in \cite{Briggs/Cameron/Letz/Pollitz:2025}.
For these morphisms, an optimal choice of cDG coalgebra $C$ exists which has a minimal differential.
This coalgebra is called the Priddy coalgebra, and the resolutions constructed in the paper agree with the resolutions from \cref{cor:ainfinity-ring-resolution}.
We additionally show the twisting morphism in this setting satisfies the conditions of \cref{prop:ainfinity-from-system} meaning systems over the Priddy coalgebra are exactly restrictions of $\ai$-module structures.
We apply these observations in several specific instances, in particular we recover the system of higher homotopies over quasi-complete intersections in equicharacteristic $0$ described by Windle in \cite{Windle:2017} and we explicitly compute $\Ext$ groups over Koszul complexes along Golod maps and Cohen-presentations for almost-Golod Gorenstein rings.

\subsection{Koszul Homomorphisms and the Priddy Coalgebra}

We start by reviewing the definitions and constructions for Koszul homomorphisms from \cite{Briggs/Cameron/Letz/Pollitz:2025}.

\begin{definition}[\cite{Briggs/Cameron/Letz/Pollitz:2025}]
    Let $k$ be a field. An augmented DG $k$-algebra $K$ is \emph{Koszul} if it is formal and $H(K)$ is a Koszul $k$-algebra in the sense that there exists a grading on $H(K)$ such that 
    \[
    H(K) = \bigoplus\limits_{w \geq 0} H(K)_{(w)}
    \]
    with $H(K)_{(0)}=k$ and that the minimal resolution of $k$ over $H(K)$ is linear (with respect to this grading).

    A local morphism $\varphi \colon R \to S$ of finite type is \emph{Koszul} if $S \lotimes_R k$ is a Koszul DG $k$-algebra.  
\end{definition}

\begin{chunk}
\label{ch:Koszul-presentation}
    By taking the minimal $R$-free resolution $A \qiar S$ and equipping it with an $\ai$ $R$-algebra structure, we obtain a model $S \lotimes_R k \simeq A \otimes_R k$.
    In particular,  when $A$ is formal as an $\ai$-algebra, meaning $m_n \otimes_R k = 0$ for all $n > 2$, then $A \otimes_R k$ is naturally a DG $k$-algebra.
    Moreover, taking $A$ to be a minimal resolution guarantees that $A \otimes_R k \cong H(A \otimes_R k)$ as DG algebras, so that $S \lotimes_R k$ is formal.
    Thus, in the setting that the minimal resolution $A \qiar S$ admits a formal $\ai$-algebra structure, Koszulness of $\varphi$ is equivalent to Koszulness of $\Tor{R}{S}{k}$ (with respect to some weight grading).
    
    It is shown in \cite[7.1]{Briggs/Cameron/Letz/Pollitz:2025} that if a finite local homomorphism $\varphi \colon R \to S$ is Koszul, then the minimal resolution $A \qiar S$ admits a presentation as graded $R$-modules given by
    \[
    A \cong T^a(V) / (W) \qquad W \subseteq V \otimes V
    \]
    where $V$ is a degreewise finite rank free $R$-module, and there is an $\ai$-algebra structure on $T^A(V)/(W)$ such that the induced map $T^a(V)/(W) \to A$ is a strict $\ai$-algebra quasi-isomorphism, and upon tensoring with $k$,
    \[
    A \otimes_R k \cong T^a(V \otimes_R k) / (W \otimes_R k)
    \]
    as graded $k$-algebras.
    Such a presentation becomes a useful tool for constructing the Priddy coalgebra, when it exists.
\end{chunk}

On its own, Koszulness is not enough to construct a Priddy coalgebra.
For that, we require the extra condition of a strictly Koszul homomorphism.

\begin{definition}[\cite{Briggs/Cameron/Letz/Pollitz:2025}]\label{def_strict-Koszul}
    Let $\varphi \colon R \to S$ be Koszul with minimal $\ai$-algebra resolution $A \qiar S$ and quadratic presentation $A \cong T(V) / (W)$ as in \cref{ch:Koszul-presentation}. The data $(A,V,W)$ is called a \emph{strictly Koszul presentation} for $\varphi$ if $\{ m_n \}$ satisfies
    \[
    m_1(V_{\geq 2}) \subseteq V \quad \text{and} \qquad m_n\left( \bigcap\limits_{i+2+j=n} V^{\otimes i} \otimes W \otimes V^{\otimes j}\right) \subseteq V \quad \text{for } n \geq 2.
    \]
    If $A$ admits a strictly Koszul presentation, then $\varphi$ is called a \emph{strictly Koszul homomorphism}.
\end{definition}

\begin{chunk}
    Given a strictly Koszul homomorphism $\varphi \colon R \to S$ with strictly Koszul presentation $(A,V,W)$, \cite{Briggs/Cameron/Letz/Pollitz:2025} constructs the Priddy coalgebra of $\varphi$,
    \[
    C(\varphi) \coloneqq C(V,W), \qquad C(V,W)_{(n)} = \bigcap\limits_{i+2+j=n} (\Sigma V)^{\otimes i} \otimes \Sigma^2 W\otimes (\Sigma V)^{\otimes j} \subseteq B_{(n)}(A).
    \]
    The curvature, coderivation, and comultiplication on $B(A)$ descend to $C(\varphi)$, making the Priddy coalgebra a connected conilpotent cDG coalgebra.

    By \cite[7.6]{Briggs/Cameron/Letz/Pollitz:2025}, the inclusion $C(\varphi) \to B(A)$ is a weak equivalence of connected cDG coalgebras, and so defines an acyclic $\infty$-twisting morphism $\tau \colon C(\varphi) \to A$.
\end{chunk}

\begin{example}
    Let $(R,\fm,k)$ be a commutative local ring and $(f_1,\dots,f_c) \subseteq \fm$ be an ideal with Koszul complex $E = K^R(f_1,\dots,f_c)$. 
    The DG algebra $E$ is Koszul and admits a strictly Koszul presentation, see \cref{ch:Koszul-complex-strict-presentation} for more details and a construction of the resulting Priddy coalgebra. 
    In particular, all complete intersection morphisms are strictly Koszul.

    Quasi-complete intersection morphisms in equicharacteristic zero, as defined in \cite{Avramov/Henriques/Sega:2010}, are strictly Koszul, see \cref{ss:qci}.

    It is shown in \cite[8.2]{Briggs/Cameron/Letz/Pollitz:2025} that Golod morphisms are also strictly Koszul, providing a class of examples where the minimal resolution of $S$ over $R$ is not necessarily DG. 
    The resulting Priddy coalgebra in this case is the full bar coalgebra $B(A)$.
\end{example}

We now connect the resolution transfer for strictly Koszul homomorphisms to the resolutions constructed from \cref{cor:ainfinity-ring-resolution}.

\begin{chunk}
    Let $A$ be a strictly Koszul $\ai$ algebra and $C$ its Priddy coalgebra with the corresponding $\infty$-twisting morphism $\tau \colon C \to A$. If $F$ is an $\ai$ $A$-module, then $F$ supports a $C$ action $\sigma \colon C \to \End_R{F}$ by \cref{ch:ainfinity-induced-system}. 
    If $F$ is semifree over $R$, then by \cref{cor:DG-system-resolution} we have the quasi-isomorphism
    \[
    \mathrm{Sh}^\iota(F,\sigma)=\Omega(C) \otimes^{\iota} C \otimes^{\sigma} F \xrightarrow{\simeq} F.
    \]
    In particular, if $A \xrightarrow[R]{\simeq} S$ is a resolution of $S$ and $F \xrightarrow[R]{\simeq} M$ is a resolution of $M$ for some $S$-module $M$, then we have that $\Omega(C) \xrightarrow[R]{\simeq} S$ is a resolution of $S$, and we can then reduce coefficients to obtain the following $S$-resolution from \cref{cor:ainfinity-ring-resolution}:
    \[
    S \otimes_R C \otimes^{\sigma}_R F \xrightarrow[S]{\simeq} M.
    \]
    Indeed, this is precisely the resolution \cite[6.5]{Briggs/Cameron/Letz/Pollitz:2025}.
\end{chunk}

We end this section by showing every system over a Priddy coalgebra arises as a restriction of an $\ai$-module structure.

\begin{theorem}\label{thm:Priddy-systems-ainfinity}
    Let $\phi\colon R \to S$ be a strictly Koszul homomorphism, $A \qiar S$ be the minimal $R$-free resolution of $S$ equipped with an $\ai$-algebra structure admitting a strictly Koszul presentation, and let $C=C(\phi)$ be the Priddy coalgebra.
    Every system of higher homotopies over $C$ arises from an $\ai$ $A$-module structure.
\end{theorem}

\begin{proof}
    Note $A \otimes_R k$ is a Koszul DG $k$-algebra by definition.
    By construction (\cite[7.4]{Briggs/Cameron/Letz/Pollitz:2025}) $C \otimes_R k$ is the Priddy coalgebra for $A \otimes_R k$, meaning $C \otimes_R k \to B(A \otimes_R k) \cong B(A) \otimes_R k$ is a weak equivalence.
    However these are DG coalgebras as the curvature lies in $\fm$.
    So $C \otimes_R k \qiar B(A) \otimes_R k$ is a quasi-isomorphism \cite[2.4.2]{Loday/Vallette:2012} and hence a $k$-linear homotopy equivalence.
    Yet $C \otimes_R k$ has no differential and thus the map is a split-inclusion.
    Hence $C \to B(A)$ is a split-inclusion of graded modules by Nakayama's lemma.
    The cokernel is then necessarily graded projective, so the result follows from \cref{prop:ainfinity-from-system}.
\end{proof}

\subsection{Koszul Complexes and Complete Intersections}\label{ss_ES-res}

The purpose of this section is to collect the relevant results and constructions in the setting of Koszul complexes and complete intersections for the convenience of the reader.

Fix a commutative local ring $(R,\fm,k)$ and a sequence $f_1,\dots,f_c \in \fm$ minimally generating a nontrivial ideal. 
Let $E=K^R(f_1,\dots,f_c)$ be the Koszul complex on the sequence $f_1,...,f_c$ with generators $e_i$ in degree 1 so that $\partial(e_i)=f_i$.

\begin{chunk}\label{ch:Koszul-complex-strict-presentation}
    In \cite[8.10]{Briggs/Cameron/Letz/Pollitz:2025} a strictly Koszul presentation for complete intersection maps $R \to S$ are given.
    We note the same presentation works for all Koszul complexes $E$ with $\underline{f} \in \fm$, which is\[
    V=E_1=\Sigma R^c \qquad W=\langle \{ e_i \otimes e_i \}_{i=1}^c \cup \{ e_i \otimes e_j+e_j \otimes e_i \}_{i \neq j} \rangle \subseteq V \otimes_R V
    \] whose Priddy coalgebra is the collection of symmetric tensors by \cite[8.12]{Briggs/Cameron/Letz/Pollitz:2025}.
    We note this coalgebra is isomorphic to $\Gamma=\Gamma(y_1,\dots,y_c)$ via the identification \[
    y^{(H)} \mapsto \sum_{I \in X^{|H|}_H} [e]^I
    \] using the notation from \cref{cor:Koszul-ainfinity-from-system}.
    Hence $\tau\colon \Gamma \to E$ described in \cref{ex:E_Gam_twist} is an acyclic twisting morphism.
\end{chunk}

\begin{chunk}
    In \cref{ex:classical-systems} it is shown that systems over $\Gamma$ are exactly systems of higher homotopies for the sequence $f_1,\dots,f_c$ in the sense of Eisenbud in \cite{Eisenbud:1977}. 
    Moreover it is directly shown in \cref{ex:gamma-coalg} that DG modules over $\Omega(\Gamma)$ are exactly $R$-complexes with a system of higher homotopies over $f_1,\dots,f_c$.
\end{chunk}

\begin{chunk}
    From \cref{thm:Priddy-systems-ainfinity} or more specifically \cref{cor:Koszul-ainfinity-from-system} we note an $\ai$ $E$-module structure on an $R$-complex $M$ is equivalent to a system of higher homotopies over $\Gamma$.
    The induced system from an $\ai$ $E$-module structure is then given by restricting $m^M$ to the image of $f_\tau$, which by construction is the symmetric tensors on $\Sigma E_1$ in $B(E)$.
    In particular if $M$ carries a DG $E$-module structure then the system of higher homotopies can be explicitly stated and can be found in \cref{ex:DG-Koszul-induced-system}.
\end{chunk}

\begin{chunk}
    The resulting resolution from \cref{cor:ainfinity-ring-resolution} is then the Eisenbud-Shamash resolutions in the setting of complete intersections from \cite{Eisenbud:1977}, and the resolution from \cref{cor:DG-system-resolution} is the universal resolution from \cite{Avramov/Buchweitz:2000a}, see \cref{ex:ES-resolution}.
\end{chunk}

\begin{remark}
    Related to the Eisenbud-Shamash construction that we recovered above, there is the so-called ``reverse Eisenbud-Shamash'' construction \cite{Eisenbud/Peeva/Schreyer:2019, Bergh/Jorgensen/Moore:2020}. This construction produces an $R$-free resolution from an $S$-free resolution. In more detail, given a finitely generated $S$-module $M$ and an $S$-free resolution of $M$, say $F$, one naively lifts $F$ to a sequence of maps between $R$-free complexes, say $\tilde F$. Then $E \otimes_R \tilde F$ equipped with a perturbed differential yields an $R$ free resolution of $M$. In future work we plan on exploring this construction through the lens of systems of higher homotopies and twisting morphisms. In particular, it is our belief that $\tilde F$ should be a curved $\ai$-comodule over $\Gamma$, and that the reverse Eisenbud Shamash construction is a twisted tensor product using the twisting morphism $\Gamma \to E$ described above.
\end{remark}

\subsection{Strictly-Closed Morphisms and Quasi-Complete Intersections}\label{ss:qci}

In this section we introduce the class of \textit{strictly closed morphisms}, a refinement of \textit{closed} morphisms which are local maps $(R,\fm,k) \to (S,\fn,\ell)$ where the minimal free resolution of $S$ over $R$ is given by an acyclic closure $R\langle V \rangle \qiar S$, see \cite{Avramov:2010} for a review on acyclic closures and semifree $\Gamma$-extensions of DG algebras. 

We note that strictly closed morphisms are Koszul and we explicitly construct the Priddy coalgebra for such morphisms. 
We then show that quasi-complete intersections of equicharacteristic $0$ fall into the class of strictly closed morphisms (and hence are strictly Koszul), and subsequently describe systems of higher homotopies over this Priddy coalgebra. 
These systems then dualize to the cohomology operators of \cite{Windle:2017}.
Lastly we show that in residual characteristic $2$ there is a quasi-complete intersection that is Koszul but not strictly Koszul, answering Question 7.5 in \cite{Briggs/Cameron/Letz/Pollitz:2025}.

We start by defining the class of strictly closed morphisms.

\begin{definition}
    Let $(R,\fm,k)$ be a commutative local ring, and $A = R\langle V \rangle$ be a semifree $\Gamma$-extension of $R$ with $V$ concentrated in nonnegative degrees. 
    We say $A$ is \emph{strictly closed} if $\partial^A(V) \subseteq \fm \cdot V + \eta^A(\fm)$, where $\eta^A \colon R \to A$ is the unit map. 
    A local morphism $\varphi \colon R \to S$ is \emph{strictly closed} if $\varphi$ is closed and there is an acyclic closure $A$ of $S$ over $R$ that is strictly closed.
\end{definition}

\begin{example}
\label{ex:strict-Koszul}
    A Koszul complex is a strictly closed DG-algebra whenever the defining sequence lies in $\fm$, so any complete intersection homomorphism is strictly closed.

    Any semifree $\Gamma$-extension $A = R\langle V \rangle$ over a local ring $R$ with $V$ concentrated in degrees $1$ and $2$ with $\partial(V_1) \subseteq \fm R\langle V \rangle$ is a strictly closed DG algebra as well.
    Indeed, $\partial(V_1) \subseteq A_0=\eta^A(R)$, and $\partial(V_2) \subseteq A_1 = R \cdot V_1$.
    Thus, any closed morphism with a $2$-step acyclic closure is strictly closed.
    In particular, quasi-complete intersection homomorphisms are strictly closed as these are ring maps defined by having minimal $2$-step acyclic closures \cite{Blanco/Majadas/Rodicio:1998}, see \cite{Avramov/Henriques/Sega:2010} for alternate definitions.
\end{example}

We introduce some technical constructions to build a cDG coalgebra and acyclic twisting morphism

\begin{chunk}
\label{ch:indecomposables}
    Let $(R,\fm,k)$ be a commutative local ring, and $A = R \langle V \rangle$ a strictly closed semifree $\Gamma$-extension of $R$.
    We define the \emph{free indecomposable complex} of $A$ to be
    \[
    \mathrm{Ind}^{\Gamma}(A) = R \cdot V + \eta^A(R)
    \]
    with differential induced by the differential of $A$.
    Because $A$ is a strictly closed DG algebra, $\mathrm{Ind}^{\Gamma}(A) \subseteq A$ forms a subcomplex.
    Moreover, $\mathrm{Ind}^{\Gamma}(A)$ is bounded below and degree-wise free, so that it is a semifree $R$-complex.

    We will also make use of the truncated free indecomposable complex $\mathrm{Ind}^{\Gamma}_+(A) = \mathrm{Ind}^{\Gamma}(A)_{>0}$ obtained by removing the unit. This complex is equipped with a natural degree $-1$ chain map $p \colon \mathrm{Ind}^{\Gamma}_+(A) \to R$ given by
    \[
    \mathrm{Ind}^{\Gamma}_+(A) \xrightarrow{\partial^A} \mathrm{Ind}^{\Gamma}(A) \twoheadrightarrow R \cong \eta^A(R).
    \]
\end{chunk}

\begin{construction}[\cite{Windle:2017}]
\label{cons:strict-closed-atc}
    Let $R$ be a commutative ring and $V = V_{\geq 1}$ a complex of finitely generated free $R$-modules.
    Let $p \colon V \to R$ be a degree $-1$ chain map where $R$ is concentrated in degree 0.
    We will use this data to construct a cDG coalgebra $C$ and a DG algebra $A$ equipped with a twisting cochain $\tau \colon C \to A$.

    Define the curved cDG coalgebra $C = \Gamma^c(\Sigma V)$ to be the divided power coalgebra with differential induced from $V$. Now $C$ forms a non-curved DG coalgebra, but we include the curvature to make future constructions work, see \cref{ex:divided-power-coalg}. Define the curvature $h^C \colon C \to R$ to be the composition
    \[
    C \to C_{(1)} = \Sigma V \xrightarrow{\shift^{-1}} V \xrightarrow{p} R.
    \]
    Note that the curvature must satisfy
    \[
    \partial^C\circ \partial^C = (h^C \otimes \id_C - \id_C \otimes h^C)\circ \Delta.
    \]
    The differential squares to zero by construction, and the curvature term on the right evaluates to zero by cocommutativity. Also note that 
    \[
    h^C\circ \partial^C= p\circ \shift^{-1}\circ \pi\circ \partial^C=p\circ \shift^{-1}\circ \partial^{\Sigma V}\circ \pi = -p\circ \partial^V\circ \pi = 0
    \]
    as $p\circ \partial^V = \partial^R\circ p=0$.
    Thus, $C$ becomes a cDG coalgebra.

    Let $A$ be the DG algebra $R\langle V \rangle$ with differential determined by the differential on $V$ for elements of $V_{\geq 2}$, and the differential on elements of $V_1$ given by $p$.
    This forms a complex because $p$ was taken to be a chain map.

    We now define the twisting cochain $\tau \colon C \to A$ given by the composition
    \[
    C \to C_{(1)} = \Sigma V \xrightarrow{\shift^{-1}} V \hookrightarrow A.
    \]
    We will show that $\tau$ satisfies the Maurer-Cartan equation 
    \[
    \partial^A\circ \tau + \tau \circ \partial^C+\mu\circ (\tau \otimes \tau)\circ \ov{\Delta} = \eta^A \circ  h^C.
    \]
    A direct computation shows $\mu\circ (\tau \otimes \tau)\circ \ov{\Delta}=0$, which follows immediately due to the cocommutativity of $C$ and commutativity of $A$ when $R$ contains a field of characteristic 0 and due to the exact structure of divided power (co)algebras otherwise.
    Thus, it remains to show
    \[
    \partial^A\circ \tau + \tau\circ  \partial^C = \eta^A\circ h^C.
    \]
    Note that $\eta^A\circ h^C$ is only nonzero on elements of $C$ of weight 1 and homological degree 2, in which case $\eta^A\circ h^C(\shift v) = p(v)$.
    Evaluating the left hand side on these terms gives
    \[
    (\partial^A \circ \tau + \tau\circ \partial^C)(\shift v) = \partial^A(v) + 0 = p(v)
    \]
    as desired.
    It remains to show that $\partial^A \circ \tau + \tau \circ \partial^C$ is zero when evaluated on $(\Sigma V)_{>2}$ and elements of weight greater than 1.
    If $v \in V_{>1}$, then
    \[
    (\partial^A \circ \tau + \tau \circ \partial^C)(\shift v) = \partial^A(v) - \tau \circ\shift \circ \partial^V (v) = \partial^V(v) - \partial^V(v) = 0.
    \]
    If $c \in C_{(\geq 2)}$, then $\tau(c)=0$ by weight consideration, and $\partial^C$ preserves weight so that $\tau\circ \partial^C(c)=0$ as well.
    
    We now have a twisting morphism $\tau \colon C \to A$.
    When $R$ contains $\BQ$, we have that $\tau$ is acyclic as well, by \cite{Windle:2017}.
\end{construction}

\begin{theorem}\label{thm:strictly-closed-Priddy}
    Let $(R,\fm,k)$ and $(S,\fn,\ell)$ be local rings containing $\BQ$, and let $\varphi \colon R \to S$ be a strictly closed morphism with acyclic closure $A$. 
    Let $C = \Gamma^c\big(\Sigma \mathrm{Ind}^{\Gamma}_+(A)\big)$ be the cDG coalgebra with curvature $h^C = p\circ \shift^{-1}$ with $p \colon \mathrm{Ind}^{\Gamma}_+(A) \to R$ as in \cref{ch:indecomposables}. Then $\tau \colon C \to A$ given by the composition
    \[
    C \twoheadrightarrow \Sigma\mathrm{Ind}^{\Gamma}_+(A) \xrightarrow{\shift^{-1}}\mathrm{Ind}^{\Gamma}_+(A) \hookrightarrow A
    \]
    is an acyclic twisting morphism. Moreover, $\varphi$ is a strictly Koszul homomorphism and $C$ is isomorphic to the Priddy coalgebra $C(\varphi)$ as cDG coalgebras.
\end{theorem}

\begin{proof}
    It is immediate that $\varphi$ is Koszul, as $A$ is minimal, formal as an $A_{\infty}$ algebra, and $A \otimes_R k$ is a Koszul $k$-algebra. 
    Because $\mathrm{Ind}^{\Gamma}$ forms a subcomplex of $A$, $A$ admits a strictly Koszul presentation (see \cref{def_strict-Koszul}). 
    The map $\tau \colon C \to A$ is then an acyclic twisting morphism by \cref{cons:strict-closed-atc}.

    It remains to show that $C$ is isomorphic to the Priddy coalgebra $C(\varphi)$ as cDG coalgebras. We begin by giving a presentation of $A$ used to build $C(\varphi)$.
    We may write $A$ as
    \[
    A \cong T^a\big(\mathrm{Ind}^{\Gamma}(A)\big) / (v \otimes w - (-1)^{|v||w|}w \otimes v)
    \]
    using the isomorphism of DG algebras $\Gamma(V) \cong \mathrm{Sym}(V)$ over a ring of equicharacteristic zero.
    Note that $C$ and $C(\varphi)$ are both 2-connected, so a morphsim of cDG coalgebras between them is necessarily strict.
    By construction, $C = \Gamma^c(\Sigma V)$ and $C(\varphi) = C(V,W)$ are, as graded $R$-coalgebras, both quadratic with cogenerators $\Sigma V$ and corelations $\Sigma^2 W$ (see \cite[3.1]{Loday/Vallette:2012} for terminology). 
    Thus, by the universal property of quadratic colagebras, $C \cong C(\varphi)$ as graded $R$-coalgebras.
    Explicitly, we may take the isomorphism $f \colon C \to C(\varphi)$ making the triangle commute
    \[
    \begin{tikzcd}[ampersand replacement=\&,cramped,row sep=tiny]
	C \&\& {C(\varphi)} \\
	\\
	\& {\Sigma V}
	\arrow["f", from=1-1, to=1-3]
	\arrow[from=1-1, to=3-2]
	\arrow[from=1-3, to=3-2]
    \end{tikzcd}
    \]
    where diagonal maps are given by projection onto weight 1. It suffices to show that $f$ commutes with differentials and curvature.

    Note that $f(\shift v) = \shift v$ by construction, so that $h^{C(\varphi)} = h^C\circ f$ is immediate. A divided power coalgebra is cofree as a cocommutative conilpotent coalgebra, and thus derivations are determined by their projection onto weight 1. By inspection, we have the differential $\partial^C$ preserves weight so that its action is uniquely determined by weight 1. The differential on $C(\varphi)$ is induced by the Bar differential, which consists only of a $d_1$ and $d_2$, preserving weight and decreasing weight by 1 respectively.
    However, in $C(\varphi)_{(2)} = \Sigma^2 W$ we may compute
    \[
    d_2\big([v_1|v_2] +(-1)^{(|v_1|+1)(|v_2|+1)}[v_2|v_1]\big) = (-1)^{|v_1|+1}[v_1v_2] + (-1)^{|v_1||v_2|+|v_1|}[v_2v_1] = 0.
    \]
    By commutativity in $A$. Thus, $\partial^{C(\varphi)}$ preserves weight. It then suffices to show that $f$ commutes with the differential on weight 1
    \[
    f\circ \partial^C(\shift v) = -f \circ \shift\circ \partial^V(v) = -\shift \circ \partial^V(v) = \partial^{B(A)}[v] = \partial^{C(\varphi)}\circ f(\shift v).
    \]
\end{proof}

With an explicit description of the Priddy coalgebra and acyclic twisting morphism, we can describe a system of higher homotopies for quasi-complete intersections.

\begin{proposition}
    Let $(R,\fm,k) \to (S,\fn,\ell)$ be a quasi-complete intersection of local rings containing $\BQ$ with an acyclic closure \[A=
    R \Big\langle u_1,\dots,u_c,v_1,\dots,v_r \,\Big|\,  \partial(u_i)=a_i, \partial(v_j)=\sum_{i=1}^c b_{ij}u_i \Big\rangle \qiar S
    \] resolving $S$ minimally.
    Then there exists a family of maps $\sigma^{(I,J)}\colon F \to F$ for $I \in \BN^c$ and $J \in \{ 0,1 \}^r$ of degree $2|I|+3|J|-1$ satisfying \begin{enumerate}
        \item $\sigma^{(0,0)}=\partial^F$,

        \item $\partial^F \circ \sigma^{(t_i,0)}+\sigma^{(t_i,0)} \circ \partial^F=\partial(u_i)\id_F$ for standard basis vectors $t_i$, and 

        \item $\partial^F \circ \sigma^{(I,J)}+(-1)^{|J|}\sigma^{(I,J)} \circ \partial^F=\sum\limits_{i=1}^c\sum\limits_{j=1}^r (-1)^{j-1}(I_i+1)b_{ij}\sigma^{(I+t_i,J-t_j)}-\sum (-1)^{\alpha(J',J'')} \sigma^{(I',J')} \circ \sigma^{(I'',J'')}$ for $|I| \geq 2$ or $|J| \geq 1$, where $(I',J')+(I'',J'')=(I,J)$, each $I',J',I'',J'' \neq 0$, and $(-1)^{\alpha(J',J'')}$ is the Koszul sign rule obtained by placing $(\shift v)^{J'}(\shift v)^{J''}$ into increasing order.
    \end{enumerate}
    Moreover $M$ admits an $S$-free resolution of the form $S \otimes_R \Gamma\big(\Sigma \mathrm{Ind}_+^\Gamma(A)\big) \otimes_R F$ with the differential \[
    \id_S \otimes \partial^\Gamma \otimes \id_F+(\id_S \otimes \id_\Gamma \otimes \sigma^\dag) \circ (\id_S \otimes \Delta \otimes \id_F)
    \]
\end{proposition}

\begin{proof}
    This follows from \cref{def:system} and \cref{cor:DG-ring-resolution} for the acyclic twisting morphism $\tau\colon \Gamma(\mathrm{Ind}_+^\Gamma(A)) \to A$ from \cref{thm:strictly-closed-Priddy}, noting the divided power monomials $(\shift u)^{(I)}(\shift v)^J$ have the differential \[
    \partial\big((\shift u)^{(I)}(\shift v)^J\big)=\sum_{j=1}^r \partial(\shift v_j)(\shift u)^{(I)}(\shift v)^{(J-t_j)}=-\sum_{i=1}^c\sum
    _{j=1}^r (-1)^{j-1}(I_i+1)b_{ij}(\shift u)^{(I+t_i)}(\shift v)^{J-t_j}
    \] and coproduct \[
    \ov{\Delta}\big((\shift u)^{(I)} (\shift v)^J\big)=\sum (-1)^{\alpha(J',J'')} (\shift u)^{(I')}(\shift v)^{J'} \otimes (\shift u)^{(I'')} (\shift v)^{J'}
    \] for $I'+I''=I$, $J'+J''=J$, and each $I',I'',J',J'' \neq 0$.
\end{proof}

We now examine the special case of a quotient by an exact zero divisor.

\begin{example}\label{ex:qci-exact-zd}
    Let $(R,\fm,k)$ be a commutative Noetherian local ring containing $\BQ$ with an exact zero divisor pair $a,b \in \fm$, i.e. $\mathrm{ann}(a) = (b)$ and $\mathrm{ann}(b)=(a)$.
    The canonical map $R \to S = R/(a)$ is then a quasi-complete intersection homomorphism with acyclic closure of $S$ over $R$ given by
    \[
    A = R \langle u,v \mid \partial(u) = a, \, \partial(v) = bu \rangle.
    \]
    Given the truncated free indecomposable complex $V=\mathrm{Ind}^{\Gamma}_+(A)$, we will give the explicit formulas for a system of higher homotopies with for the $C=\Gamma^c(\Sigma V)$ action,  as in construction \cref{cons:strict-closed-atc}.

    Let $M$ be a finitely generated $S$-module with minimal free $R$-resolution $F$. We wish to give an acyclic twister $\sigma \colon C \to \mathrm{End}_R(F)$, or equivalently a DG $\Omega(C)$-module structure on $F$.
    Write $y = \shift u, \, x= \shift v \in C$ and note that every element of $C$ can be written as an $R$-linear combination of elements of the form $y^{(i)}x^{j}$ where $0 \leq i$ and $0 \leq j \leq 1$.
    To specify a DG $\Omega(C)$-module structure, it suffices to define maps $\sigma^c \colon F \to F$ for each monomial $c$.
    Write $\sigma^{(i,j)}$ for the endomorphism corresponding to $y^{(i)}x^j \in C$, then we see the system of higher homotopies must satisfy the following relations:
    \begin{enumerate}[1)]
        \item $\sigma^{(i,j)} \colon F \to F$ has degree $2i + 3j - 1$
        \item $\partial^F \circ \sigma^{(1,0)} + \sigma^{(1,0)}\circ \partial^F = a \cdot \id_F$
        \item $\partial^F\circ  \sigma^{(i,0)} +\sigma^{(i,0)}\circ \partial^F= - \sum\limits_{k=1}^{i-1}\sigma^{(k,0)}\circ \sigma^{(i-k,0)}$
        \item $\partial^F \circ  \sigma^{(i,1)} - \sigma^{(i,1)}\circ \partial^F = (i+1)b\cdot \sigma^{(i+1,0)} - \sum\limits_{k=1}^{i-1} (\sigma^{(k,1)}\circ\sigma^{(i-k,0)} + \sigma^{(k,0)} \circ \sigma^{(i-k,1)})$
        \item Given the augmentation $\epsilon \colon F \qiar M$, we have $\epsilon \circ \sigma^{(i,j)}=0$ for all $i$ and $j$.
    \end{enumerate}
    Note that the above conditions are identical to the usual system of higher homotopies for complete intersections, with the exception of the fourth condition governing the action of the homotopies corresponding to $j \neq 0$.
    
    Using the resolution $S \otimes_R C \otimes_R^\sigma F \qiar M$ we can compute $\ext_S(M,k)$ by \[
    \ext_S(M,k)\cong H \hom_S(S \otimes_R C \otimes_R^\sigma F,k)
    \] and thus $\ext_S(M,k)$ carries an action by $\hom_R(C,k) \cong k[\chi^{(H,0)}]\otimes_k \Lambda(\chi^{(H,1)})$.
    These cohomology operators were first observed by Windle in \cite{Windle:2017}.
\end{example}

We now settle question 7.5 of \cite{Briggs/Cameron/Letz/Pollitz:2025}; is there a surjective Koszul homomorphism that does not admit a strictly Koszul presentation?

\begin{proposition}
    There exists a surjective Koszul homomorphism that does not admit a strictly Koszul presentation.
\end{proposition}

\begin{proof}
    Let $\varphi \colon R \twoheadrightarrow S$ be a surjective quasi-complete intersection (which is not a complete intersection) of $k$-algebras where $k$ is a field of characteristic 2.
    Let $F=R\langle X_1,X_2\rangle  \qiar S$ be the 2-step acyclic closure of $S$ over $R$.
    $F$ is formal as an $A_{\infty}$ algebra and
    \[
    F \otimes_R k \cong H(F \otimes_R k) \cong \Gamma_k(\ov{X_1},\ov{X_2}).
    \]
    Because divided power algebras are Koszul in characteristic 2, $\varphi$ is a Koszul homomorphism.

    Now let $A$ be any minimal resolution of $S$ over $R$ equipped with an $\ai$-algebra structure $\{m_n^A\}$.
    By \cite[7.1]{Briggs/Cameron/Letz/Pollitz:2025}, there is an isomorphism of graded $R$-modules
    \[
    A \cong T^a(V) / (W)
    \]
    where $V$ is a nonnegatively graded degreewise free $R$ module and $W \subseteq V \otimes_R V$ is a direct summand. Moreover, there is an $\ai$-algebra structure on $T^a(V) / (W)$ denoted $\{m_n\}$ such that $T^a(V)/(W) \to A$ is a strict quasi-isomorphism of $\ai$-algebras and the induced $\ai$-algebra structure module $\fm$ is given by
    \[
    m_n \otimes k = \begin{cases} \ov{\mu} \otimes k & n=2 \\ 0 & \text{otherwise} \end{cases}
    \]
    where $\mu$ is the multiplication on $T^a(V \otimes k)$.
    By the isomorphisms of $k$-algebras
    \[
    T^a(V) / (W) \otimes_R k \cong \tor^R(S,k) \cong \bigwedge kX_1 \otimes \Gamma(kX_2) \cong \bigwedge \left(kX_1 \oplus \bigoplus\limits_{i \geq 0} kX_2^{(2^i)}\right).
    \]
    In particular, we have
    \[
    V \otimes_R k \cong kX_1 \oplus \bigoplus\limits_{i \geq 0} kX_2^{(2^i)}
    \]
    where $X_2^{(2^i)}$ consists of elements of the form $x^{(2^i)}$ for $x \in X_2$.
    Therefore, $V_3 = 0$ and there exists a nonzero element $v \in V_4 \cong RX_2^{(2)}$.
    Thus $m_1(v)$ is homological degree 3, and cannot lie in $V$ showing $T^a(V)/(W)$ is not a strictly Koszul presentation.

    In particular, the natural map $\varphi \colon \mathbb{F}_2[x]/(x^2)\to \mathbb{F}_2$ is such a surjective quasi-complete intersection.
\end{proof}

While this does answer the original question, the counter-example relies on the structure of divided power algebras in characteristic 2. We have not yet been able to find a counter-example that does not rely on this, so we present a refinement of the original question.

\begin{question}
    For a surjective Koszul homomorphism $\varphi \colon R \to S$ of rings containing the rationals, is it always possible to construct a strictly Koszul presentation?
\end{question}

\subsection{Golod Modules and Almost Golod Gorenstein Rings}\label{ss:golod-agg}

The following section investigates some applications of the interplay between systems of higher homotopies and $\ai$-structures in the Golod setting.

Golod morphisms are a generalization of Golod rings to the relative setting. Golod rings were originally studied in \cite{Golod:1962} as the class of local rings whose residue field exhibits maximal growth of Betti numbers. This was relativized to local morphisms in \cite{Levin:1975} by reinterpreting this bound of Betti numbers and was generalized to modules in \cite{Levin:1985}. Moreover, it is shown in \cite{Burke:2015} that a local morphism being Golod can be detected by $\ai$-algebra structures. We use this characterization to show for a Golod morphism $\varphi\colon (R,\fm,k) \twoheadrightarrow (S,\fn,k)$ that a $\varphi$-Golod module $M$ has free cohomology over the Koszul complex $K^R(\varphi)$.

We start by recalling the classical definition of a Golod morphism.

\begin{chunk}
    For a local Noetherian ring $(R,\fm,k)$ and finitely-generated module $M$ we recall the Poincar\'e series of $M$ over $R$ is the power series 
\[ 
P_M^R(t)=\sum_{n=0}^\infty \beta_n(M)\cdot t^n\] where $\beta_n(M)$ is the $n$th Betti number \[ \beta_n(M)=\dim_k \Tor[n]{R}{M}{k}. 
\]
\end{chunk}

\begin{definition}
    Let $\varphi\colon (R,\fm,k) \twoheadrightarrow  (S,\fn,k)$ be a local surjection. We say an $S$-module $M$ is $\varphi$-Golod if the Serre bound on Poincar\'e series is attained. That is if the following equality holds 
    \[ 
    P_M^S(t)=\dfrac{P_M^R(t)}{1-t\left(P_S^R(t)-1\right)}.
    \] 
    If $k$ is $\varphi$-Golod then we say the map $\varphi$ is a Golod morphism.

    We say $R$ is a Golod ring if some (equivalently any) minimal Cohen presentation $Q \twoheadrightarrow \hat{R}$ is a Golod morphism.
\end{definition}

\begin{remark}
    If there exists a finitely-generated $\varphi$-Golod module then $k$ is $\varphi$-Golod and thus $\varphi$ is a Golod morphism \cite{Levin:1985}.
\end{remark}

\begin{theorem}\label{Golod-Equivalences}
    \cite{Burke:2015} Let $\varphi\colon (R,\fm,k) \twoheadrightarrow (S,\fn,k)$ be a local surjection. Then the following are equivalent: \begin{enumerate}[label=\roman*.]
        \item $\varphi$ is Golod,

        \item The minimal resolution $A \qiar[R] S$ of $S$ over $R$ admits an $\ai$-algebra structure $\{ m_n \}_{n=1}^\infty$ with minimal higher multiplications, that is $m_n(A^{\otimes n}) \subseteq \fm A$ for all $n \geq 1$, and

        \item Every $\ai$-algebra structure on $A$ has minimal multiplications.
    \end{enumerate} Moreover let $M$ be a finitely-generated $S$-module and fix an $\ai$-algebra structure on $A$. Then the following are equivalent: \begin{enumerate}[\roman*.]
        \item $M$ is $\varphi$-Golod,

        \item The minimal resolution $F \qiar[R] M$ of $M$ over $R$ admits an $\ai$ $A$-module structure $\{m_n^M\}_{n=1}^\infty$ with minimal multiplications, i.e. $m_n^M(A^{\otimes n-1} \otimes F) \subseteq \fm F$ for all $n \geq 1$, and 

        \item Every $\ai$ $A$-module structure on $F$ has minimal multiplications.
    \end{enumerate}
\end{theorem}

We leverage the minimality of $\ai$ structures for Golod modules to describe $\ext$ over various DG algebras.

\begin{proposition}
    Let $\varphi\colon (R,\fm,k) \to (S,\fn,k)$ be a surjection of Noetherian local rings and let $E$ be a semiprojective DG $R$-algebra with minimal differential equipped with a DG algebra morphism $E \to S$. 
    Let $C$ be a cDG coalgebra with a minimal differential and an acyclic twisting morphism $\tau\colon C \to E$. 
    Finally let $M$ be a finitely-generated $\varphi$-Golod $S$-module. 
    
    Then $\ext_E(M,k) \cong C^* \otimes_k \ext_R(M,k)$ where $C^*=\hom_R(C,k)$.
\end{proposition}

\begin{proof}
    Let $A \qiar[R] S$ be the minimal $R$-free resolution of $S$ equipped with the compatible $\ai$-algebra structure making $A \qiar S$ a strict $\ai$-algebra quasi-isomorphism, see \cite[5.1]{Briggs/Cameron/Letz/Pollitz:2025}. 
    By \cite[5.3]{Briggs/Cameron/Letz/Pollitz:2025} there exists an $\ai$-algebra morphism $\psi\colon E \to A$ making the following diagram commute: \[
    \begin{tikzcd}[ampersand replacement=\&,cramped]
    	\& A \\
    	E \& S.
    	\arrow["\simeq", from=1-2, to=2-2]
    	\arrow["\psi", dotted, from=2-1, to=1-2]
    	\arrow[from=2-1, to=2-2]
    \end{tikzcd}
    \] Let $F \qiar M$ be the minimal $R$-free resolution of $M$ equipped with the compatible left $\ai$ $A$-module structure making $F \qiar M$ an $\ai$ $A$-module quasi-isomorphism, see \cite[5.2]{Briggs/Cameron/Letz/Pollitz:2025}.
    By \cref{Golod-Equivalences} the $\ai$ $A$-module structure on $F$ is minimal meaning the induced $B(A)$-action $\sigma'\colon B(A) \to \End_R(F)$ from \cref{ch:ainfinity-induced-system} acts minimally on $F$. 

    Restricting along the composition $C \xra{f_\tau} B(E) \xra{B(\psi)} B(A)$ yields the $C$-action $\sigma\colon C \to \End_R(F)$ which also acts minimally on $F$ by the minimality of $\sigma'$.
    Hence the differential in $C \otimes^\sigma_R F$ is minimal.
    We then note the complex $k \otimes_E \mathrm{Sh}^\tau(F,\sigma)$ has no differential, as the only non-minimal component of the differential in $\mathrm{Sh}^\tau(F,\sigma)$ comes from $\tau$ twisting $C$ into $E$, which is reduced down to $k$.
    Moreover $\mathrm{Sh}^\tau(F,\sigma)$ is an $E$-semiprojective resolution of $M$ by \cref{cor:DG-system-resolution}, so we can compute $\ext_E(M,k)$ directly and see\begin{align*}
        \ext_E(M,k) &\cong H \hom_E(\mathrm{Sh}^\tau(F,\sigma),k) \\
        &\cong H \hom_k(k \otimes_R C \otimes_R^\sigma F,k) \\
        &\cong \hom_k(k \otimes_R C \otimes_R F,k) \\
        &\cong \hom_k(k \otimes_R C,\hom_R(F,k)) \\
        &\cong C^* \otimes_k \hom_R(F,k) \\
        &\cong C^*\otimes_k \ext_R(M,k)
    \end{align*} as desired.
\end{proof}

Specializing to the case where $E$ is a Koszul complex we obtain:

\begin{corollary}\label{t_golod-hom}
    Let $\varphi\colon (R,\fm,k) \twoheadrightarrow (S,\fn,k)$ be a surjection of Noetherian local rings that is not a complete intersection. Let $M$ be a finitely-generated $\varphi$-Golod $S$-module, and let $E=K^R(\varphi)$ be the Koszul complex. Let $\cA=\hom_R(\Gamma,k)=k[\chi_1,\dots,\chi_c]$ be the ring of cohomology operators, then $\mathrm{Ext}_E(M,k) \cong \cA \otimes_k \ext_R(M,k)$ is a graded-free $\cA$-module.
\end{corollary}

\begin{remark}
    Using the same argument, if $\varphi\colon (R,\fm,k) \to (S,\fn,k)$ is a Golod morphism that is not a hypersurface then $\Ext_E(S,k)$ is a free $\cA$-module. In \cite{Briggs/Grifo/Pollitz:2024}, it is shown that if $S$ is a local Golod ring of codepth at least $2$, then $S$ has a full support variety (as defined in \cite{Pollitz:2019}). This recovers their result when $R \to S$ is a minimal Cohen presentation.
\end{remark}

Our next application involves a class of compressed Gorenstein rings. 
Compressed Gorenstein rings are Artinian Gorenstein rings of maximal length for a given socle degree and embedding dimension. 
These Gorenstein rings were studied in \cite{Rossit/Sega:2014} and it was shown that certain compressed Gorenstein rings have Golod quotients when quotienting by the socle. 
Such rings were called almost-Golod in \cite{Briggs/Cameron/Letz/Pollitz:2025} where they were generalized to the non-Artinian setting. 
Moreover the authors show resolutions of such rings containing $\BQ$ over a Cohen-presentation in support a cyclic $\ai$-algebra structure. 
We similarly use this $\ai$-algebra structure to explicitly describe certain $\ext$ modules.

We start by recalling the definition of an almost-Golod Gorenstein ring.

\begin{definition}
    An Artinian local ring $(R,\fm,k)$ is called almost-Golod if $R/\soc(R)$ is a Golod ring. More generally a Gorenstein ring $R$ is called almost-Golod if for any regular system of parameters $x_1,\dots,x_d \in R$ the Artinian ring $R/(x_1,\dots,x_d)$ is almost-Golod.
\end{definition}

\begin{chunk}\label{cyclic-ai}
    Under certain assumptions, given a minimal presentation $Q \twoheadrightarrow R$ of an almost-Golod Gorenstein ring $R$ by a regular local ring $Q$, the minimal resolution of $R$ over $Q$, $A \qiar[Q] R$ supports a \textit{cyclic} $\ai$-algebra structure. In \cite[8.17]{Briggs/Cameron/Letz/Pollitz:2025} letting $V=\Sigma \ov{A}$ it is further shown that \[ \ov{m}_n[V^{\otimes n}]_i \subseteq \fn V_i \text{ for all }1 \leq i \leq d \text{ and }n \geq 1 \qquad \qquad \ov{m}_n[V^{\otimes n}]_{d+1}=0 \text{ for all }n \geq 3\] where $d=\mathrm{codepth}(R)$ is the length of $A$.
\end{chunk}

\begin{theorem}\label{t:almost_gol_ext_free}
    Let $\phi\colon(Q,\fn,k) \twoheadrightarrow (R,\fm,k)$ be a surjection of local rings where $Q$ is regular, $R$ is Gorenstein, and $I=\ker(\phi) \subseteq \fn^2$. 
    Additionally let $E=K^Q(\phi)$ be the Koszul complex.
    If the minimal resolution $A \qiar[Q] R$ of $R$ over $Q$ supports an $\ai$-algebra structure satisfying the conditions in \Cref{cyclic-ai} then either \begin{enumerate}
        \item $R$ is a complete intersection, in which case $A \cong E$ and $\Ext_{E}(R,k) \cong k$, or

        \item $R$ is not a complete intersection and 
        \[ 
        \Ext_{E}(R,k)=k \oplus \ker(\partial^1) \oplus \bigoplus_{n=2}^{d-2} \Sigma^{-2n}\cA^{\beta_n} \oplus \Sigma^{-2(d-1)}\dfrac{\cA z_1^* \oplus \dots \oplus \cA z^*_c}{\langle \chi_1z_1^*+\dots+\chi_cz_c^*\rangle} 
        \] 
    \end{enumerate}
\end{theorem}

\begin{proof}
    Let $\epsilon\colon A \qiar[Q] R$ be the minimal resolution of $R$ over $Q$. 
    If $R$ is a complete intersection then $A \cong E$ meaning $\Ext_{E}(R,k)\cong H \hom_E(E,k) \cong k$.

    Suppose $R$ is not a complete intersection, and let $d=\codepth(R)$, so $A$ has length $d \geq 3$. 
    Let $A_1$ have the $Q$-basis $x_1,\dots,x_c$ with $\partial(x_i)$ minimally generating the kernel of $\phi$ and let $A_d=Q\omega$.
    By assumption $A$ admits an $\ai$-algebra structure such that the reduced multiplications $\{ \overline{m}_n \}_{n=1}^\infty$ satisfy \cref{cyclic-ai}.
    Under these hypotheses, $A \otimes_Q k=\tor^Q(R,k)$ is a graded $k$-algebra whose only nontrivial multiplications arise from the unit and from the perfect pairing to $\omega$.

    Recall from \cite[5.3]{Briggs/Cameron/Letz/Pollitz:2025} there exists an $\ai$-algebra morphism $\psi\colon E \to A$ such that $\epsilon \circ \psi\colon E \to R$ is the canonical quotient map.
    In particular we may choose $\psi$ so that $\psi_1(e_i) = x_i$.
    We obtain the $\infty$-twisting morphism $\alpha\colon\Gamma \to A$ via the composition \[
    \alpha\colon \Gamma \xra{f_\tau} B(E) \xra{B(\psi)} B(A) \xra{\pi} A
    \] which is the map \[
    \alpha(y^{(H)})=-(-1)^{\binom{|H|+1}{2}}\psi_{|H|}(e^{(H)})
    \] where $e^{(H)}$ is the corresponding symmetric tensor in $E^{\otimes |H|}$, so in particular $\alpha(y_i)=x_i$.
    The induced $\Gamma$-action $\shift \sigma$ on $\Sigma A$ from $\alpha$ is the system of higher homotopies \[
    \shift \sigma^{(H)}[a]=\begin{cases}
    \displaystyle\sum_{n=1}^{|H|}\sum_{\substack{I_1+\cdots+I_n=H \\ I_j \neq 0}} \ov{m}_{n+1}[\alpha(y^{(I_1)})|\dots|\alpha(y^{(I_n)})|a], &  a \in \ov{A} \\
    -[\alpha(y^{(H)})], & a=1
    \end{cases}
    \] for $|H|>0$, so desuspending we have the system on $A$ given by \[
    \sigma^{(H)}(a)=\begin{cases}
    -\displaystyle\sum_{n=1}^{|H|}\sum_{\substack{I_1+\cdots+I_n=H \\ I_j \neq 0}} \shift^{-1} \circ \ov{m}_{n+1}[\alpha(y^{(I_1)})|\dots|\alpha(y^{(I_n)})|a], &  a \in \ov{A} \\
    \alpha(y^{(H)}), & a=1
    \end{cases}
    \] for $|H|>0$. Let $\ov{\sigma}=\sigma \otimes_Q k$ be the corresponding system on $A \otimes_Q k$. 
    Note $\ov{\sigma}^{(H)}$ is left multiplication by $\ov{\alpha(y^{(H)})}$, so $\ov{\sigma}^{(H)}(\ov{a})=0$ if $a \neq 1$ and $|a|+2|H|-1 \neq d$. 

    Consider the $E$-semiprojective resolution $\mathrm{Sh}^\tau(A,\sigma)=E \otimes_Q^\tau \Gamma \otimes_Q^\sigma A$ of $A$.
    We note by tensor-hom adjunction that \[
    \hom_E(\mathrm{Sh}^\tau(A,\sigma),k) \cong \hom_k(\Gamma \otimes_Q^{\ov{\sigma}} \tor^Q(R,k),k)
    \] whose only surviving differential arises from the dual of $\ov{\sigma}$. 
    Focusing on the underlying graded $k$-vector space we see \[
    \hom_k(\Gamma \otimes_Q \tor^Q(R,k),k) \cong \hom_Q(\Gamma,k) \otimes_k \tor^Q(R,k)^* \cong \cA \otimes_k \tor^Q(R,k)^*
    \] where $\cA=k[\chi_1,\dots,\chi_c]$ with $|\chi_i|=-2$. 
    Translating the differential we see \[
    \partial=\sum_{H \in \BN^c} \chi^{H} \otimes (\ov{\sigma}^{(H)})^*
    \] By writing $\cA \otimes _k \tor^Q_i(R,k)=\cA \otimes_Q A_i$, we can represent $\cA \otimes_k \tor^Q(R,k)$ as a complex of graded $\cA$-modules with internal degree $0$ differentials as follows \[
    0 \to \Sigma^{-2d}\cA \otimes_Q A_d \xra{\partial^d} \bigoplus_{n=2}^{d-1} \Sigma^{-2n} \cA \otimes_Q A_n \xra{\partial^1} \cA \otimes_Q A_0 \to 0
    \] where $\partial^i=\sum_{H \in \BN^c} \chi^H \otimes (\ov{\sigma}^{(H)}_i)^*$.
    By a change of basis one can obtain the isomorphic complex with $\partial^1(1 \otimes x_i^*)=\chi_i \otimes 1^*$ and $0$ otherwise, while $\partial^d(1 \otimes \omega^*)=\sum\limits_{i=1}^c \chi_i \otimes z_i^*$ for $z_i$ generating $A_{d-1}$.
    Hence
    \[ 
    \Ext_{E}(R,k)=k \oplus \ker(\partial^1) \oplus \bigoplus_{n=2}^{d-2} \Sigma^{-2n}\cA^{\beta_n} \oplus \Sigma^{-2(d-1)}\dfrac{\cA z_1^* \oplus \dots \oplus \cA z^*_c}{\langle \chi_1z_1^*+\dots+\chi_cz_c^*\rangle} 
    \] 
    where $\beta_n=\dim_k \tor^Q_n(R,k)$ is the $n$th Betti number of $R$ over $Q$.
\end{proof}

We immediately note under these assumptions that $R$ has full support in the sense of \cite{Pollitz:2021}.

The conditions of the theorem are met by almost-Golod Gorenstein rings in equicharacteristic $0$ with odd codepth.

\begin{corollary} \label{cor:agg-decomp}
    Let $(R,\fm,k)$ be a local almost-Golod Gorenstein ring that is not a complete intersection with $\mathrm{char}(k)=0$ and $\mathrm{codepth}(R)=d$ odd. 
    Let $Q \twoheadrightarrow R$ be a minimal Cohen presentation with $E$ the corresponding Koszul complex over $Q$. 
    Then $R$ has full support as a DG $E$-module and 
    \[ 
    \Ext_{E}(R,k)=k \oplus \ker(\partial^1) \oplus \bigoplus_{n=2}^{d-2} \Sigma^{-2n}\cA^{\beta_n} \oplus \Sigma^{-2(d-1)}\dfrac{\cA z_1^* \oplus \dots \oplus \cA z^*_c}{\langle \chi_1z_1^*+\dots+\chi_cz_c^*\rangle}.
    \]
\end{corollary}

\begin{proof}
    In \cite{Briggs/Cameron/Letz/Pollitz:2025} it is shown under the assumptions that the minimal resolution of $R$ over $Q$ supports an $\ai$-algebra structure satisfying \cref{cyclic-ai}, so the result is immediate.
\end{proof}

\begin{remark}
    When $d=3$ the minimal resolution $A$ of $R$ over $Q$ admits a DG algebra structure, meaning there is no need to appeal to $\ai$-algebra structures in this case. The expression of $\Ext_{E}(R,k)$ as an $\cA$-module above agrees with the description determined using the DG structure in \cite[5.3.5]{Pollitz:2021}.
\end{remark}

\bibliographystyle{alpha}
\bibliography{references}

\end{document}